\ifdefined\IfFormatAtLeastTF
\IfFormatAtLeastTF{2024-11-01}{%
	\let\manuscriptrefstepcounter\refstepcounter
	\let\manuscriptlabel\label
	\AddToHook{package/hyperref/before}{%
		\let\refstepcounter\manuscriptrefstepcounter
		\let\label\manuscriptlabel}%
}{}
\fi
\documentclass[final,onefignum,onetabnum]{siamart171218}
\usepackage[left=3cm,right=3cm,top=2.5cm,bottom=2.5cm]{geometry}

\usepackage{amssymb,mathrsfs,bm}
\usepackage{enumitem}
\usepackage{microtype}
\usepackage{xcolor}
\usepackage{booktabs,tabularx,multirow}

\newsiamthm{assumption}{Assumption}
\newsiamthm{example}{Example}
\newsiamremark{remark}{Remark}
\allowdisplaybreaks[3]

\makeatletter
\renewcommand{\tableofcontents}{%
	\par\addvspace{\baselineskip}%
	{\centering\normalfont\bfseries\contentsname\par}%
	\nobreak{\footnotesize\@starttoc{toc}\par}\par\addvspace{\baselineskip}}
\providecommand*{\l@section}{\@dottedtocline{1}{0em}{1.8em}}
\providecommand*{\l@subsection}{\@dottedtocline{2}{1.8em}{2.6em}}
\makeatother

\newcommand{\panelcaption}[1]{\par\smallskip
	{\normalfont\footnotesize\centering #1\par}}

\newcommand{\mbR}{{\mathbb{R}}}

\newcommand{\mcB}{{\mathcal{B}}}

\newcommand{\mcD}{{\mathcal{D}}}
\newcommand{\mcE}{{\mathcal{E}}}

\newcommand{\mcK}{{\mathcal{K}}}
\newcommand{\mcL}{{\mathcal{L}}}

\newcommand{\mcO}{{\mathcal{O}}}

\newcommand{\mcT}{{\mathcal{T}}}

\newcommand{\bmb}{{\bm{b}}}

\newcommand{\bmg}{{\bm{g}}}

\newcommand{\bmD}{{\bm{D}}}

\newcommand{\bmL}{{\bm{L}}}
\newcommand{\bmM}{{\bm{M}}}

\newcommand{\bmP}{{\bm{P}}}

\newcommand{\mfx}{{\mathbf{x}}}

\newcommand{\mfI}{{\mathbf{I}}}

\newcommand{\mfP}{{\mathbf{P}}}

\newcommand{\dd}{{\text{d}}}

\newcommand{\veps}{\varepsilon}

\newcommand{\norm}[1]{\|{#1}\|}

\newcommand{\abs}[1]{\left|#1\right|}

\newcommand{\bdp}[1]{\left(#1\right)}

\newcommand{\bdc}[1]{\left\{#1\right\}}
\newcommand{\bda}[1]{\left\langle#1\right\rangle}

\newcommand{\restr}[2]{\left.\kern-\nulldelimiterspace #1 \vphantom{\big|} \right|_{#2}}

\newcommand{\av}[1]{\{\!\!\{#1\}\!\!\}}
\newcommand{\jump}[1]{[\![#1]\!]}

\DeclareMathOperator{\Span}{span}

\headers{IMEX-DG-FD-P scheme for the semiconductor Boltzmann equations}
{L. Pan, Y. Cai, and T. Xiong}
\newcommand{\manuscripttitle}{High order asymptotic preserving IMEX-DG-FD-P scheme and stability analysis towards electric field for the semiconductor Boltzmann equations}
\title{\manuscripttitle\thanks{{This work is partially supported by National Key R\&D Program of China No. 2022YFA1004500, Science Challenge Project No. TZ2025007, NSFC grant No.12571443.}}}

\author{Liang Pan\thanks{School of Mathematical Sciences, Xiamen University,
		Xiamen, Fujian 361005, China (\email{lightpl@stu.xmu.edu.cn}).}
	\and Yi Cai\thanks{School of Mathematical Sciences, University of Science and
		Technology of China, Hefei, Anhui 230026, China (\email{caiyi0210@ustc.edu.cn, taoxiong@ustc.edu.cn}).}
	\and Tao Xiong\footnotemark[3]}
\hypersetup{pdftitle={\manuscripttitle}, pdfauthor={Liang Pan, Yi Cai, and Tao Xiong}}

\begin{document}
	\maketitle
	
	\begin{abstract}
		The semiconductor Boltzmann equation (SBE) provides an accurate kinetic model for electron transport in semiconductor devices. In this paper, we develop a  high order asymptotic-preserving scheme for the SBE under diffusive scaling. Based on the micro-macro decomposition, we propose and analyze an IMEX-DG-FD-P scheme combining discontinuous Galerkin (DG) discretization in space, finite difference (FD) discretization in velocity, and globally stiffly accurate implicit-explicit Runge-Kutta time integration. An interface jump penalty term is introduced into the macroscopic equation to enhance stability in the diffusion limit. A formal asymptotic analysis shows that the scheme reduces to an implicit local DG discretization of the drift-diffusion equation as the Knudsen number tends to zero. For efficient implementation, a Schur complement reduction is employed to eliminate the microscopic unknowns, while a Picard iteration handles the nonlinear coupling with the Poisson equation. For a prescribed static electric field, we derive two complementary energy estimates, which are consistent with the corresponding energy estimates at the continuous level. The $\veps$-uniform analysis yields a mesh-independent time step condition of the form $\Delta t\leq C\sigma_s\norm{E}_\infty^{-2}$ in the diffusive regime. An analysis tailored to the diffusion limit further establishes the condition $\Delta t\leq C\sigma_s\norm{E_x}_\infty^{-1}$, with an energy growth bound involving $\exp(Ct\norm{E_x}_\infty/\sigma_s)$. A series of numerical examples are presented to demonstrate the performance of our proposed scheme and verify the energy analysis.
	\end{abstract}
	
	
	\tableofcontents
	
	\section{Introduction}
	Kinetic equations play an important role in a wide range of applications, including semiconductor devices, plasma physics, astrophysics, and gas dynamics. Among these models, Boltzmann equations describe the evolution of particle distributions under transport, external forces, and collisions. One key parameter characterizing this multiscale behavior is the Knudsen number $\varepsilon$, defined as the ratio of the characteristic mean free path to the macroscopic length scale. When $\varepsilon$ is of order one, kinetic effects are significant, whereas frequent collisions drive the distribution towards local equilibrium as $\varepsilon$ becomes small.
	
	In this work, we consider the semiconductor Boltzmann equation (SBE) under diffusive scaling, which describes electron transport in the presence of an electric field and scattering processes:
	\begin{equation}
		\veps \partial_t f + \bdp{v\partial_{x}f - E\partial_{v}f} = \dfrac{\sigma_s}{\veps} Q(f) + \veps G, \label{SBE}
	\end{equation}
	where $f(x,v,t)$ is the density distribution function for particles. The electric field $E=-\partial_x\Phi$ is either prescribed as a
	function of $x$ and $t$ or determined self-consistently through
	the Poisson equation for the electric potential $\Phi$: $\gamma \Delta_{x}\Phi = \rho - \rho_d$, where $\gamma>0$ is the scaled Debye length and $\rho_d$ is the doping profile. $\rho:=\int_{\Omega_v} f \dd{v}$  is the macroscopic density. The space and velocity variables $x$ and $v$ satisfy that $(x,v)\in \Omega_{x}\times\Omega_{v}$, with $\Omega_{x}\subset \mbR $ being bounded and $\Omega_{v} = \mbR$. $G$ denotes the source function and $Q$ is the Boltzmann collision anisotropic operator. $\sigma_s\in[0,1]$ and $\veps$ represent the scaled collision frequency and Knudsen number, respectively. For fixed $\sigma_s>0$, the macroscopic density $\rho$ satisfies the following drift-diffusion equation (DDE) as $\varepsilon\to0$:
	\begin{equation}
		\begin{split}
			\partial_t\rho + \partial_x J = \widetilde{G},\qquad
			J = - \dfrac{D}{\sigma_s}\bdp{\partial_x\rho + \dfrac{1}{\theta} E \rho},
		\end{split}
		\label{DDE}
	\end{equation}
	where $D$ is a positive constant, $\theta>0$ is the constant crystal temperature, and $\widetilde{G}=\int_{\Omega_v}G(x,v,t)\dd{v}$. In Section~\ref{SBE-introduction}, we formally derive the DDE from the SBE.
	%We define that $B = \norm{E}_{L^\infty(\Omega_x\times[0,T])}$ and $K = \norm{E_x}_{L^\infty(\Omega_x\times[0,T])}$. 
	
	A major numerical challenge in kinetic equations arises from
	the multiple scales characterized by the Knudsen number $\veps$. A small $\veps$ will make the transport term $v\partial_x f$, acceleration term $-E\partial_v f$, and collision term $Q(f)$ all stiff. A classical explicit numerical scheme has severe time step restriction $\Delta t = \mcO(\veps \Delta x + \veps \norm{E}_{\infty}^{-1} \Delta v)$, with unbearable computational cost when $\veps\to 0$. An implicit scheme may probably become unconditionally stable but comes at a large algebraic system. Decomposition of phase space combined with transport sweeping
	provides an efficient approach to solve such systems
	\cite{2020FastImplicitSemiconductor,2021AnalysisNewImplicitSolver,
		2018GarrettFastImplicitVP}.
	Related sweeping techniques are widely used in radiation transport equation. 
	
	Asymptotic preserving (AP) scheme \cite{2022APMultiscaleProblems} is proposed to provide a baseline of preserving the asymptotic phenomenon in the discrete level. { For the SBE, two regimes of particular interest are the 
	collisionless regime, where $\veps=\mcO(1)$ and $\sigma_s\to0$, 
	and the diffusive regime, where $\veps\to0$ and $\sigma_s>0$.}
	The corresponding limiting models are the collisionless Vlasov
	equation and the DDE, respectively. Several AP schemes have been developed based on
	the even-odd decomposition
	\cite{2000JinBoltzmannDiffusive,2026DingDGBoltzmannDiffusive},
	the micro-macro decomposition \cite{2011FMicroMacroVlasov},
	and a standard perturbation expansion
	\cite{1999NumericalDriftDiffusion}. As $\veps\to0$, these schemes reduce to explicit discretizations
	of the DDE and are therefore subject to
	a parabolic time step restriction $\Delta t=\mcO(\Delta x^2)$.
	To relax this restriction, diffusion penalization can be introduced \cite{2014IMEXRKBoltzmannPoissonSemiconductors}
	within the even-odd decomposition framework by adding and
	subtracting the term $\mu v^2 r_{xx}$ and treating the subtracted
	and added terms explicitly and implicitly, respectively.
	With a suitable choice of $\mu$ and an appropriate time
	discretization, this approach allows a hyperbolic time step
	restriction $\Delta t=\mcO(\Delta x)$. With the implicit-explicit (IMEX) Runge-Kutta (RK) time discretization, the scheme in \cite{2014IMEXRKBoltzmannPoissonSemiconductors} can be high order. We also refer the readers to \cite{2017APSGforSBE,2019StochastiBipolarSemiconductorBoltzmann} for SBE with random inputs and \cite{2025LiuAPNNBoltzmannDiffusiveInverse,2011RecoverDopingProfile} for inverse problems of the SBE.
	
	When $E=0$, the SBE reduces to the linear kinetic transport equation (also the linear radiation transport equation)
	under the diffusive scaling, and the drift term $\partial_x(D\,E\rho/\sigma_s)/\theta$ vanishes. In this case, the limiting macroscopic equation then becomes $\rho_t = \partial_x(D\partial_x\rho/\sigma_s) + \widetilde{G}$. Within the micro-macro decomposition framework,
	a weighted diffusion term
	$\omega\partial_x(\partial_x\rho/\sigma_s)$
	is added to and subtracted from the macroscopic equation
	in \cite{2020PengAPIMEXDGLinearKinetic}, which is called IMEX local discontinuous Galerkin (LDG) scheme.
	By treating these terms implicitly and explicitly, respectively,
	the resulting schemes achieve unconditional stability in the
	diffusion limit, with a suitably chosen weight function $\omega$. The IMEX discontinuous Galerkin (DG) with Schur complement (IMEX-DG-S) schemes proposed in \cite{2021PengAPDG-IMEX-S}
	achieve unconditional stability in the diffusion limit as well and do not 
	introduce an additional weighted diffusion term.
	As $\veps\to0$, the IMEX-DG-S scheme reduces to implicit discretizations
	of the diffusion equation. {For the SBE with a nonzero electric field, however,
	the electric field introduces an additional acceleration term
	$-E\partial_v f$ in velocity space, and its effect persists
	in the diffusion limit through the macroscopic drift term.
	These features make it particularly challenging to derive
	a time step restriction that is uniform in $\veps$
	and explicitly characterizes the dependence on the
	electric field.}
	
	In this paper, we develop a high order AP scheme for the SBE
	within the micro-macro decomposition framework, combining
	DG discretization in space, finite difference (FD) discretization in velocity,
	and IMEX-RK time integration.
	As $\veps\to0$, the proposed scheme reduces to an implicit LDG
	discretization of the DDE.
	We also investigate how stability depends on the electric field $E$.
	Our analysis is motivated by Theorem~2.2 in
	\cite{2021AnalysisNewImplicitSolver}, which establishes stability
	for implicit Euler under a mesh-independent but severe condition of the form
	$\Delta t\leq C \sigma_s \norm{E}_{\infty}^{-2}$.
	This condition remains restrictive for strong electric fields in the diffusion limit.
	Related energy estimates involve exponential factors of the form
	$\exp(C \norm{E}_{\infty}^{2}t / \sigma_s)$
	\cite{2021AnalysisNewImplicitSolver,2024APDGAnalysisLinearSBE}.
	This time step restriction is also observed by an $\veps$-uniform analysis in this paper.  Obtaining sharper bounds through an analysis uniform in $\veps$
	remains challenging.
	We therefore carry out a stability analysis
	tailored to the diffusion limit.
	By introducing a penalty term at interior element interfaces in the macroscopic equation,
	we establish a mesh-independent stability condition
	$\Delta t\leq C \sigma_s \norm{E_x}_{\infty}^{-1}$, with an energy bound involving exponential factors of the form $\exp(C \norm{E_x}_{\infty} t / \sigma_s)$. {In addition, the mathematical derivations presented in this work
	have been formalized and verified using the Lean theorem prover \cite{2021lean4}.
	The corresponding Lean source code is publicly available at
	\url{https://github.com/light-drug/SBE-lean}.}
	
	The remainder of this paper is organized as follows. In Section~\ref{SBE-introduction}, we give a brief description of SBE and DDE. The preliminaries and notations used in discretizations, micro-macro decomposition framework, and a slight modification of discrete Maxwellian function are given in Section~\ref{notations}. Our proposed IMEX-DG-FD-P scheme is given in Section~\ref{IMEX-DG-FD-P-scheme}. A formal asymptotic analysis for $\veps\rightarrow0$ is followed. In Section~\ref{stability-analysis}, the $\veps$-uniform stability analysis and which tailored to the diffusion limit are presented to obtain how the prescribed electric field affects the sufficient time step condition. Numerical results are reported to illustrate the performance of our proposed scheme in Section~\ref{numerical-resultss}, followed by conclusions in Section~\ref{Conclusion}.

	\section{Semiconductor Boltzmann equation under diffusive scaling}
	\label{SBE-introduction}
	In this section, we briefly describe the SBE \eqref{SBE}, its collision operator, and the diffusion limit. The collision operator with an anisotropic scattering kernel
	is defined by
	\begin{equation*}
		Q(f)(v) = \int_{\Omega_{v}}s(v,w)\bdc{M(v)f(w) - M(w)f(v)}\dd{w},
	\end{equation*}
	where $M$ is the normalized Maxwellian at the constant crystal temperature $\theta>0$,
	\begin{equation*}
		M(v) = \dfrac{1}{(2\pi\theta)^{{1}/{2}}}\exp\bdp{-\dfrac{\abs{v}^2}{2\theta}}.
	\end{equation*} 
	And $s(v,w)$ is the anisotropic scattering kernel which is rotationally invariant and satisfies
	\begin{equation*}
		s(v,w) = s(w,v) \geq s_0 > 0,
	\end{equation*}
	for some given positive constant $s_0$. The collision operator is often written as
	\begin{equation*}
		Q(f) = K(f)(v)M(v) - \lambda(v)f(v),
	\end{equation*}
	where
	\begin{equation*}
		K(f)(v) = \int_{\Omega_{v}}s(v,w)f(w)\dd{w},\quad \lambda(v) = K(M)(v).
	\end{equation*}
	The function $\lambda$ is bounded for some positive constant $\lambda_M$, i.e., $0 < \lambda(v) \leq \lambda_M$.
	The collision operator $Q$ is linear, bounded, and nonpositive on the Hilbert space $H = \mcL^2(\Omega_v;M^{-1},\dd{v})$. Let $h\in H$ satisfy
	\begin{equation*}
		Q(h) = - v M(v),\qquad \int_{\Omega_v} h(v) \lambda(v) \dd{v} = 0.
	\end{equation*}
	It follows that there is a positive constant $D$ such that
	\begin{equation*}
		\int_{\Omega_v} v h(v) \dd{v} = D.
	\end{equation*}
	When $\veps\rightarrow 0$, the distribution function $f(x,v,t)$ can be approximated by $\rho M$, and $\rho$ satisfies the DDE \cite{1990MarkowichSemiconductorEquations,1991DiffusionApproximationLinearSBE}, as \eqref{DDE}.
	
	Throughout this paper, we consider the isotropic scattering
	kernel $s(v,w)\equiv1$, for which $Q(f)=\rho M-f$.
	Consequently, $K(f)=\rho$, $\lambda(v)=1$, and $h(v)=vM(v)$,
	yielding $	D=\int_{\Omega_v}v^2M(v)\dd{v}=\theta$. Our goal is to construct an AP
	scheme for \eqref{SBE} that reduces to a consistent
	discretization of \eqref{DDE} as $\veps\to0$ with
	the mesh and time step held fixed. The numerical schemes and the stability analysis are developed
	under the assumption that $\sigma_s>0$ is constant.
	In the numerical experiments, we also consider spatially varying collision frequency $\sigma_s(x)$ and investigate a corresponding penalty strategy.
	\section{Preliminaries and notations}
	\label{notations}
	In this section, we introduce the notation and preliminaries used throughout the paper. Specifically, we describe the spatial and velocity discretizations, present the micro-macro decomposition of the SBE, and introduce a modified discrete Maxwellian together with its basic properties. Notations introduced in this section are given in Table~\ref{table:notations}.
	\begin{table}[htbp]
		\centering
		\caption{Notations to be used in the equations and numerical methods.}
		\label{table:notations}
		\renewcommand{\arraystretch}{1.15}
		\begin{tabularx}{\textwidth}{@{}p{0.24\textwidth} X@{}}
			\toprule
			Notations
			& 
			Brief description
			\\
			\midrule
			$\theta$
			& 
			positive constant crystal temperature
			\\
			
			$\sigma$
			& 
			the regular mesh positive constant
			\\
			
			$\sigma_s$
			& 
			the collision frequency 
			\\
			
			$M_j$
			&
			the Maxwellian distribution on the velocity point $v_j$
			\\
			
			$\mu_l = \sum_j \omega_j v_j^l M_j$
			&
			the $l$th-order discrete moment for the Maxwellian distribution
			\\
			
			$ \tilde{a}_{h,v_j},  \tilde{b}_{h,v_j}$
			&
			the bilinear form in the DG discretization
			\\
			
			$\mcD^{\mathrm{up}}_{h,v_j},\mcD_{h},\mcD_{h}^*$
			&
			the bilinear form in the DG discretization
			\\
			
			$\bmD^{\mathrm{up}}_{v_j},\bmD,\bmD^*$
			&
			the matrix form in the DG discretization with respect to the bilinear form
			\\
			
			$ p_{h}, \bmP$
			&
			the bilinear form and matrix form for the penalty term
			\\
			
			$\kappa$
			&
			the penalty coefficient
			\\
			
			$ \mathbf{\Pi}$
			&
			the projector from $L^2(\Omega_v;M^{-1},\dd{v})$ onto $\Span\{M\}$
			\\
			
			$C_1$
			&
			positive constant in the inequalities, independent of $h_x$, $h_v$, $\theta$, and $\sigma_s$
			\\
			
			$h_{v_1}$
			&
			the mesh size demand for the corollaries \eqref{mu_2-estimate} and \eqref{mu_1-abs-estimate} of modified discrete Maxwellian
			\\
			\bottomrule
		\end{tabularx}
	\end{table}
	\subsection{Space and velocity discretization}
	\label{space-velocity-discretization}
	{We first introduce following notations for DG methods. Originally introduced by Reed and Hill
		\cite{1973DGReenAndHill} for the neutron transport equation,
		DG methods have since been widely applied to various kinetic
		equations
		\cite{2015JangAPDGIMEXScheme,2021PengAPDG-IMEX-S,
			2020PengAPIMEXDGLinearKinetic,2026DingDGBoltzmannDiffusive}.}  We assume that the computation domain $\Omega_x = [x_L, x_R]\subset\mathbb{R}$ is partitioned into mesh $\mcT_h=\{I_i\}_i = \{[x_{i-1/2},x_{i+1/2}]\}_{i=1,2,\cdots,N_x}$, where $x_{1/2} = x_L$ and $x_{N_x+1/2} = x_R$. The mesh size of each element $h_i = x_{i+1/2} - x_{i-1/2}$. The mesh is quasi-uniform, i.e., there exists a positive constant $\sigma$ satisfying that
	\begin{equation*}
		\dfrac{\max_{i}h_i}{\min_i h_i}\leq\sigma.	
	\end{equation*}
	Let $h_x = \min_i h_i$. We define the discontinuous finite element space of $V_h^k$ as
	\begin{equation*}
		V_h^k = \{\phi\in L^2(\Omega_x):\,\phi |_K\in P^k(K),\;\forall K\in\mcT_h\}.
	\end{equation*}
	Let $K^+$ and $K^-$ be two adjacent elements of $\mcT_h$ and $x_{i+1/2} = \partial K^+\cap\partial K^-$. $\mathrm{n}^+$ and $\mathrm{n}^-$ denote the corresponding outward unit normals at $x_{i+1/2}$. We also define the average $\av{\cdot}$ and jump $\jump{\cdot}$ of a function $u\in V_h^k$ at $x_{i+1/2}$ as follows:
	\begin{equation*}
		\av{u}_{i+\frac{1}{2}} = \dfrac{1}{2}(u_{i+\frac{1}{2}}^+ + u_{i+\frac{1}{2}}^-), \qquad \jump{u}_{i+\frac{1}{2}} =u^+\mathrm{n}^+ + u^-\mathrm{n}^- = u_{i+\frac{1}{2}}^- - u_{i+\frac{1}{2}}^+.
	\end{equation*}
	What's more, we define the operator $\mfP$ to represent the $L^2$ projection from $L^2(\Omega_x)$ onto $V_h^k$, i.e., For $\forall u\in L^2(\Omega_x)$, we have $\mfP u\in V_h^k$. It is defined as 
	\begin{equation}
		\int_{K} u\,\phi\dd{\mfx} = \int_{K} \mfP u\,\phi\dd{\mfx},\qquad \forall \phi\in V_h^k,\forall K\in\mcT_h.  \label{projector}
	\end{equation}
	For any $f\in L^r(\Omega_x) (1\leq r\leq \infty)$ and its numerical approximation $f_h\in V_h^k\subset L^r(\Omega_x)$, we use $\norm{\cdot}_{r}$ to denote the standard $L^r$ norm. In particular, $\norm{\cdot}$ denotes the $L^2$ norm. We have the following corollary for the operator $\mfP$.
	\begin{corollary}
		The operator $\mfP$ satisfy that $\forall u\in L^2(\Omega_x), \norm{\mfP u} \leq \norm{u}$ and $\norm{(\mfI - \mfP) u} \leq \norm{u}$.
	\end{corollary}
	
	The velocity domain $\Omega_v = \mathbb{R}$, while the computational velocity domain is truncated as a bounded domain $[-v_{\text{max}},v_{\text{max}}]$. Under the framework of FD method, let
	\begin{equation*}
		v_j = -v_{\text{max}} + \bdp{j-\frac{1}{2}} h_v,\quad j = 1,2,\cdots,N_v \quad
		h_v  = (2v_{\text{max}}) / N_v.
	\end{equation*}
	The FD method on the velocity domain can be regarded as a kind of discrete ordinates method \cite{1986RadiationHydrodynamics}.
	
	\subsection{Micro-macro decomposition}
	We consider the weighted Hilbert space $L^2(\Omega_v;M^{-1},\dd{v})$ in the velocity variable, equipped with the inner product
	\begin{equation}
		\bda{f,g} = \int_{\Omega_v} f g M^{-1}\dd{v}. \label{inner-product}
	\end{equation}
	The Maxwellian $M$ characterizes the equilibrium state of the system; see, e.g., \cite{2008FMicroMacroLinearKineticDiffusion}. {The basic idea of the micro-macro decomposition \cite{2008FMicroMacroLinearKineticDiffusion,2025LiuAPNNBoltzmannDiffusiveInverse,2015JangAPDGIMEXScheme,2011FMicroMacroVlasov,2021PengAPDG-IMEX-S,2020PengAPIMEXDGLinearKinetic} is to introduce the orthogonal projector $\mathbf{\Pi}$ from $L^2(\Omega_v;M^{-1},\dd{v})$ onto the equilibrium space $\Span\{M\}$.} More precisely,
	\begin{equation*}
		\mathbf{\Pi} f = \dfrac{\bda{f,M}}{\bda{M,M}}M = \int_{\Omega_v} f \dd{v} M := \bda{f} M. 
	\end{equation*}
	Accordingly, the distribution function $f$ can be decomposed as
	\begin{equation}
		f = \mathbf{\Pi}f + (\mathbf{I} - \mathbf{\Pi})f = \rho M + \veps g, \label{decomposition}
	\end{equation}
	where $\rho := \bda{f}$ and $\rho M \in \Span\{M\}$. By construction, the microscopic component satisfies $\bda{g}=0$. Moreover, the collision operator satisfies $\bda{Q(f)}=0$. Applying the orthogonal projector $\mathbf{\Pi}$ to the SBE \eqref{SBE} yields $\varepsilon\partial_t \bda{f} M + \partial_x\bda{vf} M - E\bda{\partial_vf} M = \veps\bda{G} M$. Since $\bda{v \rho M}=0$ and $\bda{\partial_vf}=0$, the macroscopic density $\rho$ satisfies 
	\begin{equation}
		\partial_t \rho + \partial_x \bda{vg} = \bda{G}. \label{macro-equation}
	\end{equation}
	Substituting the decomposition \eqref{decomposition} into the SBE \eqref{SBE} gives
	\begin{equation}
		\veps \partial_t \rho M + \veps^2 \partial_t g + v\partial_x \rho M + \veps v \partial_x g - E \rho \partial_v M - \veps E \partial_v g = \sigma_s Q(g) + \veps G. \label{full-equation}
	\end{equation}
	Since $\partial_v M = -v/\theta M$, applying the microscopic projection $\mathbf{I}-\mathbf{\Pi}$ to \eqref{full-equation} gives
	\begin{equation*}
		\veps^2 \partial_t g + \veps (\mathbf{I} - \mathbf{\Pi})\bdp{v\partial_{x}g - E\partial_{v}g} + {v\partial_{x}\rho M} + \dfrac{1}{\theta}vE\rho M = \sigma_s Q(g) + \veps (\mathbf{I} - \mathbf{\Pi})G.
	\end{equation*}
	All in all, the micro-macro decomposition of \eqref{SBE} is given as follows:
	\begin{equation}
		\label{SBE-micro-macro}
		\left\{
		\begin{aligned}
			&\partial_t \rho + \partial_x \bda{v g} = \tilde{G},\\
			&\veps^2\partial_t g + \veps(\mathbf{I} - \mathbf{\Pi})\bdp{v\partial_{x}g - E\partial_{v}g} + {v\partial_{x}\rho M} + \dfrac{1}{\theta}vE\rho M = \sigma_s Q(g) + \veps (\mathbf{I} - \mathbf{\Pi})G.
		\end{aligned}
		\right.
	\end{equation}
	We refer the readers \cite{2008FMicroMacroLinearKineticDiffusion,2025LiuAPNNBoltzmannDiffusiveInverse,2015JangAPDGIMEXScheme,2011FMicroMacroVlasov} for more information on this method. 
	
	With the discretization in velocity domain as section~\ref{space-velocity-discretization}, the discrete inner product $\bda{\cdot,\cdot}_h$ corresponding to $\bda{\cdot,\cdot}$ in \eqref{inner-product} in defined by
	\begin{equation*}
		\bda{f,g}_h = \sum_{j=1}^{N_v} \omega_j f_j g_j M_j^{-1},\;\bda{f}_h = \bda{f,M}_h = \sum_{j=1}^{N_v} \omega_j f_j,
	\end{equation*}
	where the weights $\omega_j = h_v$. Here $\{v_j\}_{j=1}^{N_v}$ denote the collocation points in the velocity domain $\Omega_v$ and $\{\omega_j\}_{j=1}^{N_v}$ is the corresponding quadrature weights.
	
	\subsection{Modified discrete Maxwellian}
	
	At the discrete level, we introduce a modified discrete Maxwellian in order to recover the correct diffusion limit. 
	The discrete Maxwellian $M_j$ is constructed as an approximation of the continuous Maxwellian,
	\begin{equation*}
		M_j \approx M(v_j)
		=
		\frac{1}{(2\pi\theta)^{1/2}}
		\exp\left(-\frac{v_j^2}{2\theta}\right),
	\end{equation*}
	and is assumed to satisfy the following properties.
	
	\begin{assumption}
		\label{Maxwellian-assumption}
		The discrete Maxwellian $\{M_j\}_j$ satisfies that
		\begin{enumerate}
			\setlength{\itemsep}{0.6em}
			
			\item $\mu_0 = \displaystyle \sum\limits_j \omega_j M_j = 1$,
			
			\item $\mu_1 = \displaystyle \sum\limits_j \omega_j v_j M_j = 0,\;
			\sum\limits_j \omega_j v_j |v_j| M_j
			= 0$.
		\end{enumerate}
	\end{assumption}
	We can simply let $M_j = M(v_j)/\sum_k \omega_k M(v_k)$ to satisfy the above assumptions. The first assumption is necessary to obtain $\bda{g_h}_h = 0$, as seen in Lemma~\ref{orthogonal-of-g}.
	\begin{corollary}
		\label{Maxwellian-cor1}
		Let $r_j = M_{j+1}^{\frac12} / M_{j}^{\frac12}$, if
		$h_v\leq \dfrac{2\theta}{v_{\max}}\ln 2$, then $\abs{1-r_j}$ satisfy that
		\begin{equation*}
			\begin{aligned}
				\abs{1-r_j}
				&=
				\abs{
					1-\exp\left(
					-\dfrac{(v_{j+1}-v_j)(v_{j+1}+v_j)}{4\theta}
					\right)
				}
				\\
				&\leq
				\dfrac{h_v\abs{v_{j+1}+v_j}}{4\theta}
				\exp\left(
				\dfrac{h_v\abs{v_{j+1}+v_j}}{4\theta}
				\right)
				\\
				&\leq
				\dfrac{v_{\max}h_v}{2\theta}
				\exp\left(
				\dfrac{v_{\max}h_v}{2\theta}
				\right)
				\leq \dfrac{v_{\max}h_v}{\theta}.
			\end{aligned}
		\end{equation*}
		Therefore, we have that $\sup_j \abs{1-r_j} \leq \dfrac{v_{\max}h_v}{\theta}$.
	\end{corollary}
	{\begin{corollary}
		\label{mu_2-estimate}
		For any fixed $\theta>0$, there exists a positive
		constant $h_{v_1}$,
		such that, for all $0<h_v\leq h_{v_1}$, we have $\mu_2 := \sum_j \omega_j v_j^2 M_j
		\leq C_1\theta$, 
		where $C_1>0$ is a constant independent of
		$h_x$, $h_v$, and $\theta$.
	\end{corollary} 
	}
	\begin{corollary}
		\label{mu_1-abs-estimate}
		$\sum_j \omega_j |v_j| M_j \approx\int_{\Omega_v}\abs{v}M\dd{v} = \sqrt{{2\theta}/{\pi}}$. Suppose that $h_v$ is sufficiently small $h_{v} \leq h_{v_1}$, we have that
		\begin{equation*}
			\abs{\sum_j \omega_j |v_j| M_j} \leq \bdp{\sum_j \omega_j M_j}^{1/2} \bdp{\sum_j \omega_j v_j^2 M_j}^{1/2} \leq \sqrt{C_1} \sqrt{\theta},
		\end{equation*} 
		where $C_1$ is the same as the constant in Corollary \ref{mu_2-estimate}.
	\end{corollary}
	
	We apply the DG and FD discretizations with IMEX-RK time integration and an interface jump penalty. We refer to the resulting method as the IMEX-DG-FD-P scheme, where P denotes the penalty.
	
	\section{IMEX-DG-FD-P scheme based on micro-macro decomposition for SBE}
	\label{IMEX-DG-FD-P-scheme}
	\subsection{Semi-implicit DG-FD-P scheme for the SBE}
	We propose the following semi-implicit DG$({k+1})$-FD$q$-P method for the SBE. With the given $\rho_h^n,\{g_{h,j}^n\}_j \in V_h^k$, find $\rho_h^{n+1},\{g_{h,j}^{n+1}\}_j \in V_h^k$ such that the following equations hold for all $\phi,\psi\in V_h^k$,
	%\begin{equation}
	%	\begin{split}
		%		\left( \frac{\rho_h^{n+1} - \rho_h^n}{\Delta t}, \phi \right) 
		%		& + \sum_{k} w_k \mcD^{\mathrm{up}}_{h,\vv_k} ( g^{n+1}_{k,h} ,\phi)
		%		  + {\sum_{k}w_j |\vv_j|^2 M_j \norm{E_h}_{\infty} p_h(\rho_h^{n+1,(l)},\phi)}= 0, \\
		%		\left( \frac{ g_{h,k}^{n+1} - g_{h,k}^n }{\Delta t}, \psi \right)
		%		& + \frac{1}{\varepsilon} \tilde{b}_{h,v_k}(g_h^n, \psi)
		%		  + \frac{1}{\varepsilon} \tilde{a}_{h,v_k}\bdp{g_h^n, \psi; E}
		%		  - \frac{1}{\varepsilon^2} \tilde{d}_{h,v_k}^* \bdp{\rho_h^{n+1} , \psi} \\
		%		& + \frac{v_k}{\varepsilon^2\theta} \bdp{E\rho_h^{n+1}, \psi} M_k 
		%		= -\frac{\sigma_s}{\varepsilon^2} ( g_h^{n+1}, \psi).
		%		\end{split}
	%\end{equation}
	%\begin{subequations}
	%\begin{equation}
	%	\left(\partial_t \rho_h, \phi \right) 
	%	+ \mcD_{h} \bdp{\bda{vg_{h}}_h ,\phi} + \kappa \norm{E}_{\infty} p_h(\rho_h,\phi) = 0, \label{semi-implicit-SBE-rho}
	%\end{equation}
	%\begin{equation}
	%\begin{split}
	%	\veps^2 \left(\partial_t g_{h,j}, \psi \right)
	%	& + \veps \tilde{b}_{h,v_j}(g_h, \psi)
	%	+ \veps \tilde{a}_{h,v_j}\bdp{g_h, \psi; E}
	%	- v_j \mcD^{*}_{h} \bdp{\rho_h , \psi} M_j \\
	%	& + \frac{v_j}{\theta} \bdp{E\rho_h, \psi} M_j 
	%	= -{\sigma_s} ( g_{h,j}, \psi),\quad j = 1,2,\cdots,N_v.
	%\end{split}
	%\label{semi-implicit-SBE-g}
	%\end{equation}
	%\label{semi-implicit-SBE}
	%\end{subequations}
	
	\begin{subequations}
		\begin{equation}
			\left(\dfrac{\rho_h^{n+1} - \rho_h^n}{\Delta t}, \phi \right) 
			+ \mcD_{h} \bdp{\bda{vg_{h}^{n+1}}_h ,\phi} + \kappa \norm{E}_{\infty} p_h(\rho_h^{n+1},\phi) = 0, \label{semi-implicit-SBE-rho}
		\end{equation}
		\begin{equation}
			\begin{split}
				\veps^2 \left(\dfrac{g_{h,j}^{n+1} - g_{h,j}^n}{\Delta t}, \psi \right)
				& + \veps \tilde{b}_{h,v_j}(g_h^{n}, \psi)
				+ \veps \tilde{a}_{h,v_j}\bdp{g_h^{n}, \psi; E^n}
				- v_j \mcD^{*}_{h} \bdp{\rho_h^{n+1}, \psi} M_j \\
				& + \frac{v_j}{\theta} \bdp{E^{n+1}\rho_h^{n+1}, \psi} M_j 
				= -{\sigma_s} ( g_{h,j}^{n+1}, \psi),\quad j = 1,2,\cdots,N_v.
			\end{split}
			\label{semi-implicit-SBE-g}
		\end{equation}
		\label{semi-implicit-SBE}
	\end{subequations}
	The penalty coefficient $\kappa$ is chosen as $\kappa = \mu_2/(\theta \sigma_s)$. Here, $p_h(\cdot,\cdot)$ denotes an interface jump penalty term introduced to 
	enhance the stability of the scheme, particularly in the diffusion
	limit. A detailed energy analysis is presented in 
	Section~\ref{Energy-analysis-for-SBE}. Throughout this section, 
	$(\cdot,\cdot)$ denotes the standard $L^2(\Omega_x)$ inner product.
	
	The DG operators $\mcD_h(\cdot,\cdot)$ and $\mcD_h^*(\cdot,\cdot)$, the 
	projected transport bilinear form $\tilde{b}_{h,v_j}(\cdot,\cdot)$, the 
	electric field acceleration weak form $\tilde{a}_{h,v_j}(\cdot,\cdot;E)$, 
	and the penalty term $p_h(\cdot,\cdot)$ are defined as follows:
	\begin{subequations}
		\begin{equation}
			\mcD_{h} \bdp{\bda{vg_{h}}_h ,\phi} = 
			- \sum_i \int_{I_i}  \bda{vg_{h}}_h \, \partial_x \phi \, \dd{x}
			+ \sum_i \widetilde{\bda{vg_{h}}}_{h,i-\frac{1}{2}} \jump{\phi}_{i-\frac{1}{2}},
			\label{D-h}
		\end{equation}
		\begin{equation}
			\mcD_{h}^*  (\rho_{h} ,\phi) = 
			\sum_i \int_{I_i}  \rho_{h} \, \partial_x \phi \, \dd{x}
			- \sum_i \widetilde{(\rho_{h})}_{i-\frac{1}{2}}^* \jump{\phi}_{i-\frac{1}{2}},
			\label{D-h*}
		\end{equation}
		\begin{equation}
			\tilde{b}_{h,v_j}(g_h,\psi) = (\mathbf{I} - \mathbf{\Pi})(\mcD_{h,v_j}^{\mathrm{up}}\bdp{g_h,\psi})
			= \mcD_{h,v_j}^{\mathrm{up}}\bdp{g_{h,j},\psi} -\sum_i w_i \mcD_{h,v_i}^{\mathrm{up}}\bdp{g_{h,i},\psi} {M_j},
		\end{equation}
		%	\begin{equation}
			%		\begin{split}
				%			\tilde{d}_{h,v_k}^*(\rho_h,\psi) = & (\mathbf{I} - \mathbf{\Pi})(\mcD_{h,v_k}^{\mathrm{up},*}\bdp{\rho_h,\psi}M_k) \\
				%			= & \mcD_{h,v_k}^{\mathrm{up},*}\bdp{\rho_h,\psi}M_k - \langle \mcD_{h,v}^{\mathrm{up},*}\bdp{\rho_h,\psi} M\rangle_h {M_k},
				%		\end{split}
			%	\end{equation}
		\begin{equation}
			\tilde{a}_{h,v_j}\bdp{g_{h}^n, \psi; E} = 
			\sum_i \int_{I_i} \, \mcL_{h,E}g_{h,j} \, \psi \, \dd{x} ,
			\label{a-discretization}
		\end{equation}
		\begin{equation}
			p_h(\rho_h,\phi) = \dfrac{1}{2} \sum_i \jump{\rho_h}_{i-\frac{1}{2}}  \jump{\phi}_{i-\frac{1}{2}}.
			\label{p-h}
		\end{equation}
	\end{subequations}
	The suffix ``P'' in IMEX-DG-FD-P refers to the interface jump penalty $p_h$ in the macroscopic equation. For the DG bilinear form $\mcD_h$ \eqref{D-h} and $\mcD_h^*$ \eqref{D-h*}, we use one of the following two pairs of alternating fluxes.
	\begin{subequations}
		\begin{align}
			\text{alternating left-right:}\quad
			&\widetilde{\bda{v g_h}}_{h,i-\frac{1}{2}}
			=
			\bda{v g_h}^-_{h,i-\frac{1}{2}},
			\qquad
			\widetilde{(\rho_h)}_{i-\frac{1}{2}}^*
			=
			(\rho_h)^+_{i-\frac{1}{2}},
			\\
			\text{alternating right-left:}\quad
			&\widetilde{\bda{v g_h}}_{h,i-\frac{1}{2}}
			=
			\bda{v g_h}^+_{h,i-\frac{1}{2}},
			\qquad
			\widetilde{(\rho_h)}_{i-\frac{1}{2}}^*
			=
			(\rho_h)^-_{i-\frac{1}{2}}.
		\end{align}
	\end{subequations}
	And $\mcD^{\mathrm{up}}_{h,v_j}$ denotes the upwind DG discretization of the 
	spatial transport term $v_j\partial_x g_j$, whereas $\mcL_{h,E}$ denotes the 
	upwind FD discretization of the acceleration term 
	$-E\partial_v g$. More precisely,
	\begin{equation}
		\mcD^{\mathrm{up}}_{h,v_j}  (g_{h,j} ,\phi) = 
		- \sum_i \int_{I_i}  v_j g_{h,j} \, \partial_x \phi \, \dd{x}
		+ \sum_i \widehat{(v_j g_{h,j})}_{i-\frac{1}{2}} \jump{\phi}_{i-\frac{1}{2}}.
		\label{upwind-D}
	\end{equation}
	The numerical flux in \eqref{upwind-D} is defined by $\widehat{(v g_h)} = \av{v g_h} + \frac{1}{2} |v| \jump{g}$.
	For the velocity discretization, the operator $\mcL_{h,E}$ is given by
	\begin{equation*}
		\mcL_{h,E}g_{h,j} = -E \dfrac{\widehat{g}_{h,j+\frac{1}{2}} - \widehat{g}_{h,j-\frac{1}{2}}}{h_v}.
	\end{equation*}
	The reconstruction of $\widehat{g}_{h,j+\frac{1}{2}}$ depends on the order $q$ of the FD method and the sign of $-E$. Let $\{x_{i,\alpha}\}_\alpha$ and $\{w_{i,\alpha}\}_\alpha$ denote the 
	quadrature nodes and weights in the cell $I_i$, respectively. Then the 
	bilinear form in \eqref{a-discretization} is evaluated by
	\begin{equation*}
		\begin{aligned}
			\int_{I_i} \, \mcL_{h,E}g_{h,j} \, \psi \, \dd{x} &\approx \sum_\alpha w_{i,\alpha} \mcL_{h,E}g_{h,j}(x_{i,\alpha}) \psi(x_{i,\alpha}) \\
			&= - \sum_\alpha w_{i,\alpha}E(x_{i,\alpha}) \dfrac{\widehat{g}_{h,j+\frac{1}{2}}(x_{i,\alpha}) - \widehat{g}_{h,j-\frac{1}{2}}(x_{i,\alpha}) }{h_v} \psi(x_{i,\alpha}).
		\end{aligned}
	\end{equation*}
	The reconstructed interface value $\widehat{g}_{h,j+\frac{1}{2}}(x_{i,\alpha})$ is given by
	\begin{equation*}
		\widehat{g}_{h,j+\frac{1}{2}}(x_{i,\alpha}) = 
		\begin{cases}
			{g}_{h,j}(x_{i,\alpha}), & -E(x_{i,\alpha}) > 0,\;q = 1, \\[2mm]
			{g}_{h,j+1}(x_{i,\alpha}), & -E(x_{i,\alpha}) < 0,\;q = 1, \\[2mm]
			\dfrac{3{g}_{h,j}(x_{i,\alpha}) - {g}_{h,j-1}(x_{i,\alpha})}{2}, & -E(x_{i,\alpha}) > 0,\;q = 2, \\[2mm]
			\dfrac{3{g}_{h,j+1}(x_{i,\alpha}) - {g}_{h,j+2}(x_{i,\alpha})}{2}, & -E(x_{i,\alpha}) < 0,\;q = 2, \\[2mm]
			\text{high order reconstruction}, & q \geq 3,
		\end{cases}
	\end{equation*}
	For $q\geq3$, {we may use high order nonlinear reconstruction techniques such as WENO \cite{1996JiangWENO,2009ShuWENO}, WENO-ZQ \cite{2016ZhuFDWENOZQ}, or HWENO \cite{2015LiuFDHWENO} in order to avoid numerical oscillation.}
	
	%{
		\begin{remark}
			The jump penalty term $p_h(\cdot,\cdot)$ can also be interpreted
			as additional numerical dissipation introduced through the
			macroscopic numerical flux. More precisely,
			\begin{equation*}
				\int_{\Omega_x}
				\partial_x\bda{v g_h}_h\,\phi\,\dd{x}
				\quad\Rightarrow\quad
				-
				\sum_i
				\int_{I_i}
				\bda{v g_h}_h\,\partial_x\phi\,\dd{x} 
				+
				\sum_i
				\widetilde{\bda{v g_h}}_{h,i-\frac{1}{2}}^{\mathrm{p}}
				\jump{\phi}_{i-\frac{1}{2}},
			\end{equation*}
			where the corresponding penalized numerical flux is
			\begin{equation*}
				\widetilde{\bda{v g_h}}_{h,i-\frac{1}{2}}^{\mathrm{p}}
				=
				\widetilde{\bda{v g_h}}_{h,i-\frac{1}{2}}
				+
				\frac{1}{2}\kappa\norm{E}_{\infty}
				\jump{\rho_h}_{i-\frac{1}{2}}.
			\end{equation*}
			A similar jump penalty in the numerical current flux
			is used in \cite{2016MichaelHarmonLDGPEC}, which is given as $\tau \jump{\rho_h}$ and $\tau = \mcO(h_x^{-1})$.  
			In contrast, the present penalty coefficient,
			$\frac{1}{2}\kappa\norm{E}_{\infty}$, is independent of $h_x$
			and is chosen to control the interface terms induced by the drift
			term in the diffusion limit energy estimate.
			With a suitable choice of $\kappa$, we have proven in Section~\ref{stability-analysis} that this stabilization yields
			a mesh-independent stability condition of the form
			$\Delta t \leq C\sigma_s/\norm{E_x}_{\infty}$ in the diffusion limit.
		\end{remark}
		%}
	
	\begin{remark}
		Several previous works employ Hermite polynomials for the velocity discretization \cite{2000JinBoltzmannDiffusive,2026DingDGBoltzmannDiffusive,1999NumericalDriftDiffusion,2014DimarcoImexRKBoltzmannPoisson,2025LiuAPNNBoltzmannDiffusiveInverse,2019StochastiBipolarSemiconductorBoltzmann}. This technique is equivalent to the moment method and perform effectively especially in the diffusion limit, as a relatively small number of Hermite quadrature points can still capture the diffusion limit well. However, when $\veps\approx 1$ and $\sigma_s \approx 0$, the system approaches the collisionless Vlasov regime, in which substantially higher velocity resolution is required. The differentiation matrix used to approximate $\partial_v$ can become severely ill-conditioned when increasing the number of Hermite modes or quadrature points. {Moreover, the numerical stability of Hermite
		collocation methods can be sensitive to the choice
		of the weighting function, the scaling parameter,
		and the phase-space resolution \cite{2007LeBourdiecPhDThesis,2006LeBourdiecVPHermite,2011ShenSpectral}. For instance, numerical instabilities have been
		observed in long-time simulations of nonlinear
		Landau damping using Hermite collocation methods,
		even with a relatively large number of velocity
		collocation points
		\cite{2007LeBourdiecPhDThesis}}.
	\end{remark}
	
	\subsection{High order time discretization for the SBE}
	To achieve high order accuracy in time, we employ globally stiffly accurate (GSA) IMEX RK time discretization. An $s$-stage IMEX-RK scheme is characterized by a double Butcher tableau:
	\begin{align*} 
		& \begin{array}{c|c}
			\tilde{c} & \tilde{\mathcal{A}} \\
			\hline
			\rule{0pt}{2.5ex}
			& \tilde{b}^T
		\end{array},
		& \begin{array}{c|c}
			c & \mathcal{A} \\
			\hline
			\rule{0pt}{2.5ex}
			& b^T
		\end{array} 
		\label{Butcher-tableau}.
	\end{align*}
	Here, $\tilde{\mathcal{A}} = (\tilde{a}_{ij})_{s\times s}\in \mbR^{s\times s}$ and $\mathcal{A} = ({a}_{ij})_{s\times s}\in \mbR^{s\times s}$ are the coefficient matrices of the explicit and implicit discretizations, respectively. The matrix $\tilde{\mathcal{A}}$ is strictly lower triangular, namely, $\tilde{a}_{ij} = 0$ for $j\geq i$, whereas $\mathcal{A}$ is lower triangular and therefore defines a diagonally implicit Runge--Kutta scheme. The vectors $\tilde{c} = (\tilde{c}_i)_s, c = (c_i)_s, \tilde{b} = (\tilde{b}_i)_s, b = (b_i)_s\in \mbR^{s}$ satisfy that
	\begin{equation*}
		\tilde{c}_i = \sum_{j = 1}^{i-1} \tilde{a}_{ij},\quad {c}_i = \sum_{j = 1}^{i} {a}_{ij},\quad i = 1,2,\cdots,s.
	\end{equation*}
	An IMEX-RK scheme is said to be GSA
	\cite{2013IMEXDiffusionLimit,2014IMEXRKBoltzmannPoissonSemiconductors}
	if
	\begin{equation*}
		\tilde{c}_s = c_s = 1,\;\text{and } b_j = a_{sj},\, \tilde{b}_j = \tilde{a}_{sj},\,j = 1,2,\cdots,s.
	\end{equation*}
	For the second and third order time discretization, we apply the ARS(2,2,2) and ARS(4,4,3) \cite{2013IMEXDiffusionLimit,1997IMEXRKmethods}, respectively. The corresponding Butcher tableaux are provided in \ref{Butcher-tableau-ARS-details}.
	
	\subsection{Fully discrete scheme for the SBE}
	In this subsection, we apply the GSA IMEX-RK time discretization with Butcher tableau \eqref{Butcher-tableau} to further discretize the semi-implicit DG-FD-P scheme \eqref{semi-implicit-SBE}. The fully discretized IMEX-DG-FD-P scheme for the SBE is given as follows. With the given $\rho_h^n,\{g_{h,j}^n\}_j \in V_h^k$, find $\rho_h^{n+1,(l)},\{g_{h,j}^{n+1,(l)}\}_j \in V_h^k$ with $l = 1,2,\cdots,s$ such that the following equations hold for all $\phi,\psi\in V_h^k$,
	\begin{equation}
		\begin{split}
			\bdp{\rho_h^{n+1,(l)},\phi} 
			& = \bdp{\rho_h^{n},\phi}
			- \Delta t \sum_{i = 1}^l a_{li} \bdp{\mcD_{h} \bdp{\bda{vg^{n+1,(i)}_{h}}_h ,\phi} + \kappa \norm{E}_{\infty} p_h(\rho_h^{n+1,(i)},\phi)}, \\
			\veps^2 \bdp{g_{h,j}^{n+1,(l)},\psi} 
			& = \veps^2 \bdp{g_{h,j}^{n},\psi}
			- \veps \Delta t \sum_{i = 1}^{l-1} \tilde{a}_{li} \bdp{ \tilde{b}_{h,v_j}(g_h^{n+1,(i)}, \psi)
				+  \tilde{a}_{h,v_j}\bdp{g_h^{n+1,(i)}, \psi; E}}  \\
			&- \Delta t \sum_{i = 1}^{l} {a}_{li}\bdp{ - v_j \mcD^{*}_{h} \bdp{\rho_h^{n+1,(i)} , \psi} M_j 
				+ \frac{v_j}{\theta} \bdp{E\rho_h^{n+1,(i)}, \psi} M_j 
				+ {\sigma_s} ( g_{h,j}^{n+1,(i)}, \psi)},\\
			j &= 1,2,\cdots,N_v.
		\end{split}
		\label{fully-discretization-SBE}
	\end{equation}
	With the GSA IMEX-RK discretization, we have
	\begin{equation*}
		\rho_h^{n+1} = \rho_h^{n+1,(s)}, g_{h,j}^{n+1} = g_{h,j}^{n+1,(s)}, j = 1,2,\cdots, N_v. 
	\end{equation*}
	In conclusion, the IMEX$r$-DG$p$-FD$q$-P scheme for the SBE is established, where $r,p,q$ denote the accuracy of time, space, and velocity discretization.
	
	\subsection{Formal asymptotic analysis}
	In this subsection, we perform a formal asymptotic analysis for the proposed IMEX-DG-FD-P scheme as $\veps\rightarrow 0$ to verify its AP property.  Formally taking the limit 
	$\veps\rightarrow 0$ in the fully discrete IMEX-DG-FD-P scheme 
	\eqref{fully-discretization-SBE}, we obtain the following limiting scheme. With the given $\rho_h^n,\{g_{h,j}^n\}_j \in V_h^k$, find $\rho_h^{n+1,(l)},\{g_{h,j}^{n+1,(l)}\}_j \in V_h^k$ with $l = 1,2,\cdots,s$ such that the following equations hold for all $\phi,\psi\in V_h^k$,
	\begin{subequations}
		\begin{align}
			\bdp{\rho_h^{n+1,(l)},\phi} 
			& = \bdp{\rho_h^{n},\phi}
			- \Delta t \sum_{i = 1}^l a_{li} \bdp{\mcD_{h} \bdp{\bda{vg^{n+1,(i)}_{h}}_h ,\phi} + \kappa \norm{E}_{\infty} p_h(\rho_h^{n+1,(i)},\phi)}, \\
			{\sigma_s} ( g_{h,j}^{n+1,(l)}, \psi) & = v_j \mcD^{*}_{h} \bdp{\rho_h^{n+1,(l)} , \psi} M_j 
			- \frac{v_j}{\theta} \bdp{E\rho_h^{n+1,(l)}, \psi} M_j,  \label{discretization-DD-J} \\
			\rho_h^{n+1} &= \rho_h^{n+1,(s)},\; g_{h,j}^{n+1} = g_{h,j}^{n+1,(s)},\quad j = 1,2,\cdots,N_v.
		\end{align}
	\end{subequations}
	Multiplying \eqref{discretization-DD-J} by $\omega_j v_j$ and summing over $v_j$ yields
	\begin{equation*}
		\begin{split}
			{\sigma_s}  \bdp{\bda{vg_{h}^{n+1,(l)}}_h, \psi} & = \mcD^{*}_{h} \bdp{\bda{ v^2\rho_h^{n+1,(l)} M}_h , \psi} 
			- \frac{1}{\theta} \bdp{E\bda{v^2\rho_h^{n+1,(l)} M}_h, \psi} \\
			& = \mu_2 \mcD^{*}_{h} \bdp{\rho_h^{n+1,(l)} , \psi} - \frac{\mu_2}{\theta} \bdp{E {\rho_h^{n+1,(l)}}, \psi}.
		\end{split}
	\end{equation*}
	The diffusion limit scheme can also be written as
	\begin{subequations}
		\label{discretization-DD}
		\begin{align}
			\bdp{\rho_h^{n+1,(l)},\phi} 
			& = \bdp{\rho_h^{n},\phi}
			- \Delta t \sum_{i = 1}^l a_{li} \bdp{\mcD_{h} \bdp{\bda{vg^{n+1,(i)}_{h}}_h ,\phi} + \kappa \norm{E}_{\infty} p_h(\rho_h^{n+1,(i)},\phi)}, \\
			{\sigma_s}  \bdp{\bda{vg_{h}^{n+1,(l)}}_h, \psi} & =  \mu_2 \mcD^{*}_{h} \bdp{\rho_h^{n+1,(l)} , \psi} - \frac{\mu_2}{\theta} \bdp{E {\rho_h^{n+1,(l)}}, \psi},\label{discretization-DD-J-2} \\
			\rho_h^{n+1} &= \rho_h^{n+1,(s)},\; g_{h,j}^{n+1} = g_{h,j}^{n+1,(s)},\quad j = 1,2,\cdots,N_v,
		\end{align}
	\end{subequations}
	where $\mu_2 = \bda{v^2M}_h \approx \bda{v^2M} = \theta$. Based on the analysis in \cite{2014ExponentiallyTrapezoidalRule}, the discrete moment of Maxwellian distribution $\mu_2$ gives an exponentially convergence of $\theta$ with respect to $h_v$. Thus the scheme \eqref{discretization-DD} actually provides a LDG discretization of 
	\begin{subequations}
		\begin{align}
			&\rho_t + J_x = 0,\\
			& \sigma_s J = - \theta \rho_x - E \rho. \label{DD}
		\end{align}
	\end{subequations}
	\begin{remark}
		The penalty term provides stabilization in the DG discretization of \eqref{DD}. We take backward first order scheme with alternating left-right flux for \eqref{DD} as example:
		\begin{subequations}
			\begin{align}
				&\dfrac{\overline{\rho}_i^{n+1} - \overline{\rho}_i^{n}}{\Delta t} + \dfrac{\overline{J}_{i}^{n+1} - \overline{J}_{i-1}^{n+1}}{h_x} = 0,\label{DD-scheme-1-rho}\\
				&\sigma_s \overline{J}_{i}^{n+1} = - \theta\dfrac{\overline{\rho}_{i+1}^{n+1} - \overline{\rho}_{i}^{n+1}}{h_x} - \overline{E}_{i}\overline{\rho}_{i}^{n+1}.\label{DD-scheme-1-J}
			\end{align}
		\end{subequations}
		Substituting \eqref{DD-scheme-1-J} into \eqref{DD-scheme-1-rho}, we obtain 
		\begin{equation*}
			\dfrac{\overline{\rho}_i^{n+1} - \overline{\rho}_i^{n}}{\Delta t} - \dfrac{1}{\sigma_s}\dfrac{\overline{E}_{i}\overline{\rho}_{i}^{n+1} - \overline{E}_{i-1}\overline{\rho}_{i-1}^{n+1}}{h_x} = \dfrac{\theta}{\sigma_s} \dfrac{\overline{\rho}_{i+1}^{n+1} - 2\overline{\rho}_{i}^{n+1} + \overline{\rho}_{i-1}^{n+1}}{h_x^2}.
		\end{equation*}
		We observe that the discretization of the convective term 
		$-(E\rho)_x$ is fixed by the choice of the alternating numerical flux. 
		More precisely, it always takes the form
		\[
		-
		\dfrac{
			\overline{E}_i\overline{\rho}_i
			-
			\overline{E}_{i-1}\overline{\rho}_{i-1}
		}{h_x},
		\]
		regardless of the sign of the electric field $E$. However, the proper 
		upwind direction for $-(E\rho)_x$ depends on the sign of its characteristic 
		velocity $-E$. Therefore, a fixed choice of alternating flux may correspond 
		to a downwind discretization in regions where the sign of $E$ is unfavorable, 
		which can lead to a loss of stability. To provide additional stabilization, we introduce the penalty term into 
		\eqref{DD-scheme-1-rho}, leading to
		\begin{equation}
			\begin{aligned}
				&\dfrac{\overline{\rho}_i^{n+1} - \overline{\rho}_i^{n}}{\Delta t} + \dfrac{\overline{J}_{i}^{n+1} - \overline{J}_{i-1}^{n+1}}{h_x} = \dfrac{\norm{E}_\infty}{2\sigma_s} \dfrac{\overline{\rho}_{i+1}^{n+1} - 2\overline{\rho}_{i}^{n+1} + \overline{\rho}_{i-1}^{n+1}}{h_x} \\
				&\qquad\Rightarrow \dfrac{\overline{\rho}_i^{n+1} - \overline{\rho}_i^{n}}{\Delta t} + \dfrac{\widehat{J}_{i+\frac12}^{n+1} - \widehat{J}_{i-\frac12}^{n+1}}{h_x} = 0,
			\end{aligned}
		\end{equation}  
		where the modified numerical flux $\widehat{J}_{i+\frac12}^{n+1}$ is given by
		\begin{equation*}
			\begin{split}
				\widehat{J}_{i+\frac12}^{n+1} = & \overline{J}_{i}^{n+1} - \dfrac{\norm{E}_{\infty}}{2\sigma_s}\bdp{\overline{\rho}_{i+1}^{n+1} - \overline{\rho}_{i}^{n+1}} \\
				= & \dfrac{1}{\sigma_s}\bdp{ - \overline{E}_{i}\overline{\rho}_{i}^{n+1}  - \dfrac{\norm{E}_{\infty}}{2}\bdp{\overline{\rho}_{i+1}^{n+1} - \overline{\rho}_{i}^{n+1}} - {\theta}\dfrac{\overline{\rho}_{i+1}^{n+1} - \overline{\rho}_{i}^{n+1}}{h_x} }.
			\end{split}
		\end{equation*}
		Hence, the penalty term introduces additional dissipation through the jump 
		of $\rho_h$ across the interface $x_{i+\frac12}$ and incorporates information 
		from both neighboring cells into the numerical flux. A rigorous energy 
		stability analysis of the penalty term in the diffusion limit is provided in 
		Proposition~\ref{energy-analysis-DD-limit}.
	\end{remark}

	\subsection{Schur complement for the SBE}
	To efficiently implement the proposed scheme and avoid solving the large 
	coupled linear system for $\rho_h$ and $\{g_{h,j}\}_j$ directly, we employ 
	a Schur complement reduction for the matrix form of 
	\eqref{fully-discretization-SBE}. This strategy is similar to that proposed 
	in \cite{2021PengAPDG-IMEX-S}.
	
	Let $\bmD$ and $\bmD^*$ denote the matrix representations of the DG 
	operators $\mcD_h$ and $\mcD_h^*$, respectively. Let $\bmM$ be the spatial 
	mass matrix, $\bmM_E$ the matrix associated with the electric field term 
	$(E\,\cdot,\cdot)$ in the microscopic equation, and $\bmP$ the matrix 
	corresponding to the penalty term. Moreover, let 
	$\bm{\rho}^{n+1,(l)}$ and $\{\bmg_j^{n+1,(l)}\}_j$ denote the coefficient 
	vectors associated with $\rho_h^{n+1,(l)}$ and 
	$\{g_{h,j}^{n+1,(l)}\}_j$, respectively. At the $l$th $(l>1)$ RK stage, the fully discrete system can then be 
	written in the block form
	\begingroup
	\footnotesize\setlength{\arraycolsep}{2.25pt}
	\begin{equation}
		\label{matrix-form}
		\begin{bmatrix}
			\bmM + {a_{ll} \kappa \Delta t \norm{E}_{\infty} \bmP} & a_{ll}\Delta t v_1 w_1 \bmD & a_{ll}\Delta t v_2 w_2\bmD
			& \cdots & a_{ll}\Delta t v_{N_v} w_{N_v} \bmD \\
			- a_{ll}\Delta t v_1 M_1 \bmL  & \bm{\Theta}^{(l)} & \bm{0} & \cdots & \bm{0} \\
			- a_{ll}\Delta t v_2 M_2 \bmL  & \bm{0} & \bm{\Theta}^{(l)} & \cdots & \bm{0} \\
			\vdots & \vdots & \vdots & \ddots & \vdots \\
			- a_{ll}\Delta t v_{N_v} M_{N_v}\bmL  & \bm{0} & \bm{0} & \cdots & \bm{\Theta}^{(l)}
		\end{bmatrix}
		\begin{bmatrix}
			\bm{\rho}^{n+1,(l)} \\
			\bmg_1^{n+1,(l)} \\
			\bmg_2^{n+1,(l)} \\
			\vdots \\
			\bmg_{N_v}^{n+1,(l)}
		\end{bmatrix} = 
		\begin{bmatrix}
			\bmb_0^{n+1,(l)} \\
			\bmb_1^{n+1,(l)} \\
			\bmb_2^{n+1,(l)} \\
			\vdots \\
			\bmb_{N_v}^{n+1,(l)}
		\end{bmatrix},
	\end{equation}
	\endgroup
	where $\bmL = \bmD^* - \bmM_E/\theta$ and $\Theta^{(l)} = \veps^2 \bmM + \sigma_s a_{ll} \Delta t \bmM$.
	The vectors $\{\bmb_j^{n+1,(l)}\}_{j=0}^{N_v}$ depend only on the numerical 
	solution at time level $t^n$ and the already computed RK stages. From the $j$th microscopic block row of \eqref{matrix-form}, we obtain
	\begin{equation}
		\bmg_j^{n+1,(l)} = \bm{\Theta}^{(l),-1} 
		\bdp{ \bmb_j^{n+1,(l)} + a_{ll} \Delta t v_j M_j \bmL \bm{\rho}^{n+1,(l)}},\; j = 1,2,\cdots,N_v. \label{gsolve_semiconductor}
	\end{equation}
	The inverse matrix $\bm{\Theta}^{(l),-1} $ can be calculated simply as it is block diagonal. Substituting \eqref{gsolve_semiconductor} into the first block row of \eqref{matrix-form} yields the Schur complement system
	\begin{equation}
		\begin{split}
			\bdp{\bmM + {a_{ll} \kappa \Delta t \norm{E}_{\infty} \bmP} + a^2_{ll} \Delta t^2 \mu_2\bmD \bm{\Theta}^{(l),-1} \bmL } \bm{\rho}^{n+1,(l)} = \widetilde{\bmb}_0^{n+1,(l)},
		\end{split}
		\label{Schur-rho}
	\end{equation}
	where
	\begin{equation*}
		\widetilde{\bmb}_0^{n+1,(l)} = \bmb_0^{n+1,(l)} - a_{ll} \Delta t \sum_{j=1}^{N_v} \omega_j v_j \bmD \bm{\Theta}^{(l),-1} \bmb_j^{n+1,(l)}.
	\end{equation*}
	Therefore, instead of solving the full coupled system 
	\eqref{matrix-form}, we first solve the reduced Schur complement system 
	\eqref{Schur-rho} for $\bm{\rho}^{n+1,(l)}$ and then recover each 
	$\bmg_j^{n+1,(l)}$ from \eqref{gsolve_semiconductor}. For the IMEX-RK schemes used in this paper, $a_{11}=0$ in the first stage $(l=1)$.
	We therefore set $\bm{\rho}^{n+1,(1)} = \bm{\rho}^{n}$ and $\bm{g}_j^{n+1,(1)} = \bm{g}_j^{n}$, $j = 1,2,\cdots,N_v$, so no linear solve is required for the first stage. This reduction 
	substantially decreases the size of the coupled linear system and leads to 
	a more efficient implementation of the proposed IMEX-DG-FD-P scheme.

	\subsection{Picard iteration for the SBE with Poisson equation}
	In this subsection, we consider the SBE coupled with the Poisson equation, 
	which provides a more realistic model for semiconductor devices:
	\begin{equation}
		\label{SBE-Poisson}
		\begin{cases}
			\veps \partial_t f + \bdp{v\partial_{x}f - E\partial_{v}f} = \dfrac{\sigma_s}{\veps} Q(f) + \veps G,\\
			E = -\partial_x \Phi,\quad -\gamma E_x = \rho - \rho_d. 
		\end{cases}
	\end{equation}
	Here, $\gamma$ denotes the scaled Debye length, and $\rho_d$ is the doping 
	profile. In this work, the Poisson equation is discretized by the LDG method; see, e.g.,
	\cite{2006ReviewLDG,2001SuperconvergenceLDGElliptic,
		2000PrioriAnalysisLDGElliptic,2002UnifiedAnalysisElliptic,2026PanWBTECSG}. Let $\mcB$ denote the discrete Poisson solver that maps the charge density 
	$\rho_h$ to the corresponding discrete electric field and electric potential,
	\[
	(E_h;\Phi_h)=\mcB(\rho_h).
	\]
	To resolve the nonlinear coupling between the SBE and the Poisson equation, 
	we employ a Picard iteration within each stage of the IMEX-DG-FD-P scheme. As before, the source term $G$ is omitted in the numerical discretization for simplicity.
	With the given $\rho_h^n,\{g_{h,j}^n\}_j \in V_h^k$, find $\rho_h^{n+1,(l,m)},\{g_{h,j}^{n+1,(l,m)}\}_j \in V_h^k$ with $l = 1,2,\cdots,s$ such that the following equations hold for all $\phi,\psi\in V_h^k$, $m = 1,2,\cdots$
	\begin{equation*}
		\begin{split}
			&\bdp{\rho_h^{n+1,(l,m)},\phi} 
			=  \bdp{\rho_h^{n},\phi}
			- \Delta t \sum_{i = 1}^{l-1} a_{li} \bdp{\mcD_{h} \bdp{\bda{vg^{n+1,(i)}_{h}}_h ,\phi} + \kappa \norm{E}_{\infty}^{n+1,(i)} p_h(\rho_h^{n+1,(i)},\phi)} \\
			&\qquad - \Delta t a_{ll} \bdp{\mcD_{h} \bdp{\bda{vg^{n+1,(l,m)}_{h}}_h ,\phi} + \kappa \norm{E_h^{n+1,(l,m-1)}}_{\infty} p_h(\rho_h^{n+1,(l,m)},\phi)}, \\
			&\veps^2 \bdp{g_{h,j}^{n+1,(l,m)},\psi} 
			=  \veps^2 \bdp{g_{h,j}^{n},\psi}
			- \veps \Delta t \sum_{i = 1}^{l-1} \tilde{a}_{li} \bdp{ \tilde{b}_{h,v_j}(g_h^{n+1,(i)}, \psi)
				+  \tilde{a}_{h,v_j}\bdp{g_h^{n+1,(i)}, \psi; E_h^{n+1,(i)}}}  \\
			&\qquad - \Delta t \sum_{i = 1}^{l-1} {a}_{li}\bdp{ - v_j \mcD^{*}_{h} \bdp{\rho_h^{n+1,(i)} , \psi} M_j 
				+ \frac{v_j}{\theta} \bdp{E_h^{n+1,(i)}\rho_h^{n+1,(i)}, \psi} M_j 
				+ {\sigma_s} ( g_{h,j}^{n+1,(i)}, \psi)}\\
			&\qquad - \Delta t {a}_{ll}\bdp{ - v_j \mcD^{*}_{h} \bdp{\rho_h^{n+1,(l,m)} , \psi} M_j 
				+ \frac{v_j}{\theta} \bdp{E_h^{n+1,(l,m-1)}\rho_h^{n+1,(l,m)}, \psi} M_j 
				+ {\sigma_s} ( g_{h,j}^{n+1,(l,m)}, \psi)}, \\
			& \quad j = 1,2,\cdots,N_v, \\
			&\left(E_h^{n+1,(l,m)};\Phi_h^{n+1,(l,m)}\right)  = \mcB(\rho_h^{n+1,(l,m)}),
		\end{split}
		\label{fully-discretization-SBE-Poisson}
	\end{equation*}
	where $E_h^{n+1,(l,0)} = E_h^{n+1,(l-1)}$ and  $\rho_h^{n+1,(l,0)} = \rho_h^{n+1,(l-1)}$. The stopping criteria is set as
	\begin{equation*}
		\norm{\rho_h^{n+1,(l,m)} - \rho_h^{n+1,(l,m-1)}}\leq \mathrm{tol}.
	\end{equation*}
	In our numerical tests, we take $\mathrm{tol} = 10^{-8}$. If the Picard iteration at the $l$th RK stage converges after
	$N$ iterations, we set $\rho_h^{n+1,(l)} = \rho_h^{n+1,(l,N)}$, $g_{h,j}^{n+1,(l)} = g_{h,j}^{n+1,(l,N)}$, $j = 1,2,\cdots,N_v$. In this way, the nonlinear coupling between the SBE and the Poisson equation is resolved through a sequence of linearized problems at each IMEX stage.

	\section{Stability Analysis}
	\label{stability-analysis}
	In this section, we impose periodic boundary conditions
	in the spatial variable. Homogeneous numerical
	boundary fluxes are prescribed for the microscopic component:
	\begin{equation*}
		\widehat{g}_{h,1/2}^{\,n}(x)
		= \widehat{g}_{h,N_v+1/2}^{\,n}(x)
		= 0,
		\qquad x\in\Omega_x,\quad n\geq 0.
	\end{equation*}
	In addition, we assume that the microscopic component $g$ has compact support in velocity space and vanishes for $\abs{v}\geq v_{\max}>0$. This assumption may be replaced by suitable
	decay assumptions on $g$ as $|v|\to\infty$, which will give a more accurate but parallel result. 
	\subsection{Discrete energy and auxiliary results}
	In this subsection, we define the discrete energy and collect several DG identities
	and inverse inequalities used in the stability analysis.
	\begin{definition}
		We define the discrete energy for the microscopic component $g$:
		\begin{equation*}
			|||g|||_{h,M}^2 = \sum_{j} \omega_j \norm{g_{h,j}}^2 M_j^{-1}.
		\end{equation*}
		For any given $\mu\in[0,1]$, the discrete energy for our IMEX-DG-FD-P scheme is defined as
		\begin{equation*}
			\mcE_{\mu}^{n} = ||\rho^n||^2 + \varepsilon^2 |||g^n|||_{h,M}^2 + (1 - \mu) \sigma_s \Delta t |||g^n|||_{h,M}^2.
		\end{equation*}
		We say that the energy $\mcE_\mu$ of IMEX-DG-FD-P scheme is \textbf{$\mu$-mesh-independent-stable} on a fixed time interval $[0,T]$ if $\mcE_{\mu}^{n}$ satisfies,
		\begin{equation}
			\mcE_{\mu}^{n+1} \leq (1 + C \Delta t) \mcE_{\mu}^{n} \leq \exp(CT) \mcE_{\mu}^{0}, \label{mu-stable}
		\end{equation}
		where the positive constant $C$ is independent of mesh size $h_x$ and $h_v$ with the time step $\Delta t = \mcO(C^{-1})$. Besides, we say that the IMEX-DG-FD-P scheme is conditionally $\mu$-stable while the time step size $\Delta t$ is related to the mesh size $h_x$ and $h_v$. The discrete energy satisfy \eqref{mu-stable} with $C$ is independent of mesh size $h_x$ and $h_v$ as well.
	\end{definition}
	
	\begin{lemma}
		$
		\jump{\phi \psi}_{i-\frac{1}{2}} = \av{\phi}_{i-\frac{1}{2}}
		\jump{\psi}_{i-\frac{1}{2}} + \av{\psi}_{i-\frac{1}{2}}
		\jump{\phi}_{i-\frac{1}{2}}.
		$
	\end{lemma}
	
	%\begin{proof}
	%	It can be proven by
	%	\begin{equation}
		%		\begin{split}
			%			\jump{\phi \psi} &= \phi^-\psi^- - \phi^+\psi^+ \\
			%			& = \dfrac{1}{2}\bdp{\phi^-\psi^- -\phi^-\psi^+ + \phi^+\psi^- - \phi^+\psi^+} + \dfrac{1}{2}\bdp{\phi^-\psi^- + \phi^-\psi^+ - \phi^+\psi^- - \phi^+\psi^+} \\
			%			& = \dfrac{1}{2} \bdp{\phi^- + \phi^+} (\psi^- - \psi^+) + 
			%			\dfrac{1}{2} \bdp{\phi^- - \phi^+} (\psi^- + \psi^+) \\
			%			& = \av{\phi} \jump{\psi} + \av{\psi} \jump{\phi}.
			%		\end{split}	
		%	\end{equation}
	%\end{proof}
	
	%\begin{lemma}
	%	
	%\begin{equation}
	%\begin{split}
	%	\sum_i (\breve{\phi})_{i-\frac{1}{2}} \jump{\psi}_{i-\frac{1}{2}} &= \sum_i \phi^-_{i-\frac{1}{2}} \jump{\psi}_{i-\frac{1}{2}} \\
	%	& = \sum_i \phi^-_{i-\frac{1}{2}} \bdp{\psi^-_{i-\frac{1}{2}} - \psi^+_{i-\frac{1}{2}}}
	%\end{split}
	%\end{equation}
	%\end{lemma}
	
	\begin{lemma}
		Under the periodic boundary conditions in space $\Omega_x$, we have that
		\begin{equation*}
			\mcD_{h}(\phi,\psi) = \mcD_{h}^{*}(\psi,\phi),\;
			\forall\phi,\psi\in V_h^k,\;
			\bmD = (\bmD^{*})^T.
		\end{equation*}
		This identity expresses the adjoint relation between $\mcD_{h}$ and $\mcD_{h}^*$.
	\end{lemma}
	
	\begin{lemma}
		\label{E-inequality}
		If $E\in W^{1,\infty}(\Omega_x)$, then
		\begin{equation}
			\norm{E - \overline{E}_i}_{L^{\infty}(I_i)} \leq \dfrac{1}{2} h_i \norm{E_x}_{L^{\infty}(I_i)}\leq \dfrac{1}{2} \sigma h_x \norm{E_x}_{L^{\infty}(I_i)}.
		\end{equation}
	\end{lemma}
	
	%\begin{proof}
	%	We have that
	%	\begin{equation}
		%		\begin{split}
			%			D_{h,v}^{\mathrm{up}}(\phi,\psi) &= - \sum_i \int_{I_i}v \phi \, \partial_x \psi \, \dd{x}
			%			+ \sum_i (\widehat{v\phi})_{i-\frac{1}{2}} \jump{\psi}_{i-\frac{1}{2}} \\
			%			&=  \sum_i \int_{I_i} v \partial_x \phi \, \psi \, \dd{x}
			%			- \sum_i v \jump{\phi \psi}_{i-\frac{1}{2}} + \sum_i (\widehat{v\phi})_{i-\frac{1}{2}} \jump{\psi}_{i-\frac{1}{2}} \\
			%			& = \sum_i \int_{I_i} v \partial_x \phi \, \psi \, \dd{x}
			%			- \sum_i v \bdp{\jump{\phi}\av{\psi} + \jump{\psi}\av{\phi}}_{i-\frac{1}{2}} + \sum_i (\widehat{v\phi})_{i-\frac{1}{2}} \jump{\psi}_{i-\frac{1}{2}} \\
			%			& = \sum_i \int_{I_i} v \partial_x \phi \, \psi \, \dd{x}
			%			- \sum_i \bdp{v\jump{\phi}\av{\psi} + \jump{\psi} \bdp{\av{v\phi} - \widehat{v\phi}}}_{i-\frac{1}{2}} \\
			%			& = \sum_i \int_{I_i} v \partial_x \phi \, \psi \, \dd{x}
			%			- \sum_i \bdp{v\jump{\phi}\av{\psi} - \jump{\psi} \dfrac{1}{2}|vn|\jump{v\phi}}_{i-\frac{1}{2}} \\
			%			& = \sum_i \int_{I_i} v \partial_x \phi \, \psi \, \dd{x}
			%			- \sum_i \bdp{\jump{\phi}\bdp{\av{v\psi} - \dfrac{1}{2}|vn|\jump{v\psi}} }_{i-\frac{1}{2}} \\
			%			& = \sum_i \int_{I_i} \partial_x \phi \, \psi \, \dd{x}
			%			- \sum_i \jump{\phi}_{i-\frac{1}{2}} \breve{\bdp{v\psi}}_{i-\frac{1}{2}} \\
			%			& = D_{h,v}^{\mathrm{up},*}(\psi,\phi).
			%		\end{split}
		%	\end{equation}
	%\end{proof}
	\begin{lemma}
		\label{InverseInequality1}
		The following inverse inequalities will be frequently used, 
		and they are fairly standard in finite element analysis \cite{2002InverseEqualities}: 
		there exist constants $C_{inv} = C_{inv}(k)$ and $\widehat{C}_{inv} = \widehat{C}_{inv}(k)$ 
		such that for any $\phi \in P^k([a,b])$,
		\begin{equation*}
			(b - a)^2 \int_a^b |\phi'(x)|^2 \, dx 
			\le \widehat{C}_{inv} \int_a^b |\phi(x)|^2 \, \dd{x},
		\end{equation*}
		\begin{equation*}
			(b - a)\max_{x\in[a,b]}\{\phi^2(x)\} \leq C_{inv} \int_a^b |\phi(x)|^2 \dd{x}.
		\end{equation*}
	\end{lemma}
	\begin{lemma}[Inverse inequalities in $V_h^k$]
		\label{InverseInequalityVh}
		It follows from Lemma~\ref{InverseInequality1} that, for any $u_h \in V_h^k$, the following local estimates hold:
		\begin{equation*}
			\begin{aligned}
				\|u_h\|_{L^\infty(I_i)}^2
				\le C_{inv} h_i^{-1}
				\|u_h\|_{L^2(I_i)}^2, \qquad
				\|\partial_x u_h\|_{L^2(I_i)}^2
				\le \widehat{C}_{inv} h_i^{-2}
				\|u_h\|_{L^2(I_i)}^2.
			\end{aligned}
		\end{equation*}
		Consequently, the following global estimates hold similarly:
		\begin{equation*}
			\begin{aligned}
				\|u_h\|_{\infty}^2
				\le C_{inv} h_x^{-1}
				\|u_h\|^2, \qquad
				\|\partial_x u_h\|^2
				\le \widehat{C}_{inv} h_x^{-2}
				\|u_h\|^2.
			\end{aligned}
		\end{equation*}
		Moreover, the trace of $u_h$ satisfies that
		\begin{equation*}
			\begin{aligned}
				\sum_{i} |\jump{u_h}|_{i-\frac{1}{2}}^2
				\le {4C_{inv}}h_x^{-1}
				\|u_h\|^2.
			\end{aligned}
		\end{equation*}
	\end{lemma}
	We will use standard inequalities and identities, such as Young's inequality $ab \leq \alpha a^2 + b^2/(4\alpha)$ for $\alpha > 0$ and Abel transformation, without explicit mention.
	
	\subsection{Energy analysis for the IMEX-DG-FD-P scheme}
	\label{Energy-analysis-for-SBE}
	
	In this subsection, we present an energy analysis of our IMEX-DG-FD-P scheme for the SBE. We establish two energy estimates in Propositions~\ref{energy-analysis-eps-unified} and~\ref{energy-analysis-DD-limit}. To motivate these estimates, we first examine the energy evolution at the continuous level, where we derive the following identity:
	\begin{equation}
		\frac12\dfrac{\dd}{\dd{t}} \bdp{\norm{\rho}^2 + \veps^2 |||g|||_M^2} + \dfrac{\veps}{2\theta}\iint_{\Omega_x\times\Omega_v} E v g^2 M^{-1}\,\dd{x} \dd{v} + \dfrac{1}{\theta} \iint_{\Omega_x\times\Omega_v} E v \rho g\,\dd{x} \dd{v} + \sigma_s |||g|||_M^2 = 0,  
		\label{total-energy-relation-kinetic}
	\end{equation} 
	where $|||\cdot|||_{M}$ is defined as
	\begin{equation}
		|||g|||_{M}^2  = \iint_{\Omega_x\times\Omega_v} g^2 M^{-1} \dd{x}\dd{v},\quad g\in L^2(\Omega_x; L^2(\Omega_v;M^{-1},\dd{v})).
	\end{equation}
	For $\sigma_s > 0$, in the diffusion limit, a direct application of Young's inequality to the field coupling yields an upper bound for the density energy with growth rate proportional to \(\|E\|_\infty^2/\sigma_s\), namely,
	\begin{equation}
		\norm{\rho(t)}^2 \leq \exp(C\norm{E}_{\infty}^2 t /\sigma_s) \norm{\rho(0)}^2. \label{energy-relation-kinetic}
	\end{equation}
	However, if we consider the energy relation of the DDE \eqref{DDE}, we find the following energy identity:
	\begin{equation}
		\frac{1}{2} \dfrac{\dd}{\dd{t}} \norm{\rho}^2 + D \norm{\rho_x}^2 / \sigma_s = \dfrac{D}{2\sigma_s \theta} \int_{\Omega_x} E_x \rho^2 \dd{x}. \label{total-energy-relation-macro}
	\end{equation}
	The density energy therefore satisfies,
	\begin{equation}
		\norm{\rho(t)}^2 \leq \exp(C\norm{E_x}_{\infty} t /\sigma_s) \norm{\rho(0)}^2. \label{energy-relation-macro}
	\end{equation}
	The estimate involving \(\|E_x\|_\infty\) captures the dependence on spatial variations of the electric field and recovers energy dissipation for constant electric fields. In this subsection, we will present the stability analysis of our proposed scheme, which is motivated by \eqref{total-energy-relation-kinetic}-\eqref{energy-relation-macro}. The analysis contains a $\veps$-uniform result corresponding to \eqref{energy-relation-kinetic} and a interesting and more accurate result in the diffusion limit $\veps = 0$ corresponding to \eqref{energy-relation-macro}.
	
	\begin{lemma}
		\label{orthogonal-of-g}
		Suppose that $\langle g_h^0\rangle_h = 0$.
		Then the numerical solution $\{g_{h,j}^n\}_j$ remains
		orthogonal to $\Span\{M\}$ with respect to the discrete
		inner product $\langle\cdot,\cdot\rangle_h$, namely,
		\begin{equation}
			\langle g^n_h\rangle_h = \langle g^n_h,M\rangle_h = \sum_j \omega_j g^n_{h,j} = 0,\; \forall n\geq 0.
		\end{equation}
	\end{lemma}
	\begin{proof}
		We proceed by induction. Suppose that at time level $t^n$, $\bda{g_{h}^n}_h = 0$. We then prove that at $t^{n+1}$, $\bda{g_{h}^{n+1}}_h = 0$.  First, the operator $\tilde{a}_{h,v}$ satisfy that
		\begin{equation*}
			\begin{split}
				\bda{\tilde{a}_{h,v}\bdp{g_{h}^n, \psi; E}}_h 
				= &\sum_j \omega_j \tilde{a}_{h,v_j}\bdp{g_{h}^n, \psi; E} \\
				= & \sum_j \omega_j \sum_i \int_{I_i} \, \mcL_{h,E}g_{h,j}^n\, \psi \, \dd{x} \\
				= & \sum_j \sum_i \omega_j \int_{I_i} - E_i  \, \dfrac{\widehat{g}_{h,j+1/2}^n - \widehat{g}_{h,j-1/2}^n}{h_v}\, \psi \, \dd{x} = 0.
			\end{split}
		\end{equation*}
		Second, by Assumptions~\ref{Maxwellian-assumption} ($\mu_0 = 1$), we have that
		\begin{equation}
			\bda{\tilde{b}_{h,v}}_h = \sum_j \omega_j \tilde{b}_{h,v_j}(g^n_h,\psi) 
			= \sum_j \omega_j \mcD_{h,v_j}^{\mathrm{up}}\bdp{g_{h,j},\psi} - \sum_i \omega_i \mcD_{h,v_i}^{\mathrm{up}}\bdp{g_{h,i},\psi}\bdp{ \sum_j \omega_j {M_j}} = 0.
		\end{equation}
		The bilinear form $\tilde{b}_{h,v}$ satisfies that $\bda{\tilde{b}_{h,v}}_h = 0$. Moreover, using the discrete moment condition $\mu_1 = \sum_j \omega_j v_j M_j = 0$, we obtain that
		\begin{equation*}
			\begin{split}
				\bda{\bdp{v E \rho_h^{n+1},\psi} M}_h = \bdp{\bda{vE\rho_h^{n+1}M}_h ,\psi} = \bdp{\sum_j \omega_j v_j M_j} \bdp{E \rho_h^{n+1},\psi} = 0,
			\end{split}
		\end{equation*}
		\begin{equation*}
			\begin{split}
				\bda{v\mcD_h^*\bdp{\rho_h^{n+1},\psi} M}_h = \mcD_h^*\bdp{\bda{v\rho_h^{n+1}M}_h ,\psi} = \bdp{\sum_j \omega_j v_j M_j} \mcD_h^*\bdp{\rho_h^{n+1},\psi} = 0.
			\end{split}
		\end{equation*}
		Therefore, we conclude that $\bda{g_{h}}_h$ satisfy that $\forall\,\psi \in V_h^k$, 
		\begin{equation*}
			\bdp{\bda{g_h^{n+1}}_h,\psi} = \dfrac{\varepsilon^2}{\varepsilon^2 + \sigma_s \Delta t} \bdp{\bda{g_h^{n}}_h,\psi} = 0.
		\end{equation*}
		Since the above identity holds for all $\psi\in V_h^k$, it follows that $\bda{g_h^{n+1}}_h = 0$. Hence, by induction, $\bda{g_h^{n}}_h = 0,\; \forall n\geq 0$. 
	\end{proof}

	\begin{table}[htbp]
		\centering
		\setlength{\aboverulesep}{4pt}
		\setlength{\belowrulesep}{4pt}
		\caption{Notations to be used in the equations and numerical methods.}
		\label{table:notations-1}
		\begin{tabularx}{\textwidth}{@{}p{0.70\textwidth} X@{}}
			\toprule
			Notation
			& 
			derived from
			\\
			\midrule
			
			$\lambda_{h_x}(\mu) = \dfrac{1-\mu}{12 C_{inv} v_{\text{max}}}$
			& 
			\eqref{tau-x-1temp}
			\\
			\midrule
			
			$\lambda_{h_v}(\mu) = \dfrac{1-\mu}{6}$
			& 
			\eqref{tau-v-1temp}
			\\
			\midrule
			
			$\lambda_{1,B}(\mu) = \dfrac{\mu\sigma_s\theta}{3 v_{\max}}, \lambda_{2,B}(\mu) = \dfrac{(1-\mu)\sigma_s\theta}{12  v_{\max}},
			\lambda_{B} = \dfrac{\sigma_s\theta}{15 v_{\max}}$
			& 
			\eqref{epsB-restriction}
			\\
			\midrule
			
			$\tau_{h_x}(\mu) = \dfrac{2\veps^2 h_x}{12\varepsilon v_{\text{max}}C_{inv} - (1 - \mu)\sigma_s h_x }$
			&
			\eqref{tau-x-1temp}
			\\
			\midrule
			
			$\tau_{1,h_v}(\mu) =  \dfrac{2\veps^2h_v}{6\varepsilon B - (1-\mu)\sigma_s h_v}$
			&
			\eqref{tau-v-1temp}
			\\
			\midrule

			$\tau_{2,h_v}(\mu) =  \dfrac{2\veps^2\theta h_v}{3\varepsilon\theta B + [ 6 \veps B v_{\max} - (1-\mu)\sigma_s\theta] h_v}$
			&
			\eqref{tau-v-2temp}
			\\
			\midrule
			
			$\mcK_1(\mu) = \dfrac{3 {C_1}^{1/2} v_{\max}B^2}{2\theta^{3/2}\mu\sigma_s}$
			&
			\eqref{growth-rate-E2-1}
			\\
			\midrule
			
			$\mcK_2(\mu) =  \max\bdc{\dfrac{C_1^{1/2} B}{2 \veps \theta^{1/2}}, \dfrac{6\varepsilon 
					B v_{\max} - 2\mu \sigma_s \theta }{\veps^2 \theta}}$
			&
			\eqref{growth-rate-E2-2}
			\\
			\bottomrule
		\end{tabularx}
	\end{table}
	
	We first give an $\veps$-uniform analysis for the SBE.
	\begin{proposition}
		\label{energy-analysis-eps-unified}
		The $\veps$-uniform stability result holds for IMEX$1$-DG$1$-FD$1$-P scheme for the SBE under the following assumptions:
		\begin{enumerate}[label=(\arabic*)]
			\item $E$ is bounded and independent with $t$, i.e., $E(x)\in L^{\infty}(\Omega_x)$ with  $||E||_{\infty} = B$.
			\item $h_v$ is sufficiently small, i.e.,
			\[
			h_v\leq \min \bdc{h_{v_1},\dfrac{\theta}{2 v_{\max}}, \dfrac{2\theta\ln 2}{v_{\max}}} = \min \bdc{h_{v_1},\dfrac{\theta}{2 v_{\max}}}.
			\]
			\item For simplicity of stability result, we fix $\mu = 1/5$ in this proposition. Then $\lambda_{1,B}(\mu) = \lambda_{2,B}(\mu) = \lambda_B$.
			\item The collision frequency $\sigma_s > 0$.
			\item The discrete microscopic component vanishes at the two outermost velocity grid points, i.e.,
			$g_{h,1}^n(x)=g_{h,N_v}^n(x)=0,\quad x\in\Omega_x,\quad n\geq0$.
		\end{enumerate}
		We can obtain the energy evolution and time step restriction. When $\veps B\leq \lambda_B$, the scheme is stable under the following time step condition:
		\begin{equation}
			\Delta t \leq
			\begin{cases}
				(2\mcK_1(\mu))^{-1},
				& \text{if } \dfrac{\varepsilon}{\sigma_s h_x}
				\leq \lambda_{h_x}(\mu), \dfrac{\varepsilon B}{\sigma_s h_v}\leq \lambda_{h_v}(\mu)\\[10pt]
				\min\bdp{\tau_{h_x}(\mu),(2\mcK_1(\mu))^{-1}},
				& \text{if }  \dfrac{\varepsilon}{\sigma_s h_x}
				> \lambda_{h_x}(\mu), \dfrac{\varepsilon B}{\sigma_s h_v}\leq \lambda_{h_v}(\mu)\\[10pt]
				\min\bdp{\tau_{1,h_v}(\mu),(2\mcK_1(\mu))^{-1}},
				& \text{if } \dfrac{\varepsilon}{\sigma_s h_x}
				\leq \lambda_{h_x}(\mu), \dfrac{\varepsilon B}{\sigma_s h_v} > \lambda_{h_v}(\mu)\\[10pt]
				\min\bdp{\tau_{h_x}(\mu),\tau_{1,h_v}(\mu),(2\mcK_1(\mu))^{-1}},
				& \text{if } \dfrac{\varepsilon}{\sigma_s h_x}
				> \lambda_{h_x}(\mu),\dfrac{\varepsilon B}{\sigma_s h_v} > \lambda_{h_v}(\mu).
			\end{cases}
			\label{time-clarification-1}
		\end{equation}
		We can obtain that when $0\leq (n+1)\Delta t\leq T$ the discrete energy $\mcE_{\mu}$ satisfies that 
		\begin{equation}
			\mcE_{\mu}^{n+1} \leq \bdp{1 +  2 \Delta t \mcK_1(\mu)} \mcE_{\mu}^{n} \leq  \exp\bdp{2 T \mcK_1(\mu)} \mcE_{\mu}^{0}.
		\end{equation}
		Otherwise when $\veps B > \lambda_B$, the scheme is stable under the following time step condition:
		\begin{equation}
			\Delta t \leq
			\begin{cases}
				\min\bdp{\tau_{2,h_v}(\mu),(2\mcK_2(\mu))^{-1}},
				& \text{if } \dfrac{\varepsilon}{\sigma_s h_x}
				\leq \lambda_{h_x}(\mu), \\[10pt]
				\min\bdp{\tau_{2,h_v}(\mu), \tau_{h_x}(\mu),(2\mcK_2(\mu))^{-1}},
				& \text{if } \dfrac{\varepsilon}{\sigma_s h_x}
				> \lambda_{h_x}(\mu).
			\end{cases}
			\label{time-clarification-2}
		\end{equation}
		We can obtain that when $0\leq (n+1)\Delta t\leq T$ the discrete energy $\mcE_{\mu}$ satisfy that 
		\begin{equation}
			\mcE_{\mu}^{n+1} \leq \bdp{1 +  2 \Delta t \mcK_2(\mu)} \mcE_{\mu}^{n} \leq  \exp\bdp{2 T \mcK_2(\mu)} \mcE_{\mu}^{0}.
		\end{equation}
	\end{proposition}
	
	\begin{proof}
		Taking $\phi = \rho_h^{n+1}$ in \eqref{semi-implicit-SBE-rho} gives that
		\begin{equation}
			\begin{aligned}
				&\dfrac{1}{\Delta t}\left( \rho_h^{n+1} - \rho_h^n, \rho_h^{n+1} \right) + \mcD_{h}  \bdp{\bda{vg^{n+1}_{h}}_h , \rho_h^{n+1}} + {\kappa \norm{E}_{\infty} p_h(\rho_h^{n+1},\rho_h^{n+1})} \\
				= & \dfrac{1}{2\Delta t}\bdp{\norm{\rho_h^{n+1}}^2 - \norm{\rho_h^{n}}^2 + \norm{\rho_h^{n+1} - \rho_h^{n}}^2}
				+ \sum_{j} \omega_j v_j \mcD_{h} ( g^{n+1}_{h,j} ,\rho_h^{n+1}) + {\kappa B p_h(\rho_h^{n+1},\rho_h^{n+1})}. 
			\end{aligned}
			\label{macro-energy}
		\end{equation}
		Let $\psi = g_{h,j}^{n+1}M_j^{-1}$ in each microscopic equation \eqref{semi-implicit-SBE-g}, we have that
		\begin{equation}
			\begin{aligned}
				\veps^2 \left( \frac{g_{h,j}^{n+1} - g_{h,j}^n}{\Delta t}, g_{h,j}^{n+1} \right)M_j^{-1}
				&+ {\varepsilon} \tilde{b}_{h,v}(g_{h}^n, g_{h,j}^{n+1})M_j^{-1}
				+ {\varepsilon} \tilde{a}_{h,v_j}\bdp{g_{h}^n, g_{h,j}^{n+1}; E^n} M_j^{-1}
				- v_j \mcD^{*}_{h}\bdp{\rho_h^{n+1} , g_{h,j}^{n+1}}  \\
				&+ \frac{v_j}{\theta} \bdp{E^{n+1} \rho_h^{n+1}, g_{h,j}^{n+1}}
				= -{\sigma_s} ( g_{h,j}^{n+1}, g_{h,j}^{n+1})M_j^{-1}. \label{energy-each-velocity}
			\end{aligned}
		\end{equation}
		Multiplying \eqref{energy-each-velocity} by \(\omega_j\) and summing over \(j\), we obtain that
		\begin{equation}
			\begin{aligned}
				&\dfrac{\varepsilon^2}{2\Delta t}\bdp{|||g_h^{n+1}|||_{h,M}^2 - |||g_h^{n}|||_{h,M}^2 + |||g_h^{n+1} - g_h^{n}|||_{h,M}^2} \\
				+& \varepsilon \sum_j \omega_j M_j^{-1} \tilde{b}_{h,v_j}(g_{h}^n, g_{h,j}^{n+1})
				+ \varepsilon \sum_j \omega_j M_j^{-1} \tilde{a}_{h,v_j}\bdp{g_h^n, g_{h,j}^{n+1}; E}
				-  \sum_j \omega_j v_j \mcD^{*}_{h}\bdp{\rho_h^{n+1} , g_{h,j}^{n+1}} \\
				+& \sum_j \dfrac{1}{\theta} \omega_j v_j \bdp{E \rho_h^{n+1}, g_{h,j}^{n+1}} 
				= - \sigma_s |||g_h^{n+1}|||_{h,M}^2.
			\end{aligned}
			\label{micro-energy}
		\end{equation}
		By the adjoint relation between $\mcD_h$ and $\mcD_h^*$, we have,
		\begin{equation*}
			\sum_j \omega_j v_j \mcD_{h} ( g^{n+1}_{h,j} ,\rho_h^{n+1}) = 
			\sum_j \omega_j v_j \mcD^{*}_{h}\bdp{\rho_h^{n+1}, g_{h,j}^{n+1}}.
		\end{equation*}
		From Lemma \ref{orthogonal-of-g}, we have that
		\begin{equation*}
			\begin{split}
				\sum_j \omega_j M_j^{-1} \tilde{b}_{h,v_j}(g_{h}^n, g_{h,j}^{n+1}) 
				= & \sum_j \omega_j M_j^{-1} \mcD_{h,v_j}^{\mathrm{up}}(g_{h,j}^n, g_{h,j}^{n+1}) \\
				= & \sum_j \omega_j M_j^{-1} \mcD_{h,v_j}^{\mathrm{up}}(g_{h,j}^{n+1}, g_{h,j}^{n+1}) + \sum_j \omega_j M_j^{-1} \mcD_{h,v_j}^{\mathrm{up}}(g_{h,j}^n - g_{h,j}^{n+1}, g_{h,j}^{n+1}),
			\end{split}
		\end{equation*}
		where
		%	\begin{equation}
			%		\begin{split}
				%			& \sum_kw_k M_k^{-1} \tilde{b}_{h,v_k}(g_{h,k}^{n+1}, g_{h,k}^{n+1})  \\
				%			= & \sum_kw_k  \mcD_{h,v_k}^{up}\bdp{g_{h,k}^{n+1}, g_{h,k}^{n+1}} M_k^{-1} - \sum_k\sum_iw_iw_k  \mcD_{h,v_i}^{up}\bdp{g_{h,i}^{n+1}, g_{h,k}^{n+1}} \\ 
				%			= & \sum_kw_k  \mcD_{h,v_k}^{up}\bdp{g_{h,k}^{n+1}, g_{h,k}^{n+1}} M_k^{-1} - \sum_k\sum_iw_iw_k  \mcD_{h,v_i}^{up}\bdp{g_{h,i}^{n+1}, g_{h,k}^{n+1}}  \\
				%			= & \sum_k w_k M_k^{-1} \bdp{ - \sum_i \int_{I_i} v_k g_{h,k}^{n+1} \, \partial_x g_{h,k}^{n+1} \, \dd{x} + \sum_i \widehat{(v_k g_{h,k}^{n+1})}_{i-\frac{1}{2}} \jump{g_{h,k}^{n+1}}_{i-\frac{1}{2}}} \\
				%			& \qquad - \sum_k\sum_iw_iw_k  \mcD_{h,v_i}^{up}\bdp{g_{h,i}^{n+1}, g_{h,k}^{n+1}} \\
				%			= &  \sum_k w_k M_k^{-1} \bdp{\sum_i \dfrac{|v_k|}{2}\jump{g_{h,k}^{n+1}}_{i+\frac{1}{2}}^2 } - \sum_k\sum_iw_iw_k  \mcD_{h,v_i}^{up}\bdp{g_{h,i}^{n+1}, g_{h,k}^{n+1}},
				%		\end{split}
			%	\end{equation}
		\begin{equation}
			\sum_j \omega_j M_j^{-1} \mcD_{h,v_j}^{\mathrm{up}}(g_{h,j}^{n+1}, g_{h,j}^{n+1}) = \sum_j \omega_j M_j^{-1} \bdp{\sum_i \dfrac{|v_j|}{2}\jump{g_{h,j}^{n+1}}_{i+\frac{1}{2}}^2 }, \label{b-n+1-n+1}
		\end{equation}
		and
		\begin{equation}
			\begin{split}
				&\sum_j \omega_j M_j^{-1} \tilde{b}_{h,v_j}(g_{h,j}^n - g_{h,j}^{n+1}, g_{h,j}^{n+1}) \\
				%= & \sum_j \omega_j M_j^{-1} \mcD_{h,v_j}^{up}\bdp{g_{h,j}^n - g_{h,j}^{n+1}, g_{h,j}^{n+1}} \\
				= & \sum_j \omega_j M_j^{-1}  \sum_i \widehat{(v_j (g_{h,j}^n - g_{h,j}^{n+1}) )}_{i-\frac{1}{2}} \jump{g_{h,j}^{n+1}}_{i-\frac{1}{2}} \\
				\leq & 2\theta_2 C_{inv} \sum_{j} \omega_j M_j^{-1} \norm{g_{h,j}^n-g_{h,j}^{n+1}}_{0,\Omega}^2 + \dfrac{1}{4\theta_2}
				\sum_{j} \omega_j M_j^{-1}
				\sum_i
				\dfrac{\bdp{v_j\jump{g_{h,j}^{n+1}}_{i-\frac12}}^2}{h_x} \\
				\leq & 2\theta_2 C_{inv} ||| g_{h}^n-g_{h}^{n+1} |||_{h,M}^2 +  \dfrac{v_{\text{max}}}{2\theta_2 h_x}
				\sum_j \omega_j M_j^{-1} \bdp{\sum_i \dfrac{|v_j|}{2}\jump{g_{h,j}^{n+1}}_{i+\frac{1}{2}}^2 }.
			\end{split}
			\label{b-n+1-n-n+1}
		\end{equation}
		For a bounded, time-independent electric field $E$, the field coupling term satisfies
		\begin{equation}
			\label{E term}
			\begin{split}
				\abs{	\sum_j \dfrac{1}{\theta} \omega_j v_j \bdp{E\rho_h^{n+1}, g_{h,j}^{n+1}}} 
				\leq & \theta_3 B\abs{\sum_j \dfrac{1}{\theta} \omega_j |v_j| M_j \norm{\rho_h^{n+1}}^2} + \dfrac{B}{4\theta_3} \abs{\sum_j \dfrac{1}{\theta} \omega_j |v_j| M_j^{-1} \norm{g_{h,j}^{n+1}}^2 } \\
				\leq & \theta_3 B \abs{\sum_j \dfrac{1}{\theta} \omega_j |v_j| M_j \norm{\rho_h^{n+1}}^2 } + \dfrac{B}{4\theta_3} \abs{\sum_j \dfrac{1}{\theta} \omega_j |v_j| M_j^{-1} \norm{g_{h,j}^{n+1}}^2 } \\
				\leq &\dfrac{ {C_1}^{1/2} \theta_3 B }{{\theta}^{1/2}}\norm{\rho_h^{n+1}}^2 + \dfrac{B v_{\max}}{4\theta\theta_3}  ||| g_{h}^{n+1} |||_{h,M}^2,
			\end{split}
		\end{equation}
		where $C_1$ is the positive constant in Corollary \ref{mu_2-estimate}. At last, we estimate the term $\tilde{a}_{h,v}$. We assume that $E > 0$. The case $E<0$ is analogous. We have that
		%	\iffalse 
		\begin{equation*}
			\begin{split}
				{\sum_j \omega_j M_j^{-1} \tilde{a}_{h,v_j}\bdp{g_h^n, g_{h,j}^{n+1}; E}} 
				= & {\sum_j \omega_j M_j^{-1} \tilde{a}_{h,v_j}\bdp{g_h^n - g_h^{n+1}, g_{h,j}^{n+1}; E}}
				+ {\sum_j \omega_j M_j^{-1} \tilde{a}_{h,v_j}\bdp{g_h^{n+1}, g_{h,j}^{n+1}; E}} \\
				= & \sum_i \int_{I_i}\Gamma_1 \dd{x}
				+ \sum_i \int_{I_i}\Gamma_2 \dd{x}.
			\end{split}
		\end{equation*}
		Define $R_{j}^{n+\frac{1}{2}} = M_j^{-\frac12}\bdp{g_{h,j}^n - g_{h,j}^{n+1}}$ and $H_{j}^n = M_j^{-\frac12} g_{h,j}^n$.
		Using Corollary \ref{Maxwellian-cor1}, we obtain the following estimate of $\Gamma_1$ and $\Gamma_2$:
		\begin{equation}
			\begin{split}
				\Gamma_1
				=&
				-\frac{E}{h_v}
				\sum_j \omega_j M_j^{-1}
				\left[
				\left(g_{h,j+1}^{n}-g_{h,j+1}^{n+1}\right)
				-
				\left(g_{h,j}^{n}-g_{h,j}^{n+1}\right)
				\right]
				g_{h,j}^{n+1}
				\\
				=&
				-\frac{E}{h_v}
				\sum_j \omega_j
				\left(
				r_j R_{j+1}^{n+\frac{1}{2}}-R_j^{n+\frac{1}{2}}
				\right)
				H_j^{n+1}
				\\
				=&
				-\frac{E}{h_v}
				\sum_j \omega_j
				\left(
				R_{j+1}^{n+\frac{1}{2}}-R_j^{n+\frac{1}{2}}
				\right)
				H_j^{n+1}
				-
				\frac{E}{h_v}
				\sum_j \omega_j
				\left(r_j-1\right)
				R_{j+1}^{n+\frac{1}{2}}
				H_j^{n+1}
				\\
				=&
				\frac{E}{h_v}
				\sum_j \omega_j
				R_j^{n+\frac{1}{2}}
				\left(
				H_j^{n+1}-H_{j-1}^{n+1}
				\right)
				-
				\frac{E}{h_v}
				\sum_j \omega_j
				\left(r_j-1\right)
				R_{j+1}^{n+\frac{1}{2}}
				H_j^{n+1}
				\\
				\geq&
				-\frac{\theta_4 \abs{E}}{h_v}
				\sum_j \omega_j
				\left(
				H_j^{n+1}-H_{j-1}^{n+1}
				\right)^2
				-
				\frac{B}{4\theta_4 h_v}
				\sum_j \omega_j
				\left(
				R_j^{n+\frac{1}{2}}
				\right)^2
				-
				\frac{ B v_{\max}}{\theta}
				\sum_j \omega_j
				\left[
				\left(
				R_j^{n+\frac{1}{2}}
				\right)^2
				+
				\left(
				H_j^{n+1}
				\right)^2
				\right]
				\\
				=&
				-\frac{\theta_4 \abs{E}}{h_v}
				\sum_j \omega_j
				\left(
				M_j^{-\frac12}g_{h,j}^{n+1}
				-
				M_{j-1}^{-\frac12}g_{h,j-1}^{n+1}
				\right)^2
				-
				\left(
				\frac{B}{4\theta_4 h_v}
				+
				\frac{B v_{\max}}{\theta}
				\right)
				\sum_j \omega_j M_j^{-1} (g_{h,j}^{n}-g_{h,j}^{n+1})^2 \\
				&\quad
				-
				\frac{B v_{\max}}{\theta}
				\sum_j \omega_j M_j^{-1}
				(g_{h,j}^{n+1})^2.
			\end{split}
		\end{equation}
		Similarly, we have
		%\begin{equation}
		%\begin{split}
		%	\Gamma_2
		%	= & - \dfrac{E}{h_v}\sum_j \omega_j M_j^{-1}
		%	\bdp{g_{h,j+1}^{n+1}-g_{h,j}^{n+1}}
		%	g_{h,j}^{n+1}
		%	\\
		%	= & -\dfrac{E}{h_v}
		%	\sum_j \omega_j
		%	\left(H_{j+1}^{n+1}-H_j^{n+1}\right)H_j^{n+1}
		%	+
		%	\frac{E}{h_v}
		%	\sum_j \omega_j
		%	(1-r_j)H_{j+1}^{n+1}H_j^{n+1}
		%	\\
		%	= &
		%	\frac{E}{2h_v}
		%	\sum_j \omega_j
		%	\left(H_{j+1}^{n+1}-H_j^{n+1}\right)^2
		%	+
		%	\frac{E}{2h_v}
		%	\sum_j \omega_j
		%	\left[
		%	\left(H_j^{n+1}\right)^2
		%	-
		%	\left(H_{j+1}^{n+1}\right)^2
		%	\right]
		%	+
		%	\frac{E}{h_v}
		%	\sum_j \omega_j
		%	(1-r_j)H_{j+1}^{n+1}H_j^{n+1}
		%	\\
		%	\geq &
		%	\frac{E}{2h_v}
		%	\sum_j \omega_j
		%	\left(H_{j+1}^{n+1}-H_j^{n+1}\right)^2
		%	-
		%	\frac{B}{2h_v}
		%	\sum_j \omega_j
		%	|1-r_j|
		%	\left[
		%	\left(H_{j+1}^{n+1}\right)^2
		%	+
		%	\left(H_j^{n+1}\right)^2
		%	\right]
		%	\\
		%	\geq &
		%	\frac{E}{2h_v}
		%	\sum_j \omega_j
		%	\left(
		%	M_{j+1}^{-\frac12}g_{h,j+1}^{n+1}
		%	-
		%	M_j^{-\frac12}g_{h,j}^{n+1}
		%	\right)^2
		%	-
		%	C_0\frac{B v_{\max}}{\theta}
		%	\sum_j \omega_j M_j^{-1}
		%	(g_{h,j}^{n+1})^2.
		%\end{split}
		%\end{equation}
		\begin{equation}
			\begin{split}
				\Gamma_2
				= & - \dfrac{E}{h_v}\sum_j \omega_j M_j^{-1}
				\bdp{g_{h,j+1}^{n+1}-g_{h,j}^{n+1}}
				g_{h,j}^{n+1}
				\\
				\geq &
				\frac{E}{2h_v}
				\sum_j \omega_j
				\left(
				M_{j+1}^{-\frac12}g_{h,j+1}^{n+1}
				-
				M_j^{-\frac12}g_{h,j}^{n+1}
				\right)^2
				-
				\frac{B v_{\max}}{\theta}
				\sum_j \omega_j M_j^{-1}
				(g_{h,j}^{n+1})^2.
			\end{split}
		\end{equation}
		We note that the upwind discretization of $-E\partial_v g$ makes the term $\dfrac{E}{2h_v}
		\sum_j \omega_j
		\left(
		M_{j+1}^{-\frac12}g_{h,j+1}^{n+1}
		-
		M_j^{-\frac12}g_{h,j}^{n+1}
		\right)^2$ positive, whereas it will become $- \dfrac{E}{2h_v}
		\sum_j \omega_j
		\left(
		M_{j}^{-\frac12}g_{h,j}^{n+1}
		-
		M_{j-1}^{-\frac12}g_{h,j-1}^{n+1}
		\right)^2$ when $E<0$. This term can compensate the negative one in $\Gamma_1$. In summary, we can obtain that
		\begin{equation}
			\begin{split}
				{\sum_j \omega_j M_j^{-1} \tilde{a}_{h,v_j}\bdp{g_h^n, g_{h,j}^{n+1}; E}} 
				\geq & - \left(
				\frac{B}{4 \theta_4 h_v}
				+
				\frac{B v_{\max}}{\theta}
				\right) ||| g_{h}^{n} - g_{h}^{n+1} |||_{h,M}^2 - {
					\frac{2B v_{\max}}{\theta}} ||| g_{h}^{n+1} |||_{h,M}^2 \\
				\quad & + 
				\sum_j \omega_j
				\sum_i  \int_{I_i} \bdp{\frac{E}{2 h_v} - \dfrac{\theta_4\abs{E}}{h_v} } \bdp{M_{j+1}^{-\frac12}g_{h,j+1}^{n+1}
					-
					M_j^{-\frac12}g_{h,j}^{n+1}}^2 \dd{x}.
			\end{split}
			\label{ah-evaluate-1}
		\end{equation}
		Let $\theta_4 = 1/2$ and \eqref{ah-evaluate-1} becomes
		\begin{equation}
			\begin{split}
				{\sum_j \omega_j M_j^{-1} \tilde{a}_{h,v_j}\bdp{g_h^n, g_{h,j}^{n+1}; E}} 
				\geq - \left(
				\frac{B}{2h_v}
				+
				\frac{B v_{\max}}{\theta}
				\right) ||| g_{h}^{n} - g_{h}^{n+1} |||_{h,M}^2 - {
					\frac{2B v_{\max}}{\theta}} ||| g_{h}^{n+1} |||_{h,M}^2.
			\end{split}
			\label{a-estimate}
		\end{equation}
		Similar to the analysis in \cite{2021PengEnergyAnalysisAPIMEXLDG,2021PengAPDG-IMEX-S}, we split $\sigma_s ||| g_{h}^{n+1} |||_{h,M}^2$ to the following terms:
		\begin{equation}
			\label{g-split}
			\begin{split}
				\sigma_s|||g_h^{n+1}|||_{h,M}^2
				&=
				\mu \sigma_s|||g_h^{n+1}|||_{h,M}^2
				\\
				& +
				(1-\mu)\sigma_s
				\left(
				\frac12 |||g_h^{n+1}|||_{h,M}^2
				-\frac12 |||g_h^n|||_{h,M}^2
				+\frac14 |||g_h^{n+1}-g_h^n|||_{h,M}^2
				+\frac14 |||g_h^{n+1}+g_h^n|||_{h,M}^2
				\right).
			\end{split}
		\end{equation}
		Substitute \eqref{b-n+1-n+1}, \eqref{b-n+1-n-n+1}, \eqref{E term}, \eqref{a-estimate}, and \eqref{g-split} into  \eqref{micro-energy} and sum with  \eqref{macro-energy}. Then we can obtain the discrete energy relation as follows:
		\begin{equation}
			\begin{split}
				\dfrac{1}{2\Delta t}&\bdp{\mcE_{\mu}^{n+1}  - \mcE_{\mu}^{n}  } +  \bdp{\dfrac{\varepsilon^2}{2\Delta t} + \dfrac{1 - \mu}{4}\sigma_s - \varepsilon\left(
					\frac{B}{2h_v}
					+
					\frac{Bv_{\max}}{\theta}
					\right) - 2\varepsilon\theta_2 C_{inv}  }|||g_h^{n+1}-g_h^n|||_{h,M}^2\\
				& + \bdp{\mu \sigma_s - \dfrac{B}{4\theta\theta_3} v_{\max} -  {
						\frac{2\veps B v_{\max}}{\theta}}} |||g_h^{n+1}|||_{h,M}^2\\
				& + \dfrac{1 - \mu}{4}\sigma_s |||g_h^{n+1} + g_h^n|||_{h,M}^2 +  \dfrac{1}{2\Delta t}\norm{\rho_h^{n+1} - \rho_h^{n}}^2\\
				& + \varepsilon\bdp{1 - \dfrac{v_{\max}}{2\theta_2 h_x}} \bdp{\sum_j \omega_j M_j^{-1} \bdp{\sum_i \dfrac{|v_j|}{2}\jump{g_{h,j}^{n+1}}_{i+\frac{1}{2}}^2 }} \\
				& + \dfrac{\kappa B}{2}\sum_i \jump{\rho_h^{n+1}}_{i+\frac12}^2  - \dfrac{ C_1^{1/2} \theta_3 B}{\theta^{1/2}}\norm{\rho_h^{n+1}}^2
				\leq  0.
			\end{split}
			\label{discrete-energy-relation-1}
		\end{equation}
		With $\theta_2 = \dfrac{v_{\max}}{2h_x}$ and $\theta_3 = \dfrac{3B v_{\max}}{4\theta \mu \sigma_s}$, we obtain
		\begin{equation}
			\begin{split}
				\dfrac{1}{2\Delta t}&\bdp{\mcE_{\mu}^{n+1}  - \mcE_{\mu}^{n}  } +  \bdp{\dfrac{\varepsilon^2}{2\Delta t} + \dfrac{1 - \mu}{4}\sigma_s - \varepsilon\left(
					\frac{B}{2h_v}
					+
					\frac{Bv_{\max}}{\theta}
					\right) - \dfrac{\varepsilon C_{inv} v_{\max}}{h_x} }|||g_h^{n+1}-g_h^n|||_{h,M}^2\\
				& + \bdp{\dfrac{2}{3}\mu \sigma_s -  {
						\frac{2\veps B v_{\max}}{\theta}} } |||g_h^{n+1}|||_{h,M}^2\\
				& + \dfrac{1 - \mu}{4}\sigma_s |||g_h^{n+1} + g_h^n|||_{h,M}^2 +  \dfrac{1}{2\Delta t}\norm{\rho_h^{n+1} - \rho_h^{n}}^2\\ 
				& + \dfrac{\kappa B}{2}\sum_i \jump{\rho_h^{n+1}}_{i+\frac12}^2  - \dfrac{3 C_1^{1/2} B^2 v_{\max}}{4\theta^{3/2}\mu\sigma_s}\norm{\rho_h^{n+1}}^2
				\leq  0.
			\end{split}
		\end{equation}
		%	We want to obtain the Gronwall like stability when $\varepsilon$ is sufficiently small:
		%	\begin{equation}
			%		\begin{split}
				%			\mcE_{\mu}^{n+1}  - \Delta t\dfrac{C_1 \theta_3 B}{\sqrt{\theta}}\norm{\rho_h^{n+1}}_{0,\Omega}^2 
				%			\geq  \mcE_{\mu}^{n+1} \bdp{1 -  \Delta t\dfrac{C_1 \theta_3 {B}}{\sqrt{\theta}}}
				%		\end{split}
			%	\end{equation}
		%	\begin{equation}
			%		\begin{split}
				%			&E_{M,\mu}^{n+1} \bdp{1 -  \Delta tC_1 \theta_3 \abs{E}} \leq  E_{\mu}^{n} \\
				%			\Rightarrow & E_{\mu}^{n+1} \leq \dfrac{1}{1 -  \Delta tC_1 \theta_3 \abs{E}} E_{\mu}^{n}.
				%		\end{split}
			%	\end{equation}
		%	While $\Delta t\leq 1 / (2 C_1\theta_3\abs{E})$, we can derive the weak stability for $E_{\mu}^{n+1}$,
		%	\begin{equation}
			%		\begin{split}
				%			E_{M,\mu}^{n+1} &\leq \dfrac{1}{1 -  \Delta tC_1 \theta_3 \abs{E}} E_{M,\mu}^{n} \leq \bdp{1 +  2\Delta tC_1 \theta_3 \abs{E}} E_{\mu}^{n} \\
				%			&\leq \bdp{1 +  2\Delta t C_1 \theta_3 \abs{E}}^{N_t} E_{M,\mu}^{0} \leq \exp\bdp{2 T C_1 \theta_3 \abs{E}} E_{M,\mu}^{0}.
				%		\end{split}
			%	\end{equation}
		We distinguish the following cases.
		\begin{enumerate}[label=\textbf{Case \arabic*:}]
			\item In the first case, we assume that
			\begin{equation}
				\dfrac{1-\mu}{12}\sigma_s \geq \dfrac{\veps B v_{\max}}{\theta},\quad \text{and } \quad \dfrac{2}{3}\mu\sigma_s \geq \dfrac{2\veps B v_{\max}}{\theta}. \label{epsB-restriction}
			\end{equation}
			Equivalently, $\veps B\leq \min\bdc{\lambda_{1,B}(\mu), \lambda_{2,B}(\mu)}$. In the following analysis, we choose $\mu = {1}/{5}$ and therefore $\lambda_{1,B}(\mu) = \lambda_{2,B}(\mu) = \lambda_B$ for ease of analysis.
			We impose the following sufficient conditions:
			\begin{equation}
				\dfrac{\varepsilon C_{inv} v_{\max}}{h_x} \leq \dfrac{1}{3} \bdp{ \dfrac{\veps^2}{2\Delta t} + \dfrac{1-\mu}{4}\sigma_s}, \label{tau-x-1}
			\end{equation}
			\begin{equation}
				\dfrac{\varepsilon B}{2h_v} \leq \dfrac{1}{3} \bdp{ \dfrac{\veps^2}{2\Delta t} + \dfrac{1-\mu}{4}\sigma_s}. \label{tau-v-1}
			\end{equation}
			\eqref{tau-x-1} actually becomes
			\begin{equation}
				\dfrac{\veps^2}{\Delta t} \geq \dfrac{12\varepsilon v_{\text{max}}C_{inv} - (1 - \mu)\sigma_s h_x }{2h_x}, \label{tau-x-1temp}
			\end{equation}  
			and 
			\begin{equation}
				\dfrac{\veps^2}{\Delta t} \geq \dfrac{6\varepsilon B - (1-\mu)\sigma_s h_v}{2h_v}. \label{tau-v-1temp}
			\end{equation}
			When $\dfrac{\veps}{\sigma_s h_x} \leq \lambda_{h_x}(\mu) = \dfrac{1-\mu}{12v_{\max}C_{inv}}$ and  $\dfrac{\veps B}{\sigma_s h_v} \leq \lambda_{h_v}(\mu) = \dfrac{1-\mu}{6}$, the inequalities \eqref{tau-x-1temp} and \eqref{tau-v-1temp} are automatically satisfied for any time step $\Delta t$. Otherwise, the time step restriction $\Delta t\leq \tau_{h_x}(\mu)$ and $\Delta t\leq \tau_{1,h_v}(\mu)$ corresponding to \eqref{tau-x-1temp} and \eqref{tau-v-1temp}, respectively. The detailed time step restrictions can be found in \eqref{time-clarification-1}. Under conditions \eqref{tau-x-1} and \eqref{tau-v-1}, we can obtain the energy evolution as
			\begin{equation}
				\begin{split}
					& \mcE_{\mu}^{n+1} - \Delta t \dfrac{3 C_1^{1/2} B^2 v_{\max}}{2\theta^{3/2}\mu\sigma_s} \norm{\rho_h^{n+1}}^2 \leq \mcE_{\mu}^{n} \\
					\Rightarrow & \mcE_{\mu}^{n+1} (1 - \Delta t \mcK_1(\mu)) \leq \mcE_{\mu}^n.
				\end{split}
				\label{growth-rate-E2-1}
			\end{equation}
			Therefore, if $\Delta t \leq (2\mcK_1(\mu))^{-1}$ and $0\leq (n+1)\Delta t \leq T$, we can obtain that 
			\begin{equation}
				\mcE_{\mu}^{n+1} \leq \dfrac{1}{1 - \Delta t \mcK_1(\mu)} \mcE_{\mu}^n \leq \bdp{1 + 2\Delta t \mcK_1(\mu)} \mcE_{\mu}^n \leq \exp\bdp{2 T \mcK_1(\mu)} \mcE_\mu^0.
			\end{equation}
			
			\item 
			When $\veps B > \lambda_{1,B}(1/5) = \lambda_{2,B}(1/5) = \lambda_B$, we impose the following sufficient condition:
			\begin{equation}
				\dfrac{\varepsilon C_{inv} v_{\max}}{h_x} \leq \dfrac{1}{3} \bdp{ \dfrac{\veps^2}{2\Delta t} + \dfrac{1-\mu}{4}\sigma_s}, \label{tau-x-2}
			\end{equation}
			\begin{equation}
				\dfrac{\varepsilon B}{2h_v} + \dfrac{\veps B v_{\max}}{\theta} \leq \dfrac{2}{3} \bdp{ \dfrac{\veps^2}{2\Delta t} + \dfrac{1-\mu}{4}\sigma_s}. \label{tau-v-2}
			\end{equation}
			We notice that the requirement \eqref{tau-x-2} becomes \eqref{tau-x-1temp} and \eqref{tau-v-2} becomes 
			\begin{equation}
				\dfrac{\veps^2}{\Delta t} \geq \dfrac{3\varepsilon\theta B + [ 6 \veps B v_{\max} - (1-\mu)\sigma_s\theta] h_v}{2\theta h_v}. \label{tau-v-2temp}
			\end{equation}
			We notice that when $\mu = 1/5$ and under the assumption that $h_v \leq \dfrac{\theta}{2  v_{\max}}$, we have that the right hand side of \eqref{tau-v-2temp} is positive and time step need to satisfy that $\Delta t\leq\tau_{2,h_v}(\mu) $. When $\dfrac{\veps}{\sigma_s h_x} \leq \lambda_{h_x}(\mu) = \dfrac{1-\mu}{12v_{\max}C_{inv}}$, the inequality \eqref{tau-x-1temp} holds automatically for any time step $\Delta t$. Otherwise, the time step restriction $\Delta t\leq \tau_{h_x}(\mu)$ corresponding to \eqref{tau-x-1temp}. The detailed time step restrictions can be found in \eqref{time-clarification-2}. Under conditions \eqref{tau-x-2} and \eqref{tau-v-2} and we return to the discrete energy relation \eqref{discrete-energy-relation-1} with $\theta_2 = \dfrac{v_{\max}}{2h_x}$ and $\theta_3 = \dfrac{1}{4\veps}$, we obtain the energy evolution as
			\begin{equation}
				\begin{split}
					& \mcE_{\mu}^{n+1} - \Delta t \dfrac{C_1^{1/2} B}{2 \veps \theta^{1/2}} \norm{\rho_h^{n+1}}^2  - \Delta t \bdp{{
							\frac{6\veps B v_{\max}}{\theta}} - 2\mu\sigma_s} |||g_h^{n+1}|||_{h,M}^2 \leq \mcE_{\mu}^{n} \\
					\Rightarrow & \mcE_{\mu}^{n+1} \bdp{1 - \Delta t \mcK_2(\mu)} \leq \mcE_{\mu}^n.
				\end{split}
				\label{growth-rate-E2-2}
			\end{equation}
			Therefore, if $\Delta t \leq (2\mcK_2(\mu))^{-1}$ and $0\leq (n+1)\Delta t \leq T$, we can obtain that 
			\begin{equation}
				\mcE_{\mu}^{n+1} \leq \dfrac{1}{1 - \Delta t \mcK_2(\mu)} \mcE_{\mu}^n \leq \bdp{1 + 2\Delta t \mcK_2(\mu)} \mcE_{\mu}^n \leq \exp\bdp{2 T \mcK_2(\mu)} \mcE_\mu^0.
			\end{equation}
		\end{enumerate}
		
	\end{proof}
	
	\begin{remark}
		
		We make the following remarks on the $\veps$-uniform stability
		estimate in Proposition~\ref{energy-analysis-eps-unified}.
		\begin{enumerate}	
			\item The choice $\mu=1/5$ makes the thresholds
			$\lambda_{1,B}(\mu)$ and $\lambda_{2,B}(\mu)$ coincide,
			thereby simplifying the case distinctions and the statement
			of the result.
			Other choices of $\mu\in(0,1)$ can be treated similarly 
			but lead to additional case distinctions and different constants.
			We do not investigate the optimization of the time step
			or the energy growth bound with respect to $\mu$ in this paper.
			
			\item When $\veps B \leq \lambda_B$, $\dfrac{\veps}{\sigma_s h_x} \leq \lambda_{h_x}(\mu)$, and $\dfrac{\veps B}{\sigma_s h_v} < \lambda_{h_v}(\mu)$, our proposed IMEX-DG-FD-P is $\mu$-mesh-independent-stable. In this regime, the remaining time step restriction
			is mesh-independent and has the scaling $\Delta t = \mcO\bdp{\sigma_s B^{-2}}$. Moreover, the discrete energy satisfies an upper bound
			with an exponential growth rate of order
			$\mcO\bdp{B^2/\sigma_s}$.
			Thus, both the admissible time step and the energy growth
			bound are independent of $h_x$ and $h_v$ in this regime.
			The dependence on $B$ and $\sigma_s$ agrees with the
			continuous energy estimate \eqref{energy-relation-kinetic}.
			
			\item When $\veps B > \lambda_B$, our proposed IMEX-DG-FD-P is conditionally $\mu$-stable. In this regime, the remaining time step restriction
			has the scaling $\Delta t = \mcO\bdp{\min\bdp{\veps h_x, \veps h_v B^{-1}}}$. The discrete energy satisfies an upper bound
			with an exponential growth rate of order
			$\mcO\bdp{\veps^{-1} B}$. The discrete energy relation agrees with the continuous energy relation from \eqref{total-energy-relation-kinetic}.
			
			\item The analysis can also be extended to time-dependent bounded
			electric fields $E\in L^\infty(\Omega_x\times[0,T])$, with analogous
			estimates involving $\norm{E}_{L^{\infty}(\Omega_x\times[0,T])}$.
			For simplicity of this paper, we present the proof only for a time-independent
			electric field.
		\end{enumerate}
	\end{remark}
	
	In the following proposition, we set $\varepsilon = 0$ and give a stability analysis tailored to the diffusion limit to obtain a more precise restriction of the time step size in the diffusion limit.
	
	\begin{proposition}
		\label{energy-analysis-DD-limit}
		The stability result tailored to the diffusion limit $\bdp{\veps = 0}$ holds for IMEX$1$-DG$(k+1)$-FD$q$-P scheme for the SBE under the following assumptions:
		\begin{enumerate}[label=(\arabic*)]
			\item $E$ is independent of time and $E\in W^{1,\infty}(\Omega_x)$.
			\item $h_v$ is sufficiently small, i.e., $h_v\leq h_{v_1}$.
			\item The collision frequency $\sigma_s > 0$ and Knudsen number $\veps = 0$.
		\end{enumerate}
		We can obtain the energy evolution and time step restriction. The scheme is stable provided that,
		\begin{equation*}
			\Delta t \leq \dfrac{\sigma_s}{4 C_4 \norm{E_x}_{\infty}}.
		\end{equation*}
		We can obtain that when $0\leq (n+1)\Delta t\leq T$ the discrete energy $\norm{\rho^{n+1}}^2$ satisfies that 
		\begin{equation*}
			\norm{\rho^{n+1}}^2 \leq (1 + 4 C_4 \Delta t \norm{E_x}_{\infty}/\sigma_s) \norm{\rho^{n}}^2 \leq \exp\bdp{4 C_4 T \norm{E_x}_{\infty}/\sigma_s} \norm{\rho^{0}}^2,
		\end{equation*}
		where $C_4 = C_1\bdp{\dfrac{1}{2} + 2\sqrt{\sigma} C_{inv} }$ is positive constant independent of $h_x$, $h_v$, and $\sigma_s$.
	\end{proposition}
	
	\begin{proof}
		\begin{subequations}
			\begin{align}
				\left( \frac{\rho_h^{n+1} - \rho_h^n}{\Delta t}, \phi \right)
				& + \sum_j \omega_j v_j \mcD_h(g^{n+1}_{h,j},\phi)
				+ \kappa \norm{E}_{\infty} p_h(\rho_h^{n+1},\phi) = 0, \label{DD-limit-rho}\\
				- v_j \mcD_h^{*}\bdp{\rho_h^{n+1}, \psi} M_j
				& + \frac{v_j}{\theta} \bdp{E \rho_h^{n+1}, \psi} M_j
				= -\sigma_s (g_{h,j}^{n+1}, \psi),\;j = 1,2,\cdots,N_v.
				\label{DD-limit-g}
			\end{align}
		\end{subequations}
		We suppose that $q_h^{n+1} \in V_h^k$ satisfies that
		\begin{equation*}
			\mcD_h^{*}\bdp{\rho_h^{n+1}, \psi}
			= (q_h^{n+1},\psi),
			\qquad \forall \psi\in V_h^k.
		\end{equation*}
		Let $\psi = v_j q_h^{n+1}$, we have that
		\begin{equation}
			- v_j^2 \mcD_h^{*}\bdp{\rho_h^{n+1}, q_h^{n+1}} M_j
			+ \frac{v_j^2}{\theta}
			\bdp{E \rho_h^{n+1}, q_h^{n+1}} M_j
			= - v_j \sigma_s (g_{h,j}^{n+1}, q_h^{n+1}).
			\label{DD-g}
		\end{equation}
		Therefore, by summing \eqref{DD-g} over the velocity space
		$\sum_j \omega_j$, we have that
		\begin{equation}
			- \mathscr{D}^{n+1}
			+ \sum_j \omega_j \frac{v_j^2}{\theta}
			\bdp{E \rho_h^{n+1}, q_h^{n+1}} M_j
			= -\sigma_s \sum_j \omega_j v_j
			(g_{h,j}^{n+1}, q_h^{n+1}),
			\label{estimate-DD-sum-g}
		\end{equation}
		where
		\begin{equation}
			\mathscr{D}^{n+1}
			= \mu_2
			\mcD_h^{*}\bdp{\rho_h^{n+1}, q_h^{n+1}}
			= \mu_2 \norm{q_h^{n+1}}^2.
			\label{estimate-DD-1}
		\end{equation}
		Moreover, we can obtain that
		\begin{equation}
			\begin{split}
				\sum_j \omega_j \frac{v_j^2}{\theta} M_j
				\bdp{E \rho_h^{n+1}, q_h^{n+1}}
				= & \dfrac{\mu_2}{\theta}
				\bdp{q_{h}^{n+1}, \mfP(E \rho_h^{n+1})}  \\
				= & \dfrac{\mu_2}{\theta}
				\mcD_h^{*}(\rho_h^{n+1},\mfP(E \rho_h^{n+1})) \\
				= & \dfrac{\mu_2}{\theta}
				\mcD_h^{*}(\rho_h^{n+1},E \rho_h^{n+1})
				+ \dfrac{\mu_2}{\theta}
				\mcD_h^{*}(\rho_h^{n+1},\eta^{n+1}) \\
				= & \dfrac{\mu_2}{\theta}
				\mcD_h(E \rho_h^{n+1},\rho_h^{n+1})
				+ \dfrac{\mu_2}{\theta}
				\mcD_h(\eta^{n+1},\rho_h^{n+1}),
			\end{split}
		\end{equation}
		where $\eta^{n+1}$ in the cell $I_i$ is defined as
		\begin{equation}
			\begin{split}
				\eta^{n+1}
				& = (\mfP - \mfI)(E\rho_h^{n+1}) \\
				& = (\mfP - \mfI)((E - \overline{E}_i)\rho_h^{n+1}),
			\end{split}
		\end{equation}
		where $\overline{E}_i = \dfrac{1}{h_i}\int_{I_i}E\dd{x}$.
		We can deduce that
		\begin{equation}
			\begin{split}
				& \dfrac{1}{\theta} \sum_j \omega_j v_j^2 M_j
				\mcD_h(E\rho_h^{n+1},\rho_h^{n+1}) \\
				= & \dfrac{\mu_2}{\theta} 
				\bdp{
					-\sum_i \int_{I_i} E\rho_h^{n+1}
					\partial_x \rho_h^{n+1} \dd{x}
					+ \sum_i \widetilde{(E\rho_h^{n+1})}_{i+\frac12}
					\jump{\rho_h^{n+1}}_{i+\frac12}
				} \\
				= & \dfrac{\mu_2}{\theta} 
				\bdp{
					-\dfrac12 \sum_i \int_{I_i}
					E\partial_x(\rho_h^{n+1})^2 \dd{x}
					+ \sum_i \widetilde{(E\rho_h^{n+1})}_{i+\frac12}
					\jump{\rho_h^{n+1}}_{i+\frac12}
				} \\
				= & \dfrac{\mu_2}{\theta}
				\bdp{
					\dfrac12 \sum_i \int_{I_i}
					E_x(\rho_h^{n+1})^2 \dd{x}
					+ \sum_i
					\bdp{
						\widetilde{(E\rho_h^{n+1})}
						- \av{(E\rho_h^{n+1})}
					}_{i+\frac12}
					\jump{\rho_h^{n+1}}_{i+\frac12}
				} \\
				\leq &
				\dfrac{\mu_2}{2\theta}\bdp{\norm{E_x}_{\infty}\norm{\rho_h^{n+1}}^2
					+ \sum_i  \abs{E}_{i+\frac12} \jump{\rho_h^{n+1}}_{i+\frac12}^2}.
			\end{split}
			\label{Erho-multiply-rho}
		\end{equation}
		With the help of penalty term $p_h$, we can eliminate the jump term on the interface in \eqref{Erho-multiply-rho} as follows:
		\begin{equation}
			\begin{split}
				& -\dfrac{1}{\theta\sigma_s}
				\sum_j \omega_j v_j^2 M_j
				\mcD_h(E\rho_h^{n+1},\rho_h^{n+1})
				+ \kappa \norm{E}_{\infty}
				p_h(\rho_h^{n+1},\rho_h^{n+1}) \\
				\geq & -\dfrac{\mu_2}{2\theta \sigma_s}
				\norm{E_x}_{\infty}\norm{\rho_h^{n+1}}^2
				-\dfrac{\mu_2}{2\theta\sigma_s}
				\sum_i \abs{E}_{i+\frac12}\jump{\rho_h^{n+1}}^2_{i+\frac12}
				+ \kappa \norm{E}_{\infty}
				p_h(\rho_h^{n+1},\rho_h^{n+1}) \\
				\geq & -\dfrac{\mu_2}{2\theta \sigma_s}
				\norm{E_x}_{\infty}\norm{\rho_h^{n+1}}^2
				+ 
				\bdp{
					\dfrac{\kappa}{2}\sum_i \norm{E}_{\infty}
					\jump{\rho_h^{n+1}}^2_{i+\frac12}
					-\dfrac{\mu_2}{2\theta\sigma_s}
					\sum_i \abs{E}_{i+\frac12} \jump{\rho_h^{n+1}}^2_{i+\frac12}
				} \\
				\geq & -\dfrac{C_1}{2 \sigma_s}
				\norm{E_x}_{\infty}\norm{\rho_h^{n+1}}^2
				\qquad
				\text{(with } \kappa = \mu_2/(\theta\sigma_s)\text{)}.
			\end{split}
			\label{estimate-DD-2}
		\end{equation}
		To estimate the term $\mcD_{h}
		(\eta^{n+1},\rho_h^{n+1})$, we first estimate the trace of $\eta^{n+1}$ based on Lemma~\ref{E-inequality}:
		\begin{equation}
			\begin{aligned}
				\abs{\eta^{n+1}(x_{i-1/2}^+)}
				&\leq
				\abs{
					\left[\mfP\bigl((E-\overline{E}_i)
					\rho_h^{n+1}\bigr)\right](x_{i-1/2}^+)
				}
				+ \norm{E-\overline{E}_i}_{\infty,I_i}
				\abs{\rho_h^{n+1}(x_{i-1/2}^+)}
				\\
				&\leq
				C_{inv}^{\frac12} h_i^{-\frac12}
				\norm{\mfP\bigl((E-\overline{E}_i)
					\rho_h^{n+1}\bigr)}_{L^2(I_i)}  + C_{inv}^{\frac12} h_i^{-\frac12}
				\norm{E-\overline{E}_i}_{L^{\infty}(I_i)}
				\norm{\rho_h^{n+1}}_{L^2(I_i)}
				\\
				&\leq 
				2 C_{inv}^{\frac12} h_i^{-\frac12}
				\norm{E-\overline{E}_i}_{L^{\infty}(I_i)}
				\norm{\rho_h^{n+1}}_{L^2(I_i)}
				\\
				&\leq
				\sqrt{	\sigma C_{inv} h_x}
				\norm{E_x}_{\infty}
				\norm{\rho_h^{n+1}}_{L^2(I_i)}.
			\end{aligned}
		\end{equation}
		The same bound holds for $\abs{\eta^{n+1}(x_{i+1/2}^-)}$.
		By the orthogonality property of the elementwise $L^2$ projection
		$\mfP$, and since
		$\partial_x\rho_h^{n+1}|_{I_i}\in P^k(I_i)$, we have
		\begin{equation*}
			\int_{I_i}
			\eta^{n+1}\partial_x\rho_h^{n+1}\,\dd{x}
			= 0,
			\qquad \forall I_i\in\mcT_h.
		\end{equation*}
		Thus we obtain that
		\begin{equation}
			\begin{split}
				\abs{
					\dfrac{\mu_2}{\theta}
					\mcD_{h}
					(\eta^{n+1},\rho_h^{n+1})
				}
				= & \abs{
					\dfrac{\mu_2}{\theta}
					\bdp{
						-\sum_i \int_{I_i}
						\eta^{n+1}\partial_x\rho_h^{n+1}\dd{x}
						+ \sum_i \widetilde{\eta^{n+1}_{i+\frac12}}
						\jump{\rho_h^{n+1}}_{i+\frac12}
					}
				} \\
				= & \abs{
					\dfrac{\mu_2}{\theta}
					\sum_i \widetilde{\eta^{n+1}_{i+\frac12}}
					\jump{\rho_h^{n+1}}_{i+\frac12}
				} \\
				\leq & \dfrac{\mu_2}{\theta} 
				\bdp{\sum_i \abs{\widetilde{\eta^{n+1}_{i+\frac12}}}^2}^{\frac12}
				\bdp{\sum_i \jump{\rho_h^{n+1}}_{i+\frac12}^2}^{\frac12} \\
				\leq & \dfrac{ \sqrt{\sigma C_{inv} h_x} \mu_2}{\theta}
				\norm{E_x}_{\infty}
				\norm{\rho_h^{n+1}}
				\bdp{\sum_i \jump{\rho_h^{n+1}}_{i+\frac12}^2}^{\frac12} \\
				\leq  & {2 \sqrt{\sigma} C_{inv} C_1}
				\norm{E_x}_{\infty}
				\norm{\rho_h^{n+1}}^2.
			\end{split}
			\label{estimate-DD-3}
		\end{equation}
		The right hand side of \eqref{estimate-DD-sum-g} shows that
		\begin{equation}
			\begin{split}
				-\sigma_s \sum_j \omega_j v_j
				(g_{h,j}^{n+1},q_{h}^{n+1})
				= - \sigma_s \sum_j \omega_j v_j
				\mcD_h(g_{h,j}^{n+1},\rho_h^{n+1}).
			\end{split}
			\label{estimate-DD-4}
		\end{equation}
		Substituting \eqref{estimate-DD-sum-g} into the macroscopic equation \eqref{DD-limit-rho}, we obtain
		\begin{equation*}
			\begin{split}
				\bdp{
					\dfrac{\rho_h^{n+1}-\rho_h^n}{\Delta t},
					\rho_h^{n+1}
				}
				+ \dfrac{1}{\sigma_s}\mathscr{D}^{n+1}
				-\dfrac{\mu_2}{\theta\sigma_s}
				\bdp{E \rho_h^{n+1},q_h^{n+1}}
				+ \kappa \norm{E}_{\infty}
				p_h(\rho_h^{n+1},\rho_h^{n+1}) = 0.
			\end{split}
		\end{equation*}
		By combining the estimates in \eqref{estimate-DD-1}-\eqref{estimate-DD-4}, we obtain the energy evolution in the diffusion limit as follows:
		\begin{equation*}
			\dfrac{1}{2\Delta t}
			\left(
			\norm{\rho_h^{n+1}}^2-\norm{\rho_h^n}^2
			+\norm{\rho_h^{n+1}-\rho_h^n}^2
			\right)
			\leq \dfrac{C_4}{\sigma_s}
			\norm{E_x}_{\infty}\norm{\rho_h^{n+1}}^2,
		\end{equation*}
		where $C_4 = {C_1}\bdp{\dfrac{1}{2} + 2 \sqrt{\sigma} C_{inv} }$. Consequently,
		\begin{equation*}
			\bdp{1-\dfrac{2 C_4 \Delta t\norm{E_x}_{\infty}}{\sigma_s}}
			\norm{\rho_h^{n+1}}^2
			\leq \norm{\rho_h^n}^2.
		\end{equation*}
		Therefore, if $\Delta t \leq \dfrac{\sigma_s}{4 C_4 \norm{E_x}_{\infty}}$ and $0\leq (n+1)\Delta t \leq T$, we can obtain 
		\begin{equation*}
			\begin{split}
				\norm{\rho_h^{n+1}}^2
				\leq
				\bdp{1+\dfrac{4 C_4 \Delta t\norm{E_x}_{\infty}}{\sigma_s}}
				\norm{\rho_h^n}^2 \leq
				\exp\bdp{
					\dfrac{4 C_4 T\norm{E_x}_{\infty}}{\sigma_s}
				}
				\norm{\rho_h^0}^2.
			\end{split}
		\end{equation*}
	\end{proof}
	
	\begin{remark}
		{Proposition~\ref{energy-analysis-DD-limit} establishes
		the stability of the limiting IMEX-DG-FD-P scheme under the
		mesh-independent time step condition
		$\Delta t\leq C\sigma_s\norm{E_x}_{\infty}^{-1}$.} Under this condition, the discrete density energy admits
		an upper bound with an exponential growth rate of order $\mcO(\norm{E_x}_{\infty}/\sigma_s)$. The growth rate from Proposition~\ref{energy-analysis-DD-limit} agrees with \eqref{energy-relation-macro}. Compared with the time step restriction involving
		$\norm{E}_{\infty}^2$ in
		Proposition~\ref{energy-analysis-eps-unified},
		the restriction in
		Proposition~\ref{energy-analysis-DD-limit}
		depends only on the spatial variation of the electric
		field and can be significantly less restrictive for
		strong but slowly varying electric fields.
		For a spatially constant electric field, the density energy
		is non-increasing for every $\Delta t>0$ and the scheme is unconditionally stable. {In Example~\ref{TimeTest}, we provide numerical
			evidence supporting the stability estimate established in
			Proposition~\ref{energy-analysis-DD-limit}.}
	\end{remark}

	\section{Numerical Results}
	\label{numerical-resultss}
	In this section, we investigate the performance of the proposed numerical
	scheme through a series of numerical examples. The scheme is
	implemented in \texttt{C++} using double-precision arithmetic. Unless
	otherwise stated, the sparse linear systems arising from the
	discretization of the Poisson equation are solved using Eigen's
	\texttt{PardisoLLT} interface to Intel MKL PARDISO. All computations
	were performed on an Intel Xeon Gold 6348 CPU (2.6 GHz). Motivated by the stability analysis in Section~\ref{stability-analysis}, the time step is given in Appendix~\ref{time-step-size}.
	
	{The numerical boundary treatment for the inflow boundary condition $f = f_{\text{in}},\,x\in\partial\Omega_x,\,v\cdot\mathbf{n} < 0$ is important in the simulations of kinetic equations, where $\mathbf{n}$ denotes the unit outward normal to $\partial\Omega_x$ at $x$. Such a closed boundary treatment has been widely used for kinetic equations. We omit the details here and refer the reader to \cite{2021PengAPDG-IMEX-S,2015JangAPDGIMEXScheme,2020PengAPIMEXDGLinearKinetic,2023ZhangAPSLFDKineticTransport,2024CaiAPSLDGkinetic}. Besides, to avoid an unbounded penalty coefficient as $\sigma_s\to0$
	and accommodate the collisionless case, we set $\kappa = \min\left\{\mu_2/(\theta\sigma_s),10\right\}$.}
	\begin{example}{\em \label{acctest}}
		(\textbf{Accuracy Test})
		To assess the convergence of our IMEX$r$-DG$r$-FD$r$-P scheme with accuracy order $r$ for the SBE with Poisson equation, we use the following
		smooth manufactured solution:
		\begin{subequations}
			\begin{equation*}
				\rho = \rho_d + \gamma e^{-\theta t}\sin(x),\quad
				\rho_d(x,t) = 1,\quad
				g = - v M \rho_x + \dfrac{1}{\theta}v M E \rho,\quad 
				f = \rho M + \veps g.
			\end{equation*}
			\begin{equation*}
				\Phi = - e^{-\theta t}\sin(x),\quad 
				E = e^{-\theta t}\cos(x).
			\end{equation*}
		\end{subequations}
		Let $\theta = 1$, $\sigma_s = 1$, and $\gamma = 0.8$. The source term $G$ is set as
		\begin{equation}
			G = \partial_t f + \dfrac{1}{\veps}\bdp{v\partial_{x}f - E\partial_{v}f} - \dfrac{\sigma_s}{\veps^2} Q(f). 
		\end{equation}
		The computational domain is set as $\Omega_x = [0,2\pi]$ and $\Omega_v = [-10,10]$, i.e., $v_{\max} = 10$. In our numerical tests, using WENO3-JS for the acceleration term
		yielded convergence rates below the expected third order.
		We therefore discretize the acceleration term $-E\partial_v g$
		using WENO5-JS~\cite{1996JiangWENO}.
		\begin{table}[htbp]
			\centering
			\caption{Example~\ref{acctest}: Numerical errors and convergence orders
				with $\veps=1$.}
			\begin{tabular}{c|c|c c|c c|c c}
				\toprule
				$r$ & $N_x\times N_v$ & $L^1$ error & order & $L^2$ error & order & $L^\infty$ error & order \\
				\midrule
				\multirow{4}{*}{$1$}
				& $5 \times 40$ & 1.36e+00 & -- & 6.31e-01 & -- & 5.91e-01 & -- \\
				& $10 \times 80$ & 7.75e-01 & 0.81 & 3.84e-01 & 0.72 & 3.47e-01 & 0.77 \\
				& $20 \times 160$ & 4.24e-01 & 0.87 & 2.14e-01 & 0.85 & 2.03e-01 & 0.77 \\
				& $40 \times 320$ & 2.25e-01 & 0.92 & 1.13e-01 & 0.92 & 1.07e-01 & 0.92 \\
				\midrule
				\multirow{4}{*}{$2$}
				& $5 \times 40$ & 4.07e-01 & -- & 2.07e-01 & -- & 3.07e-01 & -- \\
				& $10 \times 80$ & 8.34e-02 & 2.29 & 4.27e-02 & 2.28 & 6.63e-02 & 2.21 \\
				& $20 \times 160$ & 1.82e-02 & 2.20 & 9.38e-03 & 2.19 & 1.41e-02 & 2.23 \\
				& $40 \times 320$ & 4.32e-03 & 2.07 & 2.22e-03 & 2.08 & 3.30e-03 & 2.10 \\
				\midrule
				\multirow{4}{*}{$3$}
				& $5 \times 40$ & 4.39e-02 & -- & 2.30e-02 & -- & 3.89e-02 & -- \\
				& $10 \times 80$ & 6.38e-03 & 2.78 & 3.80e-03 & 2.60 & 7.76e-03 & 2.33 \\
				& $20 \times 160$ & 7.67e-04 & 3.06 & 4.72e-04 & 3.01 & 9.55e-04 & 3.02 \\
				& $40 \times 320$ & 9.31e-05 & 3.04 & 5.77e-05 & 3.03 & 1.18e-04 & 3.02 \\
				\bottomrule
			\end{tabular}
			\label{table:eps-0-order}
		\end{table}
		\begin{table}[htbp]
			\centering
			\caption{Example~\ref{acctest}: Numerical errors and convergence orders
				with $\veps=10^{-6}$.}
			\begin{tabular}{c|c|c c|c c|c c}
				\toprule
				$r$ & $N_x\times N_v$ & $L^1$ error & order & $L^2$ error & order & $L^\infty$ error & order \\
				\midrule
				\multirow{4}{*}{$1$}
				& $5 \times 40$ & 1.01e+00 & -- & 4.90e-01 & -- & 4.88e-01 & -- \\
				& $10 \times 80$ & 5.86e-01 & 0.78 & 2.80e-01 & 0.81 & 2.67e-01 & 0.87 \\
				& $20 \times 160$ & 3.28e-01 & 0.84 & 1.57e-01 & 0.84 & 1.53e-01 & 0.80 \\
				& $40 \times 320$ & 1.79e-01 & 0.87 & 8.48e-02 & 0.89 & 8.10e-02 & 0.92 \\
				\midrule
				\multirow{4}{*}{$2$}
				& $5 \times 40$ & 1.99e-01 & -- & 1.11e-01 & -- & 1.54e-01 & -- \\
				& $10 \times 80$ & 4.47e-02 & 2.15 & 2.47e-02 & 2.17 & 3.82e-02 & 2.01 \\
				& $20 \times 160$ & 9.77e-03 & 2.19 & 5.58e-03 & 2.15 & 8.77e-03 & 2.12 \\
				& $40 \times 320$ & 2.28e-03 & 2.10 & 1.34e-03 & 2.06 & 2.07e-03 & 2.08 \\
				\midrule
				\multirow{4}{*}{$3$}
				& $5 \times 40$ & 1.82e-02 & -- & 1.18e-02 & -- & 1.92e-02 & -- \\
				& $10 \times 80$ & 2.20e-03 & 3.04 & 1.40e-03 & 3.08 & 2.53e-03 & 2.92 \\
				& $20 \times 160$ & 2.85e-04 & 2.95 & 1.72e-04 & 3.03 & 3.00e-04 & 3.08 \\
				& $40 \times 320$ & 3.63e-05 & 2.98 & 2.13e-05 & 3.01 & 3.58e-05 & 3.07 \\
				\bottomrule
			\end{tabular}
			\label{table:eps-6-order}
		\end{table}
		\begin{table}[htbp]
			\centering
			\caption{Example~\ref{acctest}: Numerical errors and convergence orders
				with $\veps=10^{-2}$.}
			\begin{tabular}{c|c|c c|c c|c c}
				\toprule
				$r$ & $N_x\times N_v$ & $L^1$ error & order & $L^2$ error & order & $L^\infty$ error & order \\
				\midrule
				\multirow{4}{*}{$1$}
				& $5 \times 40$ & 1.02e+00 & -- & 4.92e-01 & -- & 4.87e-01 & -- \\
				& $10 \times 80$ & 5.91e-01 & 0.78 & 2.82e-01 & 0.81 & 2.69e-01 & 0.86 \\
				& $20 \times 160$ & 3.31e-01 & 0.84 & 1.58e-01 & 0.84 & 1.54e-01 & 0.81 \\
				& $40 \times 320$ & 1.77e-01 & 0.90 & 8.48e-02 & 0.90 & 8.11e-02 & 0.92 \\
				\midrule
				\multirow{4}{*}{$2$}
				& $5 \times 40$ & 2.13e-01 & -- & 1.18e-01 & -- & 1.64e-01 & -- \\
				& $10 \times 80$ & 4.45e-02 & 2.26 & 2.47e-02 & 2.25 & 3.92e-02 & 2.07 \\
				& $20 \times 160$ & 9.84e-03 & 2.18 & 5.59e-03 & 2.14 & 9.09e-03 & 2.11 \\
				& $40 \times 320$ & 2.36e-03 & 2.06 & 1.35e-03 & 2.05 & 2.24e-03 & 2.02 \\
				\midrule
				\multirow{4}{*}{$3$}
				& $5 \times 40$ & 1.86e-02 & -- & 1.19e-02 & -- & 1.94e-02 & -- \\
				& $10 \times 80$ & 2.29e-03 & 3.02 & 1.41e-03 & 3.08 & 2.42e-03 & 3.00 \\
				& $20 \times 160$ & 5.16e-04 & 2.15 & 2.54e-04 & 2.47 & 3.38e-04 & 2.84 \\
				& $40 \times 320$ & 4.22e-04 & 0.29 & 1.92e-04 & 0.40 & 1.36e-04 & 1.31 \\
				\bottomrule
			\end{tabular}
			\label{table:eps-2-order}
		\end{table}
		
		As shown in Table~\ref{table:eps-0-order}, Table~\ref{table:eps-6-order}, and Table~\ref{table:eps-2-order}, in the Vlasov regime ($\varepsilon=1$) and near the diffusion limit ($\varepsilon=10^{-6}$), we observe the expected convergence order for our IMEX-DG-FD-P scheme. In the intermediate regime ($\varepsilon=10^{-2}$), the observed rates decrease when the mesh size $\bdp{h_x,h_v}$ is comparable to $\varepsilon$. 
		%With further mesh refinement at fixed $\varepsilon$, the expected third-order convergence will be recovered.
	\end{example}

	\begin{example} {\em
			\label{StaticE}}
			(\textbf{Static electric field Test})
			Following \cite{2026DingDGBoltzmannDiffusive,2000JinBoltzmannDiffusive}, we consider a benchmark problem with a prescribed electric field. The computational domain is
			\begin{equation*}
				x\in [0,1],
			\end{equation*}
			and the inflow boundary conditions are given by
			\begin{equation*}
				f_{\mathrm{in}}(v) = M(v), \qquad x\in \partial \Omega_x.
			\end{equation*}
			Moreover, the source term is taken as $G = 0$,
			and the electric potential is prescribed by
			\begin{equation*}
				\Phi(x)=\exp\bigl(-c(1/4-x)^2\bigr),
			\end{equation*}
			where $c = 50\exp(1)$.
			We consider the cases $\varepsilon=0.5$ and $\veps = 10^{-6}$. The collision frequency $\sigma_s = 1$. The computation is performed on a uniform $100\times 200$ phase-space mesh by using the third-order scheme in both space and time. Figure~\ref{fig:StaticE_f} presents surface plots of the numerical
			distribution function $f_h$ for $\veps=0.5$ at
			$T=0.05$, $T=0.5$, and $T=5$. Figure~\ref{fig:StaticE_rho} compares the numerical density profiles
			for the two values of $\veps$ at the same times. The numerical results suggest that, for fixed $\sigma_s$,
			the distribution functions corresponding to the tested values
			of $\veps$ approach a common steady state as time increases.
			
			\begin{figure}[htbp]
				\centering
				\begin{minipage}[b]{0.32\textwidth}
					\centering
					\includegraphics[width=\textwidth]{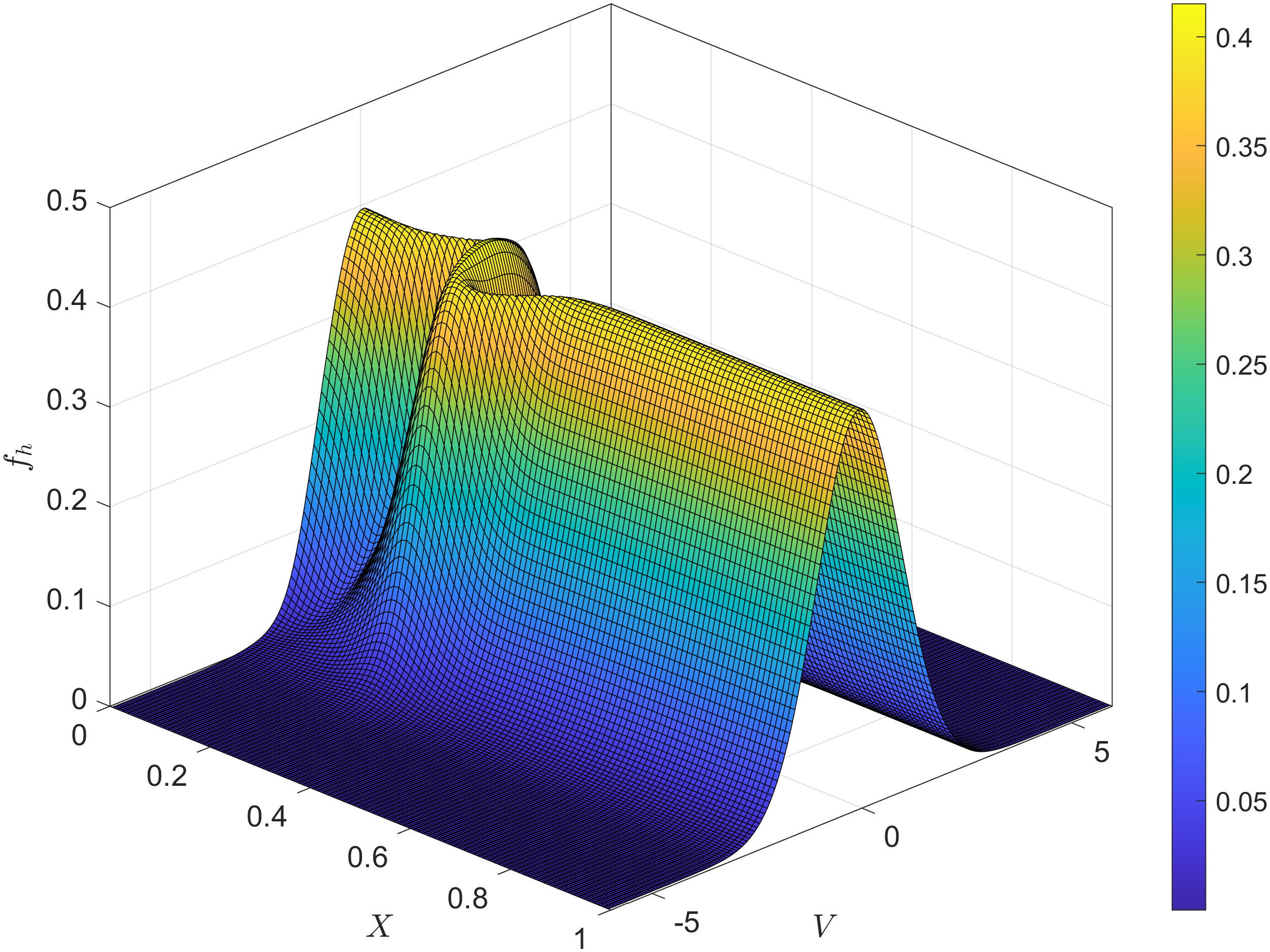}
					\panelcaption{(a) $T=0.05$.}
				\end{minipage}
				\hfill
				\begin{minipage}[b]{0.32\textwidth}
					\centering
					\includegraphics[width=\textwidth]{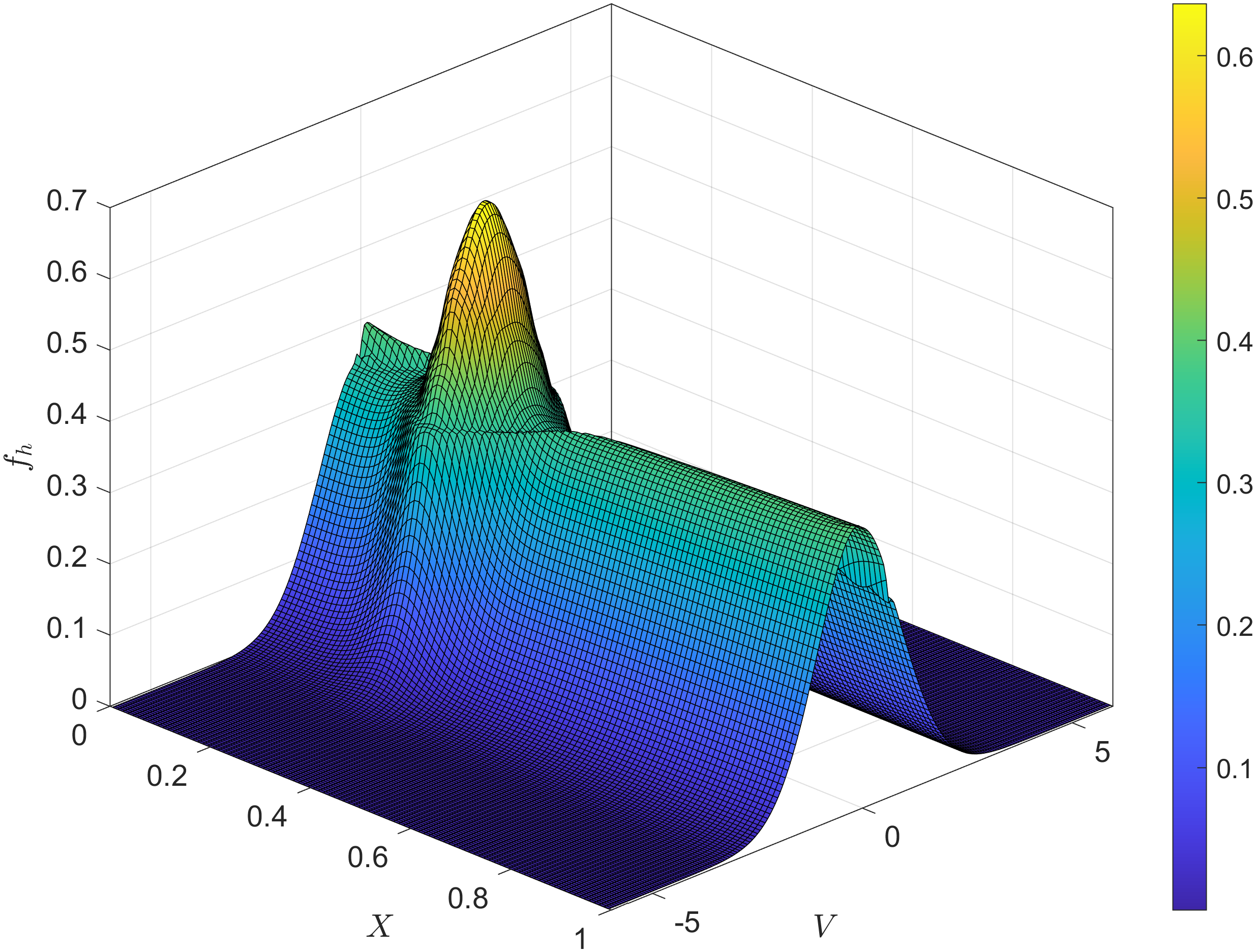}
					\panelcaption{(b) $T=0.5$.}
				\end{minipage}
				\hfill
				\begin{minipage}[b]{0.32\textwidth}
					\centering
					\includegraphics[width=\textwidth]{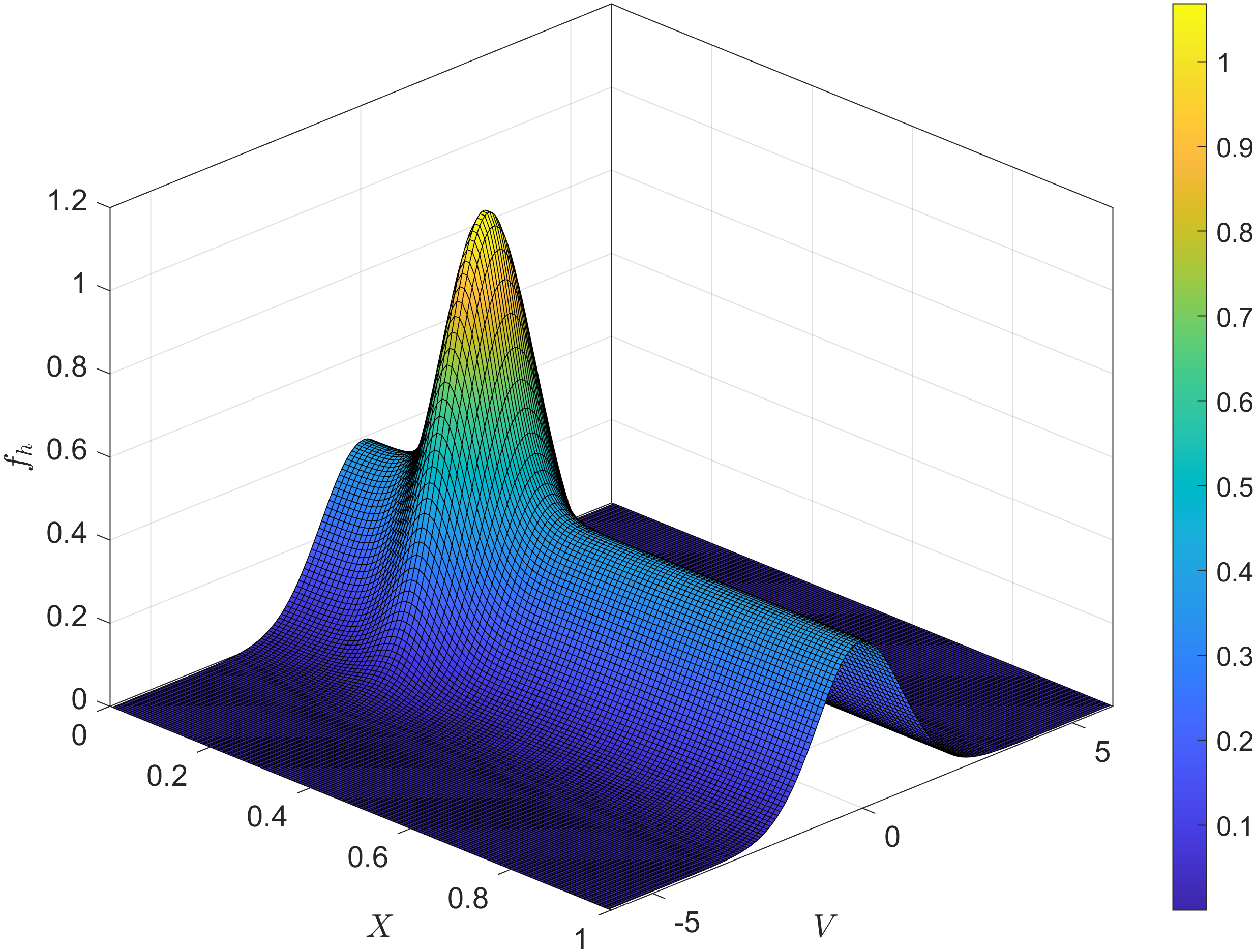}
					\panelcaption{(c) $T=5$.}
				\end{minipage}
				\caption{Example~\ref{StaticE}: Surface plots of the numerical
					distribution function $f_h$ for $\veps=0.5$ at
					$T=0.05$ (a), $T=0.5$ (b), and $T=5$ (c),
					computed on a uniform $100\times200$ phase-space mesh.}
				\label{fig:StaticE_f}
			\end{figure}
			
			\begin{figure}[htbp]
				\centering
				\includegraphics[width=0.4\textwidth]{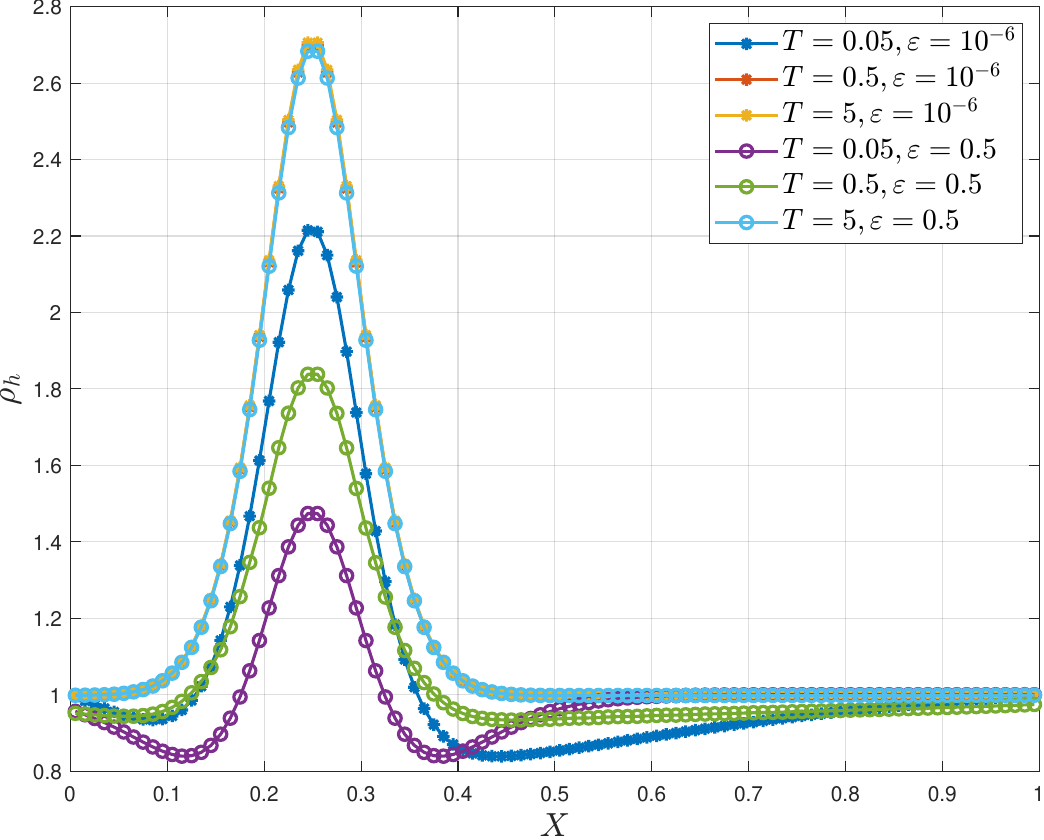}
				\caption{{Example~\ref{StaticE}: Numerical density profiles
					for $\veps=0.5$ and $\veps=10^{-6}$ at
					$T=0.05$, $T=0.5$, and $T=5$,
					computed on a uniform $100\times200$ phase-space mesh.}}
				\label{fig:StaticE_rho}
			\end{figure}
	\end{example}
	
	\begin{example}{\em
			\label{Unipolar} }
			(\textbf{Unipolar diode})
			We consider a $\rho^{+}\rho\rho^{+}$ unipolar diode near the diffusion
			limit, using a setup similar to those in
			\cite{2000JinBoltzmannDiffusive,2026DingDGBoltzmannDiffusive,2014DimarcoImexRKBoltzmannPoisson,2019StochastiBipolarSemiconductorBoltzmann}.
			We set $\varepsilon = 0.001$ and $\gamma = 0.002$.
			The computational domains are $\Omega_x = [0,1]$ and $\Omega_v = [-6,6]$.
			The initial condition is $f^0(x,v) = M(v)$, and the doping profile is
			given by
			\begin{equation*}
				\rho_d(x) = 1 - c\left[
				\tanh\left(\frac{x-x_1}{s}\right)
				- \tanh\left(\frac{x-x_2}{s}\right)
				\right],
			\end{equation*}
			where $c = (1-0.001)/2$, $s = 0.02$, $x_1 = 0.3$, and $x_2 = 0.7$.
			We impose inflow boundary conditions at both ends of $\Omega_x$ and
			advance the solution to $T = 0.05$.
			
			Figure~\ref{fig:Unipolar} compares the density $(\rho_h)$, the electric field $(E_h)$, and the electric potential $(\Phi_h)$  computed by the
			IMEX-DG-FD-P scheme with the reference solution from DDE.
			The close agreement between the two profiles illustrates the AP
			behavior of the scheme.
			
			\begin{figure}[htbp]
				\centering
				\begin{minipage}[b]{0.32\textwidth}
					\centering
					\includegraphics[width=\textwidth]{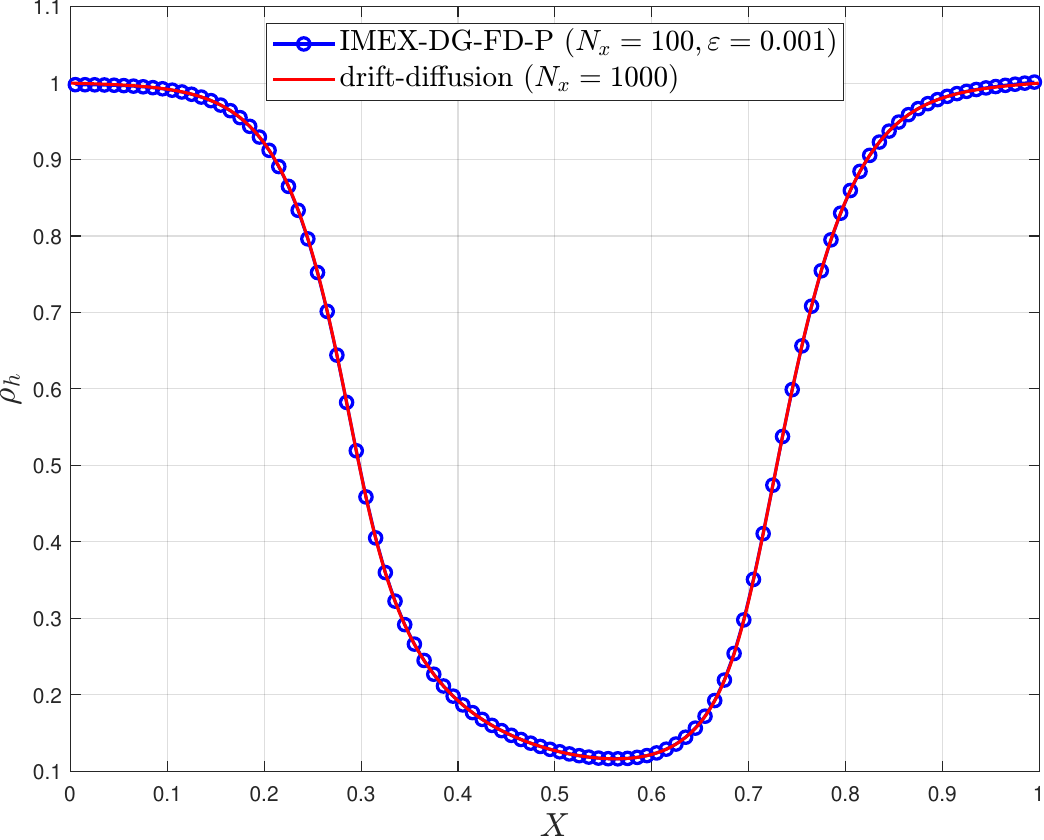}
					\panelcaption{(a) $\rho_h$.}
				\end{minipage}
				\hfill
				\begin{minipage}[b]{0.32\textwidth}
					\centering
					\includegraphics[width=\textwidth]{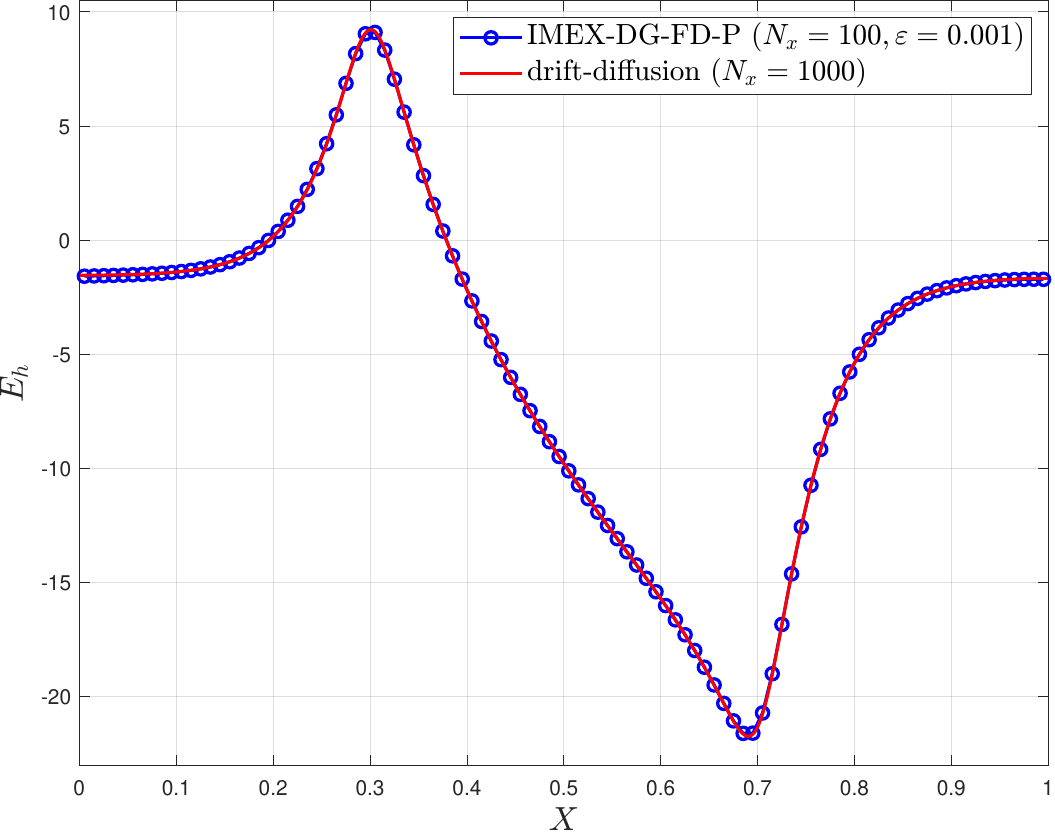}
					\panelcaption{(b) $E_h$.}
				\end{minipage}
				\hfill
				\begin{minipage}[b]{0.32\textwidth}
					\centering
					\includegraphics[width=\textwidth]{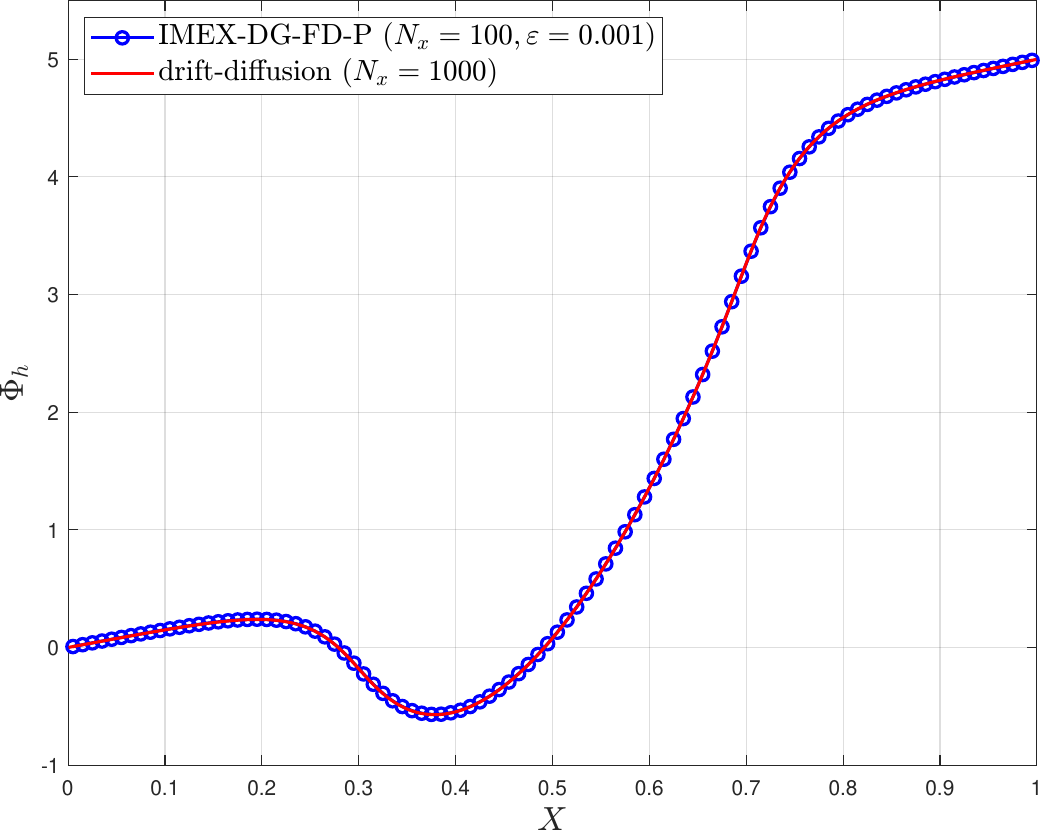}
					\panelcaption{(c) $\Phi_h$.}
				\end{minipage}
				\caption{{Example~\ref{Unipolar}: (a) $\rho_h$, (b) $E_h$, and (c) $\Phi_h$ at $T = 0.05$.
					The blue curve shows the IMEX-DG-FD-P solution on a $100\times200$ mesh, 
					and the red curve shows the reference solution from DDE.}}
				\label{fig:Unipolar}
			\end{figure}
	\end{example}
	
	\begin{example} {\em
			\label{SiMultiScale} }
			(\textbf{Multi-scale Silicon diode})
			Following the example in \cite{2021AnalysisNewImplicitSolver,2020FastImplicitSemiconductor}, we consider the silicon diode benchmark problem near the diffusion limit. The spatially dependent scattering coefficient is given by
			\begin{equation*}
				\sigma_s(x)
				=
				\begin{cases}
					\sigma_{\min}, & x\in [0.1,0.5],\\
					1, & \text{otherwise},
				\end{cases}
			\end{equation*}
			where $\sigma_{\min}=0.277$. The discontinuous profile of $\sigma_s$ is smoothed by cubic spline transitions from $1$ to $\sigma_{\min}$.
			
			The Knudsen number is taken as $\varepsilon=0.056$. The initial condition is chosen as
			\begin{equation*}
				f^0(x,v)=\rho^0(x)M(v),
			\end{equation*}
			where $M(v)$ is the normalized Maxwellian. The doping profile and initial density are given by
			\begin{equation*}
				\rho_d = \rho^0(x)=
				\begin{cases}
					2, & x\in [0.1,0.5],\\
					500, & \text{otherwise}.
				\end{cases}
			\end{equation*}
			Inflow boundary conditions are imposed at the two ends of the computational domain. The computation is carried out up to final time $T=0.5$.
			
			Following the penalization strategy in
			\cite{2014DimarcoImexRKBoltzmannPoisson,2019MicroMacroAP},
			we split the relaxation term in the microscopic equation as
			\begin{equation*}
				-\sigma_s(x)g
				=
				-\underbrace{\beta\sigma_M g}_{\text{implicit}}
				-\underbrace{\bigl(\sigma_s(x)-\beta\sigma_M\bigr)g}_{\text{explicit}},
			\end{equation*}
			where $\beta$ is a positive constant and $\sigma_M = \max{\sigma_s}$. The spatially constant penalty coefficient $\beta\sigma_M$ simplifies
			the application of $\Theta^{-1}$. The same strategy can be used for
			more general collision operators $Q$ when a suitable penalty operator
			is available.
			
			Figure~\ref{fig:SiMultiScale_f} compares the contour plots of the $\log_{10}(f_h)$ and density profile $\rho_h$ at the final time. We compute the
			fine-grid reference solution using the IMEX$1$-DG$1$-FD$1$-P scheme
			and the coarse-grid solution using the IMEX$3$-DG$3$-FD$5$-P scheme
			with WENO5 in the velocity direction. The coarse-grid solution
			captures the main phase-space structures and the transition layers
			visible in the reference solution.
			
			\begin{figure}[htbp]
				\centering
				\begin{minipage}[b]{0.3\textwidth}
					\centering
					\includegraphics[width=\textwidth]{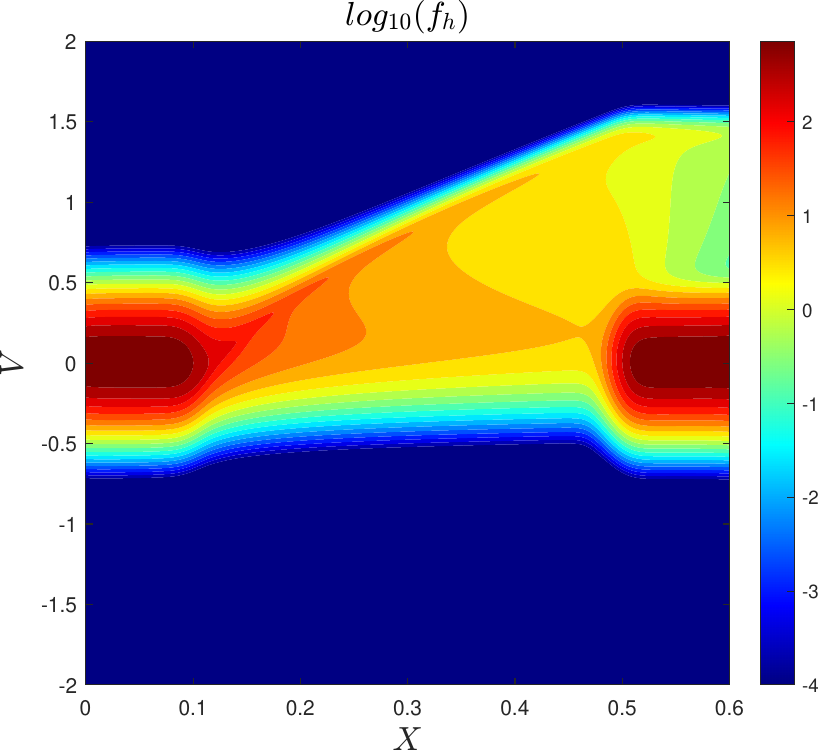}
					\panelcaption{(a) Reference solution on $2000\times 2500$ mesh.}
				\end{minipage}
				%			\hfill
				%			\begin{minipage}[b]{0.3\textwidth}
					%				\centering
					%				\includegraphics[width=\textwidth]{SiMultiScale_X100_V200_v2_ox3_ot3_knu0.056000_T0.500000_cbeta0.550000_isviscosity1_f_numerical.pdf}
					%				\panelcaption{(b) Linear difference in $v$ on $100\times 200$ mesh.}
					%			\end{minipage}
				\hfill
				\begin{minipage}[b]{0.3\textwidth}
					\centering
					\includegraphics[width=\textwidth]{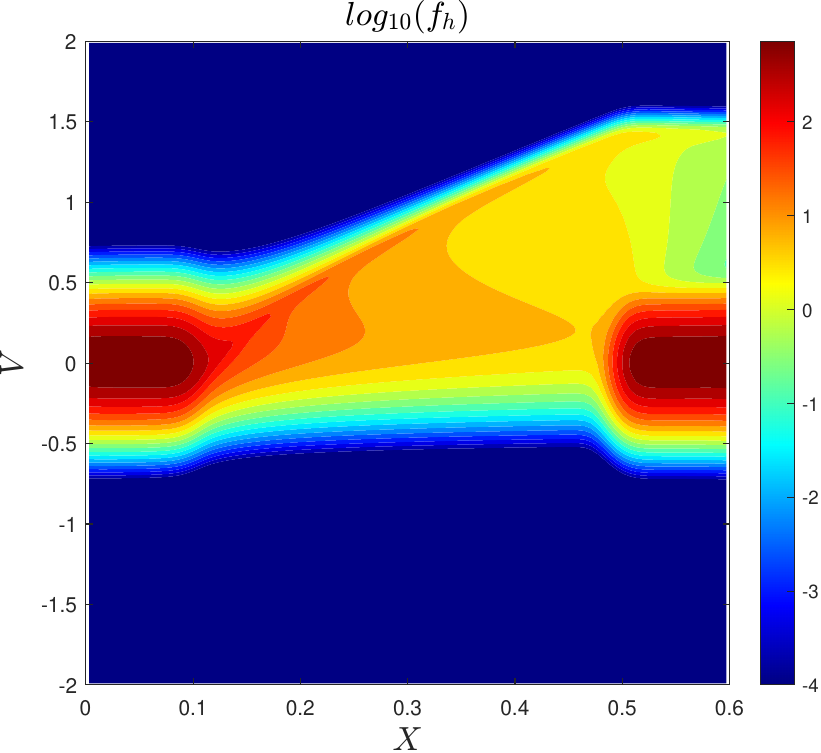}
					\panelcaption{(b) IMEX$3$-DG$3$-FD$5$-P on $100\times 200$ mesh.}
				\end{minipage}
				\hfill
				\begin{minipage}[b]{0.3\textwidth}
					\centering
					\includegraphics[width=\textwidth]{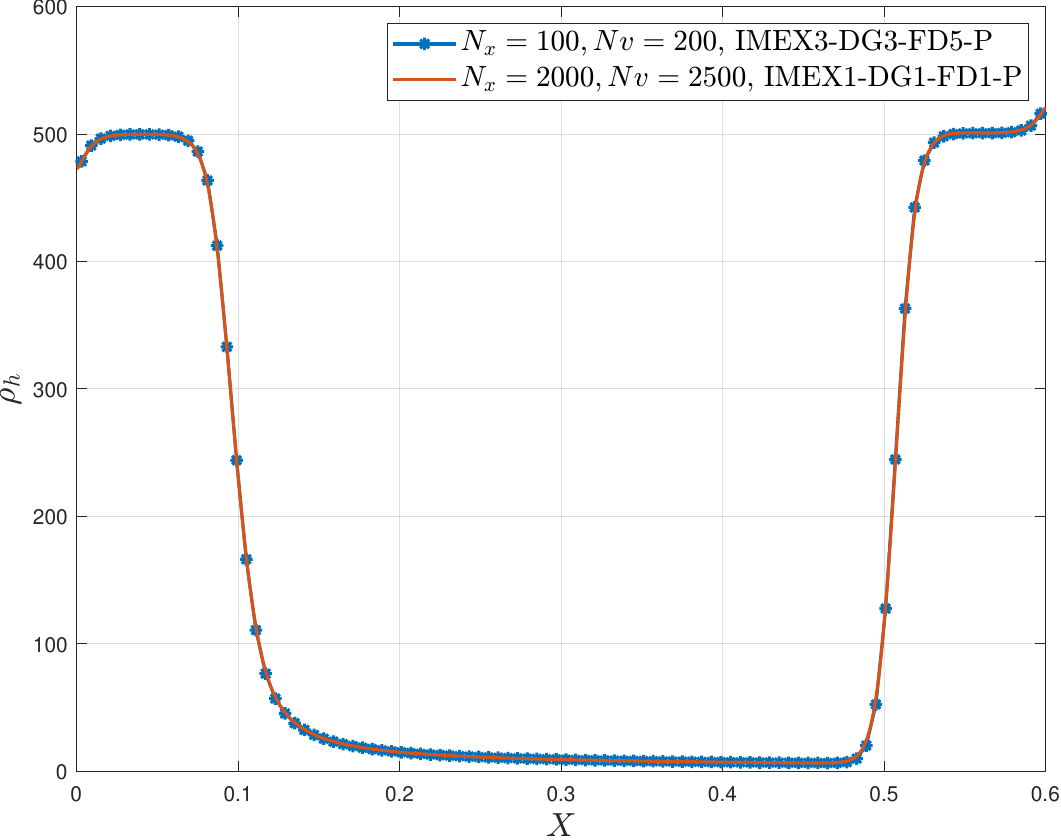}
					\panelcaption{(c) Comparision of density $\rho_h$ profile between reference and coarse-grid solution.}
				\end{minipage}
				\caption{Example~\ref{SiMultiScale}: The contour plots of the $\log_{10}(f_h)$ at $T=0.5$. The fine-grid solution on a $2000\times 2500$ mesh is used as the reference solution (a), while the coarse-grid results on a $100\times 200$ mesh are obtained by IMEX$3$-DG$3$-FD$5$-P scheme (b), respectively. The comparision of density profile $\rho_h$ between reference and coarse-grid solution is illustrated in (c).}
				\label{fig:SiMultiScale_f}
			\end{figure}
	\end{example}

	\begin{example}{\em
			\label{TimeTest} }
		(\textbf{Stable $\Delta t$ verification})
		{
		Proposition~\ref{energy-analysis-DD-limit}
		gives the sufficient stability condition
		$\Delta t \leq C\sigma_s\norm{E_x}_\infty^{-1}$ for the limiting scheme.
		We examine how the electric field gradient affects the stability of the
		IMEX-DG-FD-P scheme in two experiments in the diffusion limit $\veps = 10^{-6}$.}
		
		{
		We classify a time step as stable if the computation reaches the final
		time $T$ without numerical blow-up. When we find a stable step and a
		larger unstable step, we estimate the stability threshold by bisection.
		In both tables, $\Delta t_{\mathrm{s}}$ denotes the largest stable time step
		observed for the parameters for the corresponding electric field $E$.}
		
		{
		In the first experiment, we prescribe a constant field $E$ and set
		$N_x=N_v=80$ and $T=10$. Since $E_x=0$, the stability condition for
		the limiting scheme imposes no restriction on $\Delta t$.
		As shown in Table~\ref{table:constantE}, the scheme remains stable
		at $\Delta t=1$ for all four electric field tested.}
		
		{
		In the second experiment, we vary $\gamma$ in the
		unipolar diode test of Example~\ref{Unipolar}.
		Since the initial density and the doping profile are
		independent of $\gamma$, the Poisson equation yields
		\begin{equation*}
			\norm{E_x(0,\cdot)}_\infty
			= \dfrac{\norm{\rho(0,\cdot)-\rho_d}_\infty}{\gamma}
			\propto \gamma^{-1}.
		\end{equation*}
		As shown in Table~\ref{table:unipolar-time},
		the maximum stable time step is approximately
		proportional to $\gamma$.
		Taken together, these numerical results suggest that
		the stability condition involving $\norm{E_x}_\infty$
		in Proposition~\ref{energy-analysis-DD-limit}
		more accurately captures the observed dependence
		of the stable time step on the electric field near
		the diffusion limit than the $\veps$-uniform stability
		condition involving $\norm{E}_\infty^2$
		in Proposition~\ref{energy-analysis-eps-unified}.
			\begin{table}[!htbp]
				\centering
				\small
				\setlength{\tabcolsep}{4pt}
				\renewcommand{\arraystretch}{1.05}
				\begin{minipage}[t]{0.43\linewidth}
					\centering
					\caption{Example~\ref{TimeTest}. Stable time steps for constant $E$.}
					\label{table:constantE}
					\begin{tabular}{c|c c}
						\toprule
						$E$ & $\Delta t_{\mathrm{s}}$ & $p$ \\
						\midrule
						$20$  & $1.00$ & --     \\[.35\normalbaselineskip]
						$40$  & $1.00$ & $0.00$ \\[.35\normalbaselineskip]
						$80$  & $1.00$ & $0.00$ \\[.35\normalbaselineskip]
						$160$ & $1.00$ & $0.00$ \\
						\bottomrule
					\end{tabular}
				\end{minipage}\hfill
				\begin{minipage}[t]{0.52\linewidth}
					\centering
					\caption{Example~\ref{TimeTest}. Stable time steps for the unipolar diode.}
					\label{table:unipolar-time}
					\begin{tabular}{c|c c}
						\toprule
						$\gamma$ & $\Delta t_{\mathrm{s}}$ & $p$ \\
						\midrule
						$2.00\times10^{-2}$ & $5.000\times10^{-2}$ & --     \\
						$1.00\times10^{-2}$ & $2.350\times10^{-2}$ & $1.09$ \\
						$5.00\times10^{-3}$ & $1.035\times10^{-2}$ & $1.18$ \\
						$2.50\times10^{-3}$ & $4.691\times10^{-3}$ & $1.14$ \\
						$1.25\times10^{-3}$ & $2.221\times10^{-3}$ & $1.08$ \\
						\bottomrule
					\end{tabular}
				\end{minipage}
			\end{table}}
	\end{example}
	
	In the following numerical examples, we consider several instability benchmarks in the Vlasov regime with small collision. We always set $\veps = 1$ and the collision frequency $\sigma_s \leq 0.1$. We apply IMEX$3$-DG$3$-FD$5$-P scheme for the SBE equations in the following numerical examples, including Landau damping, two-stream instability, bump-on-tail instability, and multi-vortex instability. 
	%The
	%initial distribution function always takes the form
	%\[
	%f(0,x,v)=f^{\delta}(v)\bigl(1+\delta\cos(kx)\bigr),
	%\]
	%where $f^{\delta}$ is the corresponding velocity function, $\delta$ is the
	%perturbation amplitude, and $k$ is the wavenumber.
	
	\begin{example} {\em
			\label{Landau damping} }
			(\textbf{Landau damping}) 
			In this example, we consider the classical strong Landau damping problem. The initial distribution function is taken as a perturbed Maxwellian,
			\begin{equation*}
				f(0,x,v)
				=
				\frac{1}{\sqrt{2\pi}}
				\left(1+\delta\cos(kx)\right)
				e^{-v^2/2},
			\end{equation*}
			where $\delta=0.5$ and $k = 0.5$. This test is used to examine the capability of the proposed scheme in capturing the phase mixing mechanism and the damping behavior of the self-consistent electric field.
			
			The simulation is performed on a uniform
			$400\times 800$ mesh in the phase space.
			We consider two cases with different collision
			frequency, namely $\sigma_s=0$ and $\sigma_s=0.1$.
			Figure~\ref{fig:LandauDamping_f} presents the contour
			plots of the numerical distribution function $f_h$
			at $T=4$, $T=40$, and $T=50$ for both cases.
			In the collisionless case ($\sigma_s=0$),
			the numerical solution develops increasingly fine
			filamentary structures in the phase space as time
			evolves, reflecting the phase mixing mechanism
			characteristic of Landau damping.
			The results for $\sigma_s=0.1$ provide a comparison
			illustrating the influence of collisions on the
			phase-space dynamics.
			
			\begin{figure}[htbp]
				\centering
				\begin{minipage}[b]{0.32\textwidth}
					\centering
					\includegraphics[width=\textwidth]{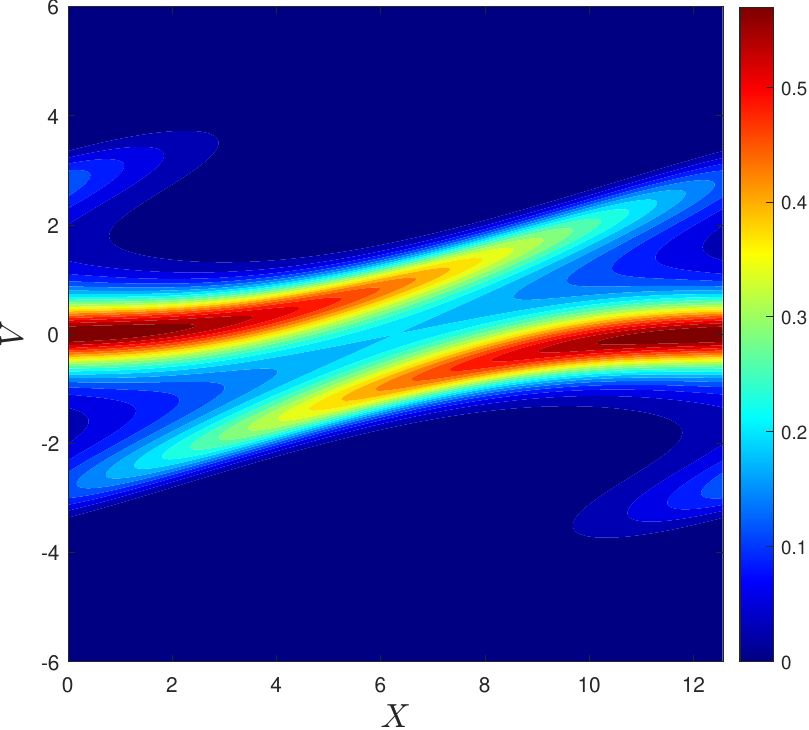}
					\panelcaption{(a) $T=4, \sigma_s = 0$.}
				\end{minipage}
				\hfill
				\begin{minipage}[b]{0.32\textwidth}
					\centering
					\includegraphics[width=\textwidth]{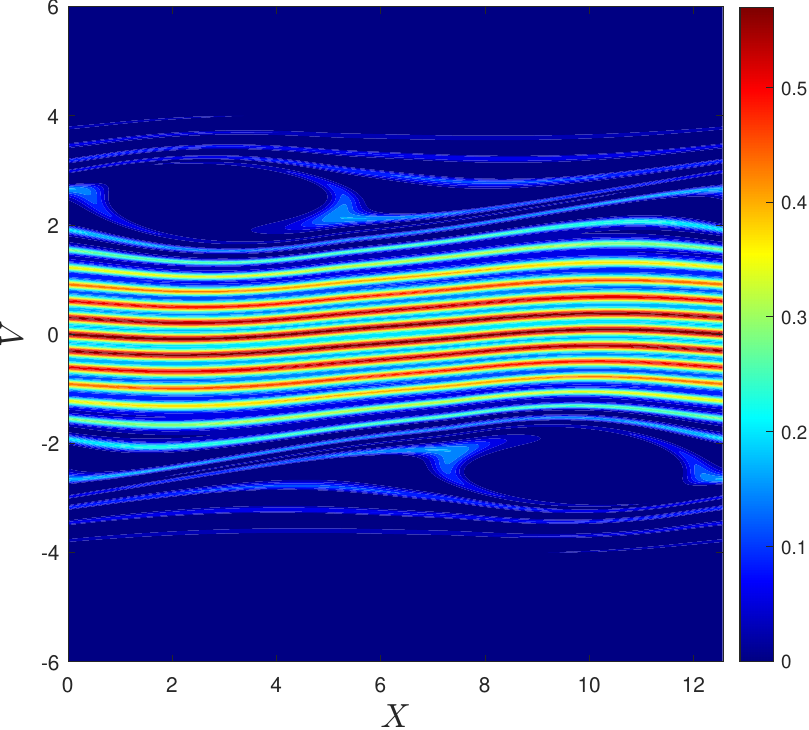}
					\panelcaption{(b) $T=40, \sigma_s = 0$.}
				\end{minipage}
				\hfill
				\begin{minipage}[b]{0.32\textwidth}
					\centering
					\includegraphics[width=\textwidth]{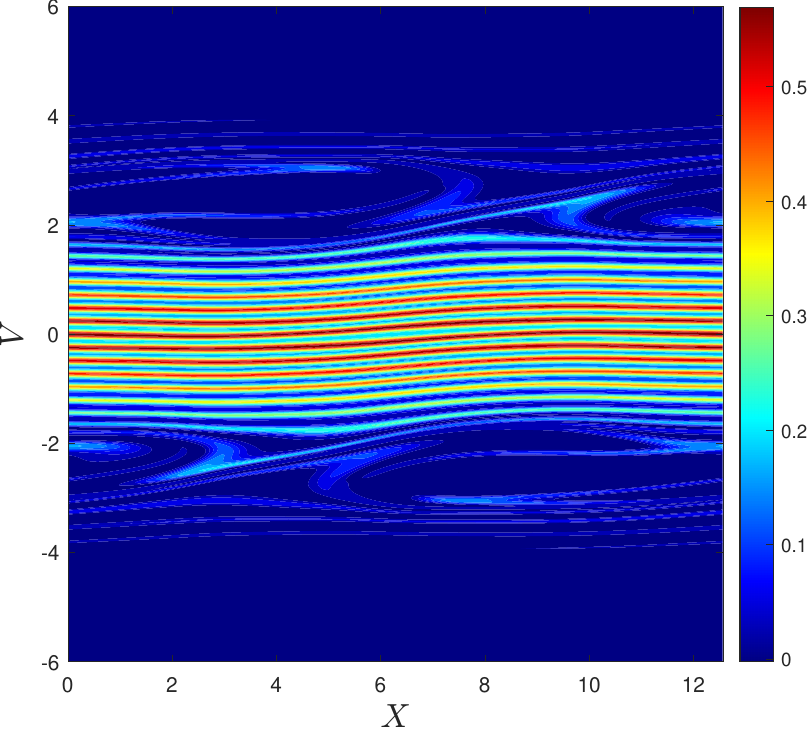}
					\panelcaption{(c) $T=50, \sigma_s = 0$.}
				\end{minipage}
				\vskip\baselineskip
				\begin{minipage}[b]{0.32\textwidth}
					\centering
					\includegraphics[width=\textwidth]{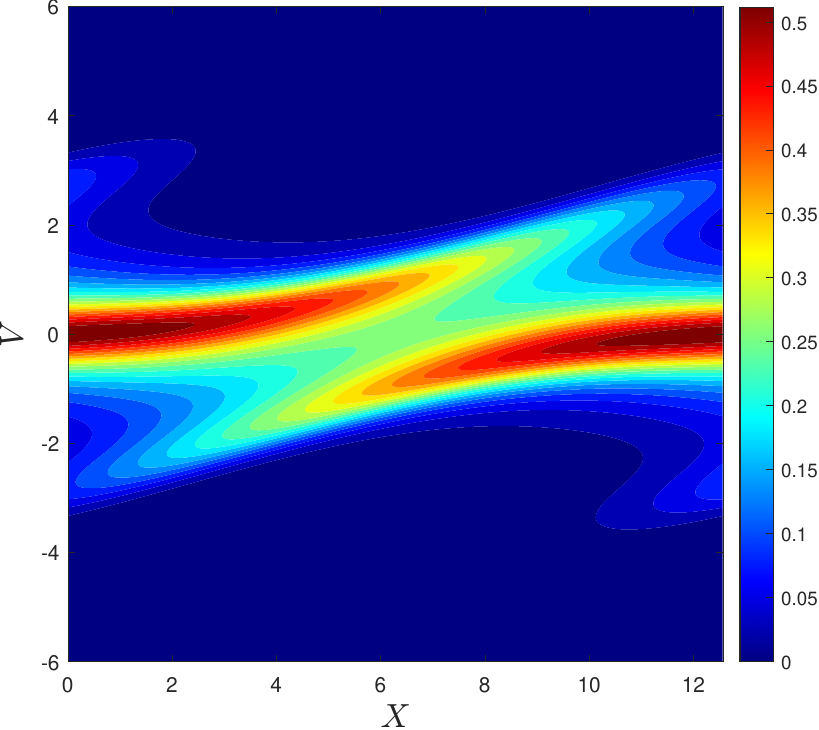}
					\panelcaption{(d) $T=4, \sigma_s = 0.1$.}
				\end{minipage}
				\hfill
				\begin{minipage}[b]{0.32\textwidth}
					\centering
					\includegraphics[width=\textwidth]{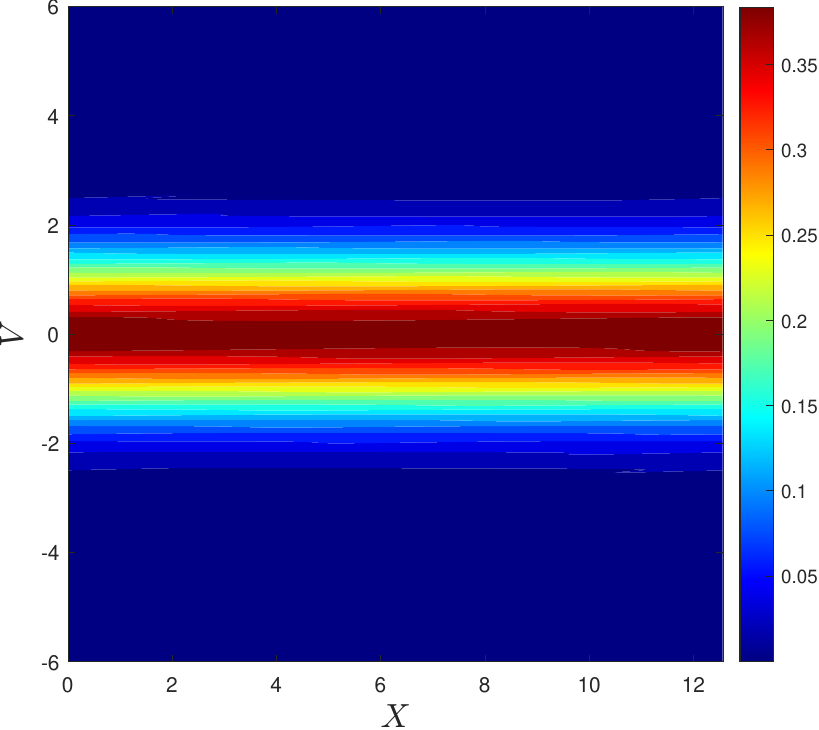}
					\panelcaption{(e) $T=40, \sigma_s = 0.1$.}
				\end{minipage}
				\hfill
				\begin{minipage}[b]{0.32\textwidth}
					\centering
					\includegraphics[width=\textwidth]{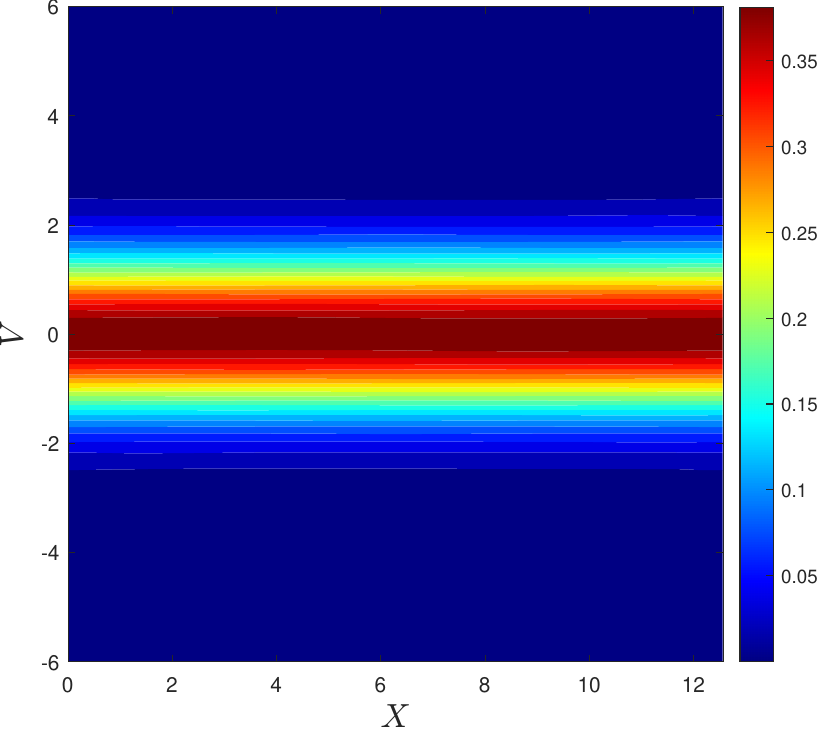}
					\panelcaption{(f) $T=50, \sigma_s = 0.1$.}
				\end{minipage}
				\caption{Example \ref{Landau damping}:
					Contour plots of the numerical distribution function
					$f_h$ for the strong Landau damping problem on a
					uniform $400\times 800$ phase-space mesh.
					The top row (a)--(c) corresponds to the collisionless
					case ($\sigma_s=0$), while the bottom row (d)--(f)
					corresponds to the weakly collisional case
					($\sigma_s=0.1$).
					From left to right, the snapshots are taken at
					$T=4$, $T=40$, and $T=50$, respectively.}
				\label{fig:LandauDamping_f}
			\end{figure}
	\end{example}
	
	\begin{example} {\em
			\label{Two-stream-instability} }
			(\textbf{Two-stream instability})
			This two-stream instability benchmark is a classical test problem for studying the nonlinear evolution of an unstable distribution function. The initial distribution function is given by
			\begin{equation*}
				f(0,x,v)
				=
				\frac{1}{\sqrt{2\pi}}
				\left(1+\delta\cos(kx)\right)
				v^2 e^{-v^2/2},
			\end{equation*}
			where $\delta=0.05$ and $k = 0.5$. The instability is triggered by the small spatial perturbation and then develops nonlinear structures in phase space.
			
			The simulation is performed on a uniform $200\times 400$ mesh in the phase space. Figure~\ref{fig:TwoStreamInstability_f} shows the contour plots of the numerical distribution function $f_h$ at times $T=15$ and $T=40$. We observe that the initial distribution gradually evolves into complex structures.
			
			\begin{figure}[htbp]
				\centering
				\begin{minipage}[b]{0.45\textwidth}
					\centering
					\includegraphics[width=\textwidth]{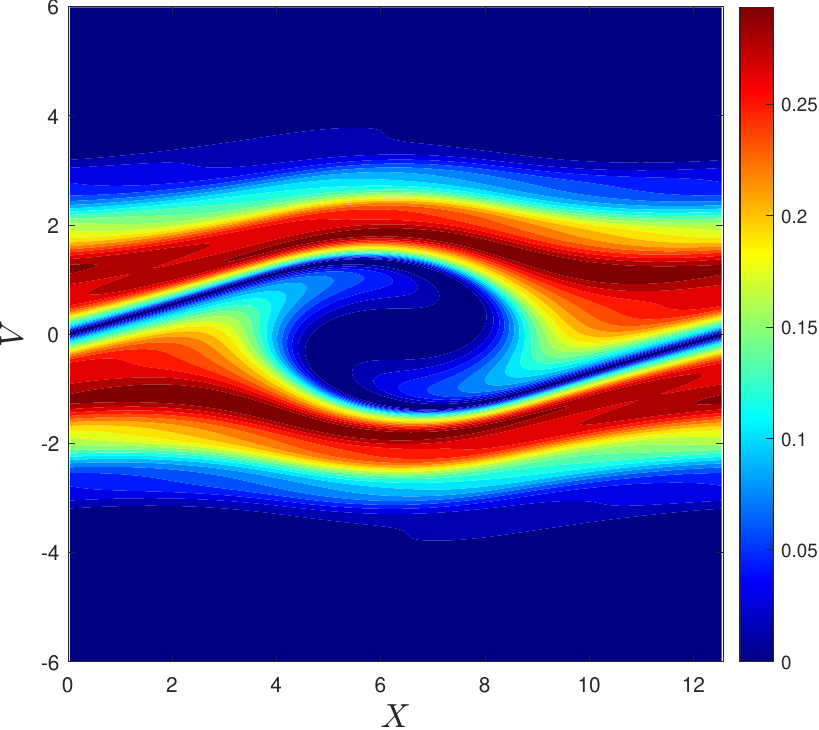}
					\panelcaption{(a) $T=15$.}
				\end{minipage}
				\hfill
				\begin{minipage}[b]{0.45\textwidth}
					\centering
					\includegraphics[width=\textwidth]{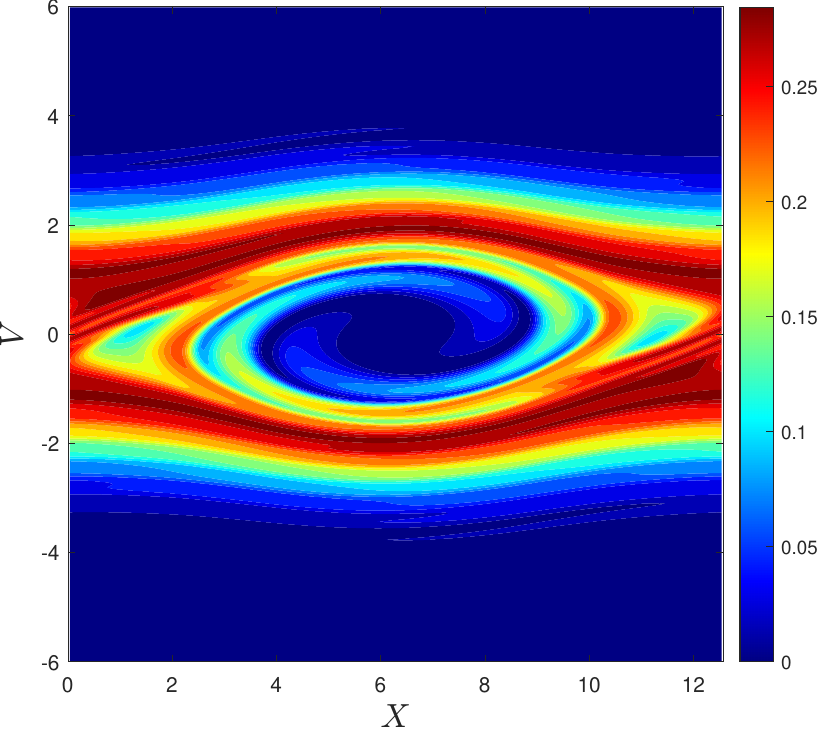}
					\panelcaption{(b) $T=40$.}
				\end{minipage}
				\caption{Example~\ref{Two-stream-instability}: The contour plots of the numerical distribution function $f_h$ for the two-stream instability with perturbation amplitude $\delta=0.05$ at times $T=15$ and $T=40$ on a uniform $200\times 400$ phase-space mesh.}
				\label{fig:TwoStreamInstability_f}
			\end{figure}
	\end{example}
	
	\begin{example} {\em
			\label{Bump-on-tail instability}}
			(\textbf{Bump-on-tail instability})
			In this example, we consider the bump-on-tail instability for the Vlasov--Poisson system. This benchmark is a classical test problem for studying the nonlinear evolution of an unstable distribution function. The initial distribution function is chosen as a perturbed bump-on-tail profile,
			\begin{equation*}
				f(0,x,v)
				=
				\frac{1}{\sqrt{2\pi}} \bdp{0.9\exp\bdp{-\dfrac{v^2}{2}} + 0.2 \exp\bdp{-2{(v - 4.5)^2}}}
				\left(1+\delta\cos(kx)\right),
			\end{equation*}
			where $\delta=0.04$ and $k = 0.3$. The instability is triggered by the small spatial perturbation and then develops nonlinear structures in phase space.
			
			The simulation is performed on a uniform $400\times 400$ mesh in the phase space. A third-order spatial discretization and a third-order time discretization are used. Figure~\ref{fig:BumpOntail_f} shows the contour plots of the numerical distribution function $f_h$ at times $T=15$ and $T=30$. We observe that the initial bump-on-tail distribution gradually evolves into complex phase-space structures. As time increases, the distribution function develops nonlinear trapping and filamentation, which are typical features of the bump-on-tail instability. The numerical results show that the proposed method can effectively capture the long-time nonlinear evolution of the distribution function.
			
			\begin{figure}[htbp]
				\centering
				%			\begin{minipage}[b]{0.45\textwidth}
					%				\centering
					%				\includegraphics[width=\textwidth]{BumpOnTail_X400_V400_ox3_ot3_delta0.040000_T0.000000_beta0.500000_Vis1_sigma0.000000_f_numerical.pdf}
					%				\panelcaption{(a) $T=0$.}
					%			\end{minipage}
				%			\hfill
				\begin{minipage}[b]{0.45\textwidth}
					\centering
					\includegraphics[width=\textwidth]{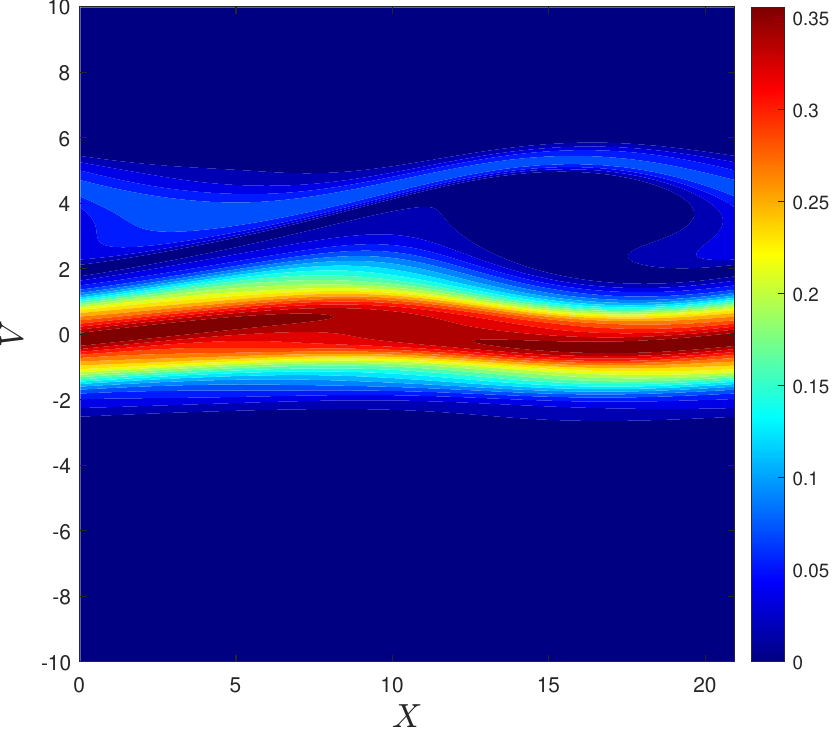}
					\panelcaption{(b) $T=15$.}
				\end{minipage}
				%			\vskip\baselineskip
				\hfill
				\begin{minipage}[b]{0.45\textwidth}
					\centering
					\includegraphics[width=\textwidth]{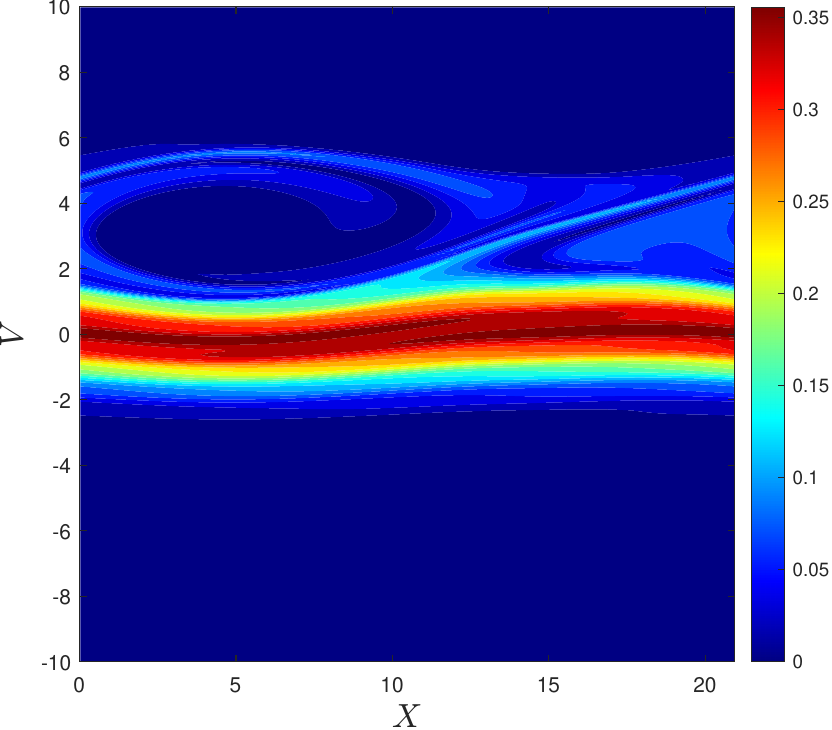}
					\panelcaption{(c) $T=30$.}
				\end{minipage}
				%			\hfill
				%			\begin{minipage}[b]{0.45\textwidth}
					%				\centering
					%				\includegraphics[width=\textwidth]{BumpOnTail_X400_V400_ox3_ot3_delta0.040000_T50.000000_beta0.500000_Vis1_sigma0.000000_f_numerical.pdf}
					%				\panelcaption{(d) $T=50$.}
					%			\end{minipage}
				\caption{Example~\ref{Bump-on-tail instability}: The contour plots of the numerical distribution function $f_h$ for the bump-on-tail instability with perturbation amplitude $\delta=0.04$ at times $T=15$ and $T=30$ on a uniform $400\times 400$ phase-space mesh.}
				\label{fig:BumpOntail_f}
			\end{figure}
	\end{example}

	\begin{example} {\em
			\label{MultiVortex}}
			(\textbf{Multi-vortex instability})
			In this example, we consider the multi-vortex instability for the Vlasov--Poisson system. This problem is a typical benchmark for testing the capability of the numerical method in resolving complicated nonlinear phase-space structures. The initial distribution function is taken as a perturbed equilibrium state,
			\begin{equation*}
				f(0,x,v)
				=
				\dfrac{1}{2\sqrt{2\pi\theta}} \bdp{\exp\bdp{-\dfrac{(v - u)^2}{2\theta}} + \exp\bdp{-\dfrac{(v + u)^2}{2\theta}}}\left(1+\delta\cos(kx)\right),
			\end{equation*}
			where $\delta=0.05$, $\theta = 0.09$, $u = 0.99$, and $k = 2/13$. Under the effect of the perturbation, the solution gradually evolves into multiple vortex-like structures in phase space.
			
			The simulation is performed on a uniform $400\times 800$ mesh in the phase space. Figure~\ref{fig:MultiVortex_f} presents the contour plots of the numerical distribution function $f_h$ at times $T=20$, $T=40$, and $T=60$. We observe that, as time evolves, the solution develops increasingly complicated vortex structures and fine-scale filamentation in phase space. These results demonstrate that the proposed method is able to capture the long-time nonlinear evolution and the rich phase-space dynamics of the multi-vortex instability.
			
			\begin{figure}[htbp]
				\centering
				\begin{minipage}[b]{0.32\textwidth}
					\centering
					\includegraphics[width=\textwidth]{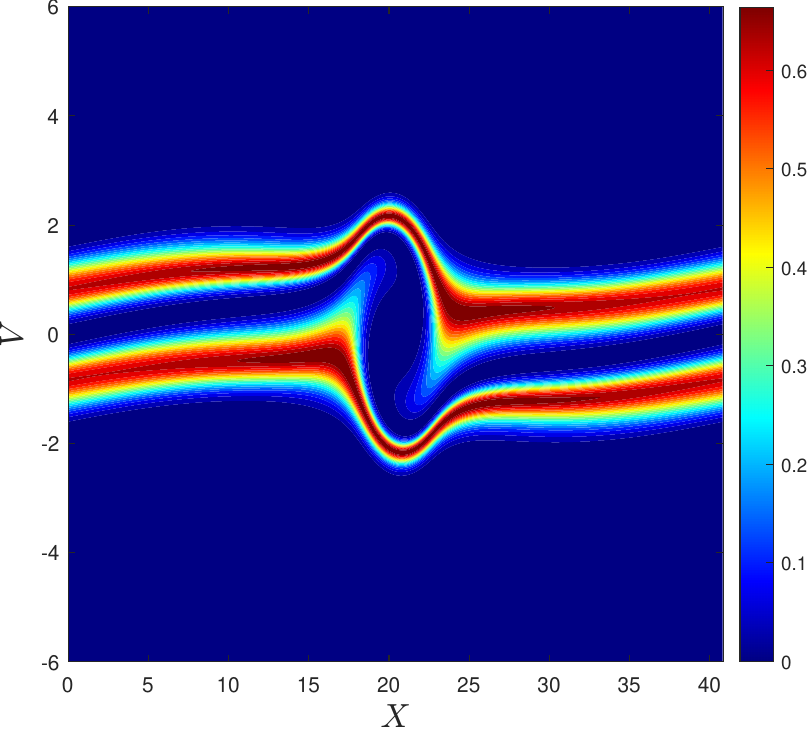}
					\panelcaption{(a) $T=20$.}
				\end{minipage}
				\hfill
				\begin{minipage}[b]{0.32\textwidth}
					\centering
					\includegraphics[width=\textwidth]{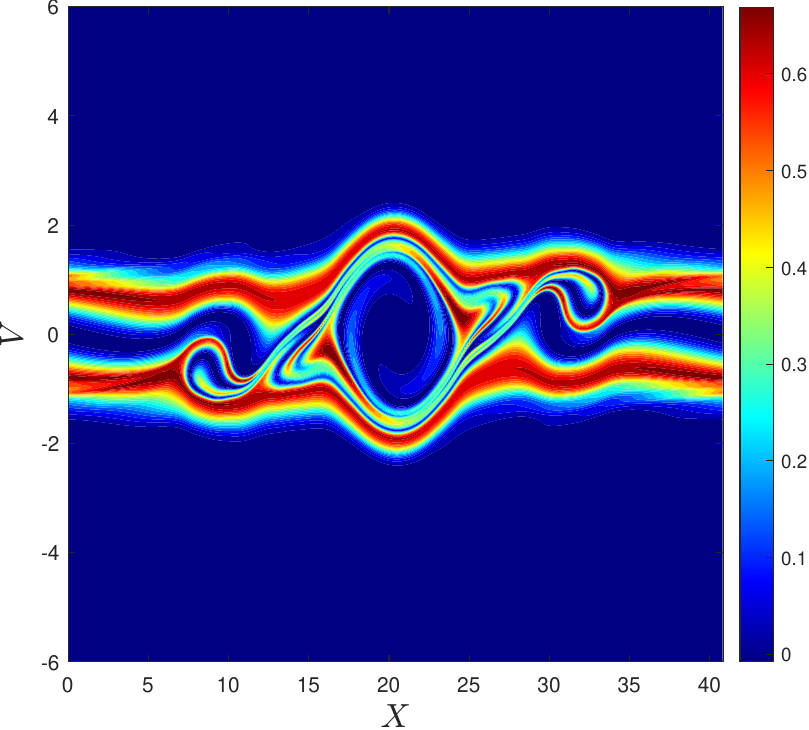}
					\panelcaption{(b) $T=40$.}
				\end{minipage}
				\hfill
				\begin{minipage}[b]{0.32\textwidth}
					\centering
					\includegraphics[width=\textwidth]{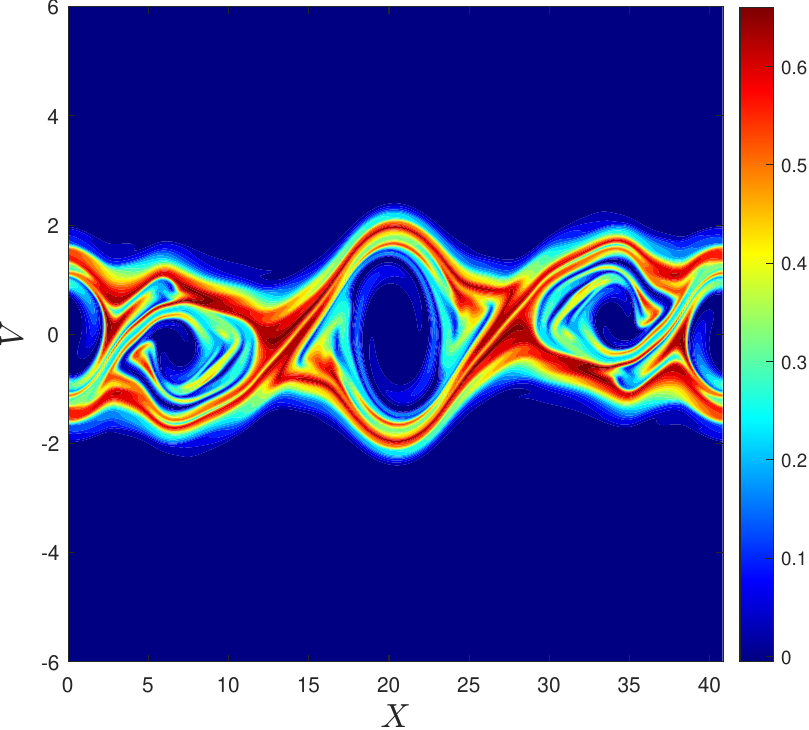}
					\panelcaption{(c) $T=60$.}
				\end{minipage}
				\caption{Example~\ref{MultiVortex}: The contour plots of the numerical distribution function $f_h$ for the multi-vortex instability with perturbation amplitude $\delta=0.05$ at times $T=20$, $T=40$, and $T=60$ on a uniform $400\times 800$ phase-space mesh.}
				\label{fig:MultiVortex_f}
			\end{figure}
	\end{example}
	
	\section{Conclusion}
	\label{Conclusion}
	In this paper, we developed a high order asymptotic-preserving (AP) scheme
	for the semiconductor Boltzmann equation (SBE) under the diffusive scaling.
	Based on the micro-macro decomposition, the proposed methods combine
	discontinuous Galerkin (DG) discretization in space, finite difference (FD) discretization in velocity,
	and implicit-explicit Runge-Kutta time integration.
	A formal asymptotic analysis shows that the scheme reduces to an
	implicit local DG discretization of the drift-diffusion equation
	as $\veps\to0$. The penalty term is added to enhance the stability in the diffusion limit for SBE.
	Numerical experiments demonstrate the accuracy and
	AP behavior of the proposed IMEX-DG-FD-P scheme.
	
	We investigated the dependence of stability on the electric field
	through two complementary analyses.
	The $\veps$-uniform analysis yields energy bounds involving
	$\exp(C\norm{E}_{\infty}^{2}t)$ and retains a time step condition
	of the form $\Delta t\leq C\norm{E}_{\infty}^{-2}$
	in the diffusion limit.
	To recover the electric field dependence of the continuous
	drift-diffusion energy estimate, we introduced an interior interface penalty term
	in the macroscopic equation and carried out a stability analysis
	tailored to the diffusion limit.
	This analysis establishes the mesh-independent condition
	$\Delta t\leq C\norm{E_x}_{\infty}^{-1}$,
	with an energy growth bound involving
	$\exp(C\norm{E_x}_{\infty}t)$.
	These results clarify how the interface penalty allows
	the discrete energy estimate to reflect the spatial
	variation of the electric field.
	
	Future work will focus on developing a stability analysis
	uniform in $\veps$ that recovers the time step condition
	$\Delta t=\mcO(\norm{E_x}_{\infty}^{-1})$ in the diffusion limit.
	We are currently investigating discrete hypocoercive energy
	estimates and stability for self-consistent electric fields.
	We also plan to extend the proposed methods to bipolar
	SBE and multidimensional problems 
	and to develop efficient solvers for these more complicated problems.
	
	\appendix
	\section{Butcher tableau of second and third order IMEX schemes}
	\label{Butcher-tableau-ARS-details}
	\begin{enumerate}
		\item Second order ARS(2,2,2) scheme:
		\begin{align}
			&\begin{array}{c|ccc}
				0       & 0      & 0          & 0 \\
				\gamma  & \gamma & 0          & 0 \\
				1       & \delta & 1-\delta   & 0 \\
				\hline
				\rule{0pt}{2.5ex}
				& \delta & 1-\delta   & 0
			\end{array},
			\qquad
			&\begin{array}{c|ccc}
				0       & 0 & 0          & 0 \\
				\gamma  & 0 & \gamma     & 0 \\
				1       & 0 & 1-\gamma   & \gamma \\
				\hline
				\rule{0pt}{2.5ex}
				& 0 & 1-\gamma   & \gamma
			\end{array},
			\label{ARS222}
		\end{align}
		where $\gamma = (2-\sqrt{2})/{2}$ and $\delta = 1-{1}/(2\gamma)$.
		\item Third order ARS(4,4,3) scheme:
		\begingroup\setlength{\arraycolsep}{3pt}
		\begin{align}
			&\begin{array}{c|ccccc}
				0
				& 0
				& 0
				& 0
				& 0
				& 0
				\\
				1/2
				& 1/2
				& 0
				& 0
				& 0
				& 0
				\\
				2/3
				& 11/18
				& 1/18
				& 0
				& 0
				& 0
				\\
				1/2
				& 5/6
				& -5/6
				& 1/2
				& 0
				& 0
				\\
				1
				& 1/4
				& 7/4
				& 3/4
				& -7/4
				& 0
				\\
				\hline
				\rule{0pt}{2.5ex}
				&
				1/4
				& 7/4
				& 3/4
				& -7/4
				& 0
			\end{array},
			\qquad
			&\begin{array}{c|ccccc}
				0
				& 0
				& 0
				& 0
				& 0
				& 0
				\\
				1/2
				& 0
				& 1/2
				& 0
				& 0
				& 0
				\\
				2/3
				& 0
				& 1/6
				& 1/2
				& 0
				& 0
				\\
				1/2
				& 0
				& -1/2
				& 1/2
				& 1/2
				& 0
				\\
				1
				& 0
				& 3/2
				& -3/2
				& 1/2
				& 1/2
				\\
				\hline
				\rule{0pt}{2.5ex}
				&
				0
				& 3/2
				& -3/2
				& 1/2
				& 1/2
			\end{array}.
			\label{ARS443}
		\end{align}
		\endgroup
	\end{enumerate}
	
	\section{Time step size of the IMEX-DG-FD-P scheme for the semiconductor Boltzmann equations}
	\label{time-step-size}
	The time step choice presented below is
	motivated by the stability analysis in
	Section~\ref{stability-analysis}.
	Some of the numerical coefficients are obtained from
	Fourier stability analysis, while others are determined
	empirically through numerical experiments. For convenience, we define the reference time step size
	\begin{equation}
		\tau_0 = \min\{0.8h_x,\,0.8h_v\}.
	\end{equation}
	We also define that $B^n = \|E_h^n\|_{\infty}$ and
	\begin{equation}
		K^n =
		\begin{cases}
			\displaystyle
			\dfrac{1}{\gamma}{\|\rho_h^n-\rho_d\|_{L^\infty(\Omega_x)}},
			& \text{for the Poisson-coupled case}, \\[1.2ex]
			\displaystyle
			\|\partial_x E(t_n,\cdot)\|_{L^\infty(\Omega_x)},
			& \text{for a prescribed electric field}.
		\end{cases}
	\end{equation}
	Motivated by the stability analysis in Section~\ref{stability-analysis}, we distinguish the time step in following case. When $\veps B \leq {\sigma_s}/{15}$, the time step $\Delta t^n$ at $t = t^n$ for IMEX$r$-DG$r$-FD$r$-P scheme is given by:
	\begin{equation}
		\tau_{h_x}^r = \begin{cases}
			\dfrac{0.0987\veps^2 h_x}{\veps - 0.048\sigma_s h_x}, & r = 1, \\
			\dfrac{0.031\veps^2 h_x}{\veps - 0.0029\sigma_s h_x}, & r = 2,\\
			\dfrac{0.0154\veps^2 h_x}{\veps - 0.0055\sigma_s h_x}, & r = 3.
		\end{cases}\qquad
		\lambda_{h_x}^r = \begin{cases}
			0.048, & r = 1, \\
			0.0029, & r = 2,\\
			0.0055, & r = 3.
		\end{cases}\qquad 
	\end{equation}
	\begin{equation}
		\tau_{1,h_v} =  \frac{5\veps^2h_v}{15\varepsilon B^n - 2\sigma_s h_v},\quad 
		\lambda_{h_v} = \dfrac{2}{15},\quad 
		\tau_{2,h_v} = \dfrac{10\veps^2 h_v}{15\varepsilon B^n + [ 30 \veps B^n - 4\sigma_s] h_v}.
	\end{equation}
	\begin{equation}
		\begin{gathered}
			\mcK^r_1 = \begin{cases}
				\min\bdp{\dfrac{15 (B^n)^2}{\sigma_s}, 3 K^n},& r = 1,\\
				\min\bdp{\dfrac{45 (B^n)^2}{2\sigma_s}, 5 K^n},& r = 2,\\
				\min\bdp{\dfrac{30 (B^n)^2}{\sigma_s}, 7 K^n},& r = 3.
			\end{cases} \\[0.6ex] 
			\mcK^r_2 = \begin{cases}
				\max\bdp{\dfrac{30\veps B^n - 2\sigma_s}{5\veps^2}, \dfrac{3 B^n}{\veps}},& r = 1,\\
				\max\bdp{\dfrac{30\veps B^n - 2\sigma_s}{5\veps^2}, \dfrac{5 B^n}{\veps}},& r = 2,\\
				\max\bdp{\dfrac{30\veps B^n - 2\sigma_s}{5\veps^2}, \dfrac{7 B^n}{\veps}},& r = 3.
			\end{cases}
		\end{gathered}
	\end{equation}
	\begin{equation}
		\Delta t^n =
		\begin{cases}
			\min \bdp{\tau_0, (\mcK^r_1(\mu))^{-1}},
			& \text{if } \dfrac{\varepsilon}{\sigma_s h_x}
			\leq \lambda^r_{h_x}(\mu), \dfrac{\varepsilon B^n}{\sigma_s h_v}\leq \lambda^r_{h_v}(\mu),\\[10pt]
			\min\bdp{\tau_0, \tau_{h_x}^r ,(\mcK^r_1(\mu))^{-1}},
			& \text{if }  \dfrac{\varepsilon}{\sigma_s h_x}
			> \lambda^r_{h_x}(\mu), \dfrac{\varepsilon B^n}{\sigma_s h_v}\leq \lambda^r_{h_v}(\mu), \\[10pt]
			\min\bdp{\tau_0, \tau_{1,h_v},(\mcK^r_1(\mu))^{-1}},
			& \text{if } \dfrac{\varepsilon}{\sigma_s h_x}
			\leq \lambda^r_{h_x}(\mu), \dfrac{\varepsilon B^n}{\sigma_s h_v} > \lambda^r_{h_v}(\mu), \\[10pt]
			\min\bdp{\tau_0, \tau_{h_x}^r, \tau_{1,h_v}, (\mcK^r_1(\mu))^{-1}},
			& \text{if } \dfrac{\varepsilon}{\sigma_s h_x}
			> \lambda^r_{h_x}(\mu),\dfrac{\varepsilon B^n}{\sigma_s h_v} > \lambda^r_{h_v}(\mu).
		\end{cases}
	\end{equation}
	When $\veps B > {\sigma_s}/{15}$, the time step $\Delta t^n$ at $t = t^n$ for IMEX$r$-DG$r$-FD$r$-P scheme is given by
	\begin{equation}
		\Delta t^n =
		\begin{cases}
			\min\bdp{\tau_0, \tau_{2,h_v}(\mu),(\mcK^r_2(\mu))^{-1}},
			& \text{if } \dfrac{\varepsilon}{\sigma_s h_x}
			\leq \lambda^r_{h_x}(\mu), \\[10pt]
			\min\bdp{\tau_0, \tau_{2,h_v}(\mu), \tau^r_{h_x}(\mu),(\mcK^r_2(\mu))^{-1}},
			& \text{if } \dfrac{\varepsilon}{\sigma_s h_x}
			> \lambda^r_{h_x}(\mu).
		\end{cases}
	\end{equation}
	Then $t^{n+1} = t^n + \Delta t^n$.
	
	\bibliographystyle{siamplain}
	\bibliography{refer}
	
\end{document}